\documentclass[a4paper,reqno]{amsart}
\usepackage{mathtools,amsmath,amssymb,amsfonts,amsthm}
\usepackage[a4paper]{geometry}
\usepackage{hyperref}
\usepackage[T1]{fontenc} 
\usepackage[utf8]{inputenc}
\usepackage{cancel}
\usepackage{bm, bbm}
\newcommand\DD{\text{D}^D}
\newcommand\AT{\text{PF}}
\newcommand{\Mno}{\mathrm{M}^{d\times d}}
\newcommand\R{\mathbb{R}}
\newcommand\Rn{\mathbb{R}^d}

\newcommand\Z{\mathbb{Z}}
\newcommand\N{\mathbb{N}}
\newcommand\spa{\mathop{\rm span}}
\newcommand{\BV}{\mathrm{BV}}
\newcommand{\SBV}{\mathrm{SBV}}
\newcommand{\SBVG}{\mathrm{SBV}_{\mathcal{G}}}

\newcommand\calH{\mathcal{H}}
\newcommand\calU{\mathcal{U}}
\newcommand\calF{\mathcal{F}}
\newcommand\calB{\mathcal{B}}
\newcommand\calE{\mathcal{E}}
\newcommand\calC{\mathcal{C}}

\newcommand\calN{\mathcal{N}}
\newcommand\calO{\mathcal{O}}

\newcommand\calL{\mathcal{L}}
\newcommand\calA{\mathcal{A}}

\newcommand\calV{\mathcal{V}}
\newcommand\calW{\mathcal{W}}
\newcommand\calT{\mathcal{T}}

\newcommand\tv{\widetilde{v}}

\newcommand\tbeta{\widetilde{\beta}}

\newcommand\dist{{\mathrm{dist}}}

\newcommand\Id{{\mathrm{Id}}}
\newcommand\SO{{\mathrm{SO}}}

\newcommand\loc{{\mathrm{loc}}}
\newcommand\eps{{\varepsilon}}
\newcommand\di{{\,\mathrm{d}}}

\newcommand\dt{{\,\mathrm{d}t}}
\newcommand\ds{{\,\mathrm{d}s}}
\newcommand\diam{\mathop{\mathrm{diam}}}

\newcommand{\dG}{\mathrm{d}_{\G}}

\newcommand\LG{{L}^1_\G}
\newcommand{\SN}{\mathbb{S}^{N-1}}
\newcommand{\Lip}{\mathrm{Lip}}
\newcommand{\hN}{\calH^{N-1}}

\newcommand\deleps{\delta_\eps}
\newcommand{\ONF}{\mathrm{ONF}}
\newcommand{\Mtruncation}{\Lambda}
\newcommand{\Fgeo}{F^\mathrm{geo}}
\newcommand{\Ltube}{L_*}
\newtheorem{definition}{Definition}[section]
\newtheorem{lemma}[definition]{Lemma}
\newtheorem{theorem}[definition]{Theorem}
\newtheorem{proposition}[definition]{Proposition}

\theoremstyle{remark}
\newtheorem{remark}[definition]{Remark}
\numberwithin{equation}{section}

\def\e{\varepsilon}

\usepackage{color}
\newcommand{\Jg}{J^{b}}

\newcommand{\Ln}{\calL^N}

\newcommand{\hn}{\calH^{N-1}}
\newcommand\dx{{\,\mathrm{d}x}}
\newcommand\dy{{\,\mathrm{d}y}}

\newcommand{\ol}{\overline}
\newcommand{\sm}{\setminus}
\newcommand{\D}{\mathrm{D}}

\renewcommand{\dh}{{\,\mathrm{d}\calH^{N-1}}}
\newcommand{\F}{\mathcal{F}}
\newcommand{\G}{\mathcal{G}}

\newcommand{\Od}{\mathrm{O}(d)}
\newcommand{\On}{\Od}

\newcommand{\Sn}{\mathbb{S}^{d{-}1}}

\newcommand{\Mn}{\mathrm{M}^{d\times d}}

\newcommand{\xy}{^\xi_y}

\newcommand{\Tau}{\mathcal{T}}

\newcommand{\hf}{\widehat{f}}
\newcommand{\Fd}{\F^D}
\newcommand{\nablaT}{\nabla_T}
\newcommand{\Verti}{\mathrm{Vert}(T)}

\newcommand{\hv}{\widehat{v}}
\newcommand{\hbeta}{\widehat{\beta}}

\DeclareMathOperator{\argmin}{argmin}

\title[A discrete approximation of crystalline sharp interface energies]{
A discrete approximation of sharp interface energies\\ accounting for crystalline symmetry
}
\author{Sergio Conti, Vito Crismale, Adriana Garroni, Annalisa Malusa}
\address{Sergio Conti: Institut f\"ur Angewandte Mathematik, Universit\"at Bonn, 53115 Bonn, Germany \\
Vito Crismale, Adriana Garroni, Annalisa Malusa: Dipartimento di Matematica, Sapienza Universit\`a di Roma, 
p.le Aldo Moro 5, 00185 Roma, Italy}

\begin{document}
\begin{abstract}
  We study a finite-element discretization of a phase-field model for polycrystals which
  respects the symmetry group $\mathcal G$ of the crystal lattice, the discrete elastic
  energy being computed modulo $\mathcal G$ at the nodes. Using the strategy 
  developed in previous work in a continuum setting, 
we prove compactness and
  $\Gamma$-convergence, as the mesh size becomes small compared with the phase-field and
  penalization scales, to a sharp-interface energy for grain boundaries with a
  Read--Shockley-type surface tension. The key tools specific to the discrete problem are a procedure that removes small
  jumps of the interpolated fields that are incompatible with the group action, and 
  a regularized one-dimensional optimal profile stable under discretization.
\end{abstract}
\maketitle
\setcounter{tocdepth}{2}
\tableofcontents

\section{Introduction}

The simulation of grain growth and the segmentation of polycrystalline images
are often based
on discretizations of phase-field models for polycrystalline materials  \cite{WarrenKobayashiCarter2000,BerkelsRaetzRumpfVoigt2008,HenryMellenthinMathis2012,ElsWir}. To correctly describe polycrystals,
the order parameter must encode the local crystal orientation and, crucially, respect the crystallographic symmetries of the underlying lattice. 
In the  sharp-interface description, the orientation field $\beta$ takes values in the quotient $\On/\G$, where $\G\subset\On$ is a finite group representing the crystal symmetries. The energy is concentrated on grain boundaries and depends on the misorientation between neighboring grains through a density with infinite slope at zero misorientation (logarithmic Read--Shockley behavior for small
angles). Functionals of this type also arise in other contexts, including polygonal partitions with prescribed area and minimal perimeter \cite{DelNinThesis}, optimal quantization and location problems \cite{BouPeRo,CaGoIa}, and point-group symmetries also appear in variational models for fractional defects \cite{BadCicDeLPon18,BadCic,GolMerMil}.

In \cite{CCGMCont}, we introduced a diffuse-interface approximation of such sharp-interface energies that fully respects the symmetry of the underlying lattice and reproduces in the limit the Read--Shockley law \cite{RS, LL16, ForGarSpa24}. A distinctive feature of the model is
that the approximating orientation variable
takes values in the quotient $\mathrm{M}^{d{\times}d}/\G$, so that the problem is formulated in terms of Sobolev maps taking values in metric spaces.

In order to work in a linear space, one 
often introduces a lifting to obtain an equivalent formulation in terms of an
orientation variable taking values in $\mathrm{M}^{d{\times}d}$. A global lifting, however, would typically introduce jumps, which do not correspond to a physical interface between grains but only to a change in the representative.
Such jumps are easily recognizable as jumps in which the two traces belong to the same equivalence class modulo $\G$ and do not carry any energy.
The existence of a global lifting is known for
the sharp-interface model, with $\beta$ taking values in the manifold $\Od/\G$; the lifting is then a map in $\SBV(\Omega;\Od)$ \cite{CanOrl20JFA}.
This is different from the functional lifting method, which has been used to turn image segmentation and optical flow estimation problems, including reconstruction of polycrystal structures from EBSD images, into convex problems in terms of measures on manifolds, see, for example, the review \cite{VogtStrekalovskiyCremersLellman2020}.

This reformulation, however, does not eliminate the difficulties 
arising  in numerical approximation
from the invariance under the action of $\G$. In particular, the standard finite-element method (FEM) typically employed for phase-field models may generate additional artificial discontinuities that are incompatible with the action of $\G$. As a consequence, the standard finite-element machinery cannot be applied directly to the functional introduced in \cite{CCGMCont}, and an {\em ad hoc} discretization of the model is needed.
This is the main objective of the present paper. 

The variational approximation of free-discontinuity problems by discrete energies designed for numerical implementation has a long
tradition. 
 The  celebrated Ambrosio--Tortorelli approximation of the Mumford--Shah functional \cite{AmbTor90} replaces the 
 codimension-one
 discontinuity set  by a transition layer of thickness $\varepsilon$ described through an auxiliary phase field, thereby yielding an energy defined on classical Sobolev spaces.
 It  has been widely used for numerical simulations, see for instance the review papers \cite{ZhuZhoHuyAreRab22,DieLipWikTya22} and the references therein.
 A first analysis of finite-element discretizations of the Ambrosio--Tortorelli functional on fixed triangulations was carried out by Bellettini and Coscia \cite{BellettiniCoscia94} and by Bourdin \cite{Bourdin99} (see also \cite{Bourdin07} for numerical implementations in the evolutionary setting). 
Finite-difference discretizations were subsequently investigated in \cite{Chambolle99FD,BacBraZep20}; see also \cite{Ruf19,BacCicRuf21} for random discretizations and \cite{CriSciSol} in the context of Griffith fracture.
 More recently, the phase-field approach has been extended to approximate surface energies depending explicitly on the jump opening, including cohesive fracture and image-segmentation models, see \cite{DMIur13, CFI14, CicFocZep21, CFI22, ConFocIur25}.

\medskip

\noindent The goal of the present paper is to provide
a finite-element approximation of the phase-field functional of \cite{CCGMCont} that $\Gamma$-converges to the same sharp-interface limit. Two main features distinguish our setting from the analyses recalled above:
\begin{itemize}
\item[(i)] the model is invariant under the action of the lattice point group $\G$, an invariance that we incorporate at all stages of the approximation, in particular at the level of the discrete energy;
\item[(ii)] the
singular damage coefficient
$f$ introduced in \cite{CFI14,CFI22}
diverges superlinearly as $s\to1$, as in
\cite{ConFocIur25,CCGMCont}, see  \eqref{0105231047intro}--\eqref{0405230818intro} below.
\end{itemize}
These two features play a significant role in both the compactness/$\Gamma$-$\liminf$ proof and the $\Gamma$-$\limsup$ proof, and require constructions at the discrete level, see Section~\ref{secoverviewproof} below.

\medskip

\noindent \textbf{Plan of the paper.}
In Section~\ref{sec:2}, we formulate our discrete model and state the main result of the paper, highlighting the key ingredients of the proof. We also collect the relevant notation. Section~\ref{sec:smalljumps} contains the elimination-of-small-jumps theorem, which is the main technical tool of the paper. The compactness and the lower bound are proved in Section~\ref{sec:complb}, while Section~\ref{sec:ub} is devoted to the upper bound.

\section{Formulation of the problem and main results}\label{sec:2}

Let $\Omega\subset \R^N$, $N\geq 1$, be a bounded connected open set with Lipschitz boundary, and let $\G\subset\On$, with $d\geq2$, be a finite group; we allow $d\ne N$. We denote the quotient space of $\Mno$ with respect to
the left action of
$\G$ by  $\Mno/\G$, and write
\([B]:=\G B:=\{GB\colon  G\in \G\}\), $B\in \Mno$, for its elements.
The space $\Mno/\G$ is a separable, complete metric space endowed with the metric
\(
	\dG([B], [\widetilde B]):= \min_{G\in \G} |B-G\widetilde B|,
\)
for every  $[B], [\widetilde B]\in \Mno/\G$.
We also denote 
\(
	\dG(B,\widetilde{B}):=\dG([B], [\widetilde B])
\)
for every $B, \widetilde{B} \in \Mn$.

The phase-field model introduced in \cite{CCGMCont} is
formulated in the space $\SBVG(\Omega;\Mno)\times H^1(\Omega;[0,1])$, where 
\begin{equation}\label{f:sbvG}
\SBVG(\Omega;\Mn) :=\left\{ \beta\in \SBV^2(\Omega;\Mn) \colon 
[\beta^+(x)]=[\beta^-(x)]\ \text{for}\ \calH^{N-1}\text{-a.e.}\ x\in J_\beta \right\}.
\end{equation}
Here $\SBV^2(\Omega;\Mn)$ denotes the set of $\beta\in\SBV(\Omega;\Mn)$ with $\nabla\beta\in L^2$ and $\calH^{N-1}(J_\beta)<\infty$. The functional is
\begin{equation}\label{eqdefFepscont}
\F_\eps(\beta,v):=\int_\Omega f_\eps^2(v) |\nabla \beta|^2
 + \frac{(1-v)^2}{4\eps} + \eps |\nabla v|^2 +
 \frac{1}{\delta_\eps} \dist^2(\beta, \On) \dx.
\end{equation}
We assume 
\begin{equation}
 \eps\to0, \hskip5mm \delta_\eps\to0, \hskip5mm
 \lambda:=\lim_{\eps\to0} \frac{\eps}{\delta_\eps}\in[0,\infty].
\end{equation}
Alternatively, one could formulate the model in terms of
Sobolev functions with values in the quotient
$\Mno/\G$; we do not pursue this here in order to keep notation simple.
Here
\begin{equation}\label{0105231047intro}
	f_\varepsilon(s):= M_\varepsilon \wedge \sqrt{\varepsilon} f(s) \text{ for }  s \in [0,1), \quad f_\varepsilon(1)=M_\varepsilon, \qquad \lim_{\eps \to 0^+}M_\eps=+\infty,
\end{equation}
where $f \in C^1([0,1); [0,+\infty))$ is a nondecreasing convex function such that $f^{-1}(0)=\{0\}$, the product $(1-s)f(s)$ is nondecreasing, and
\begin{equation}\label{0405230818intro}
	\lim_{s\to 1^-} \frac{f(s)}{f_{\rm ex}(s)}= \lim_{s\to 1^-} \frac{f'(s)}{f_{\rm ex}'(s)}=1,
\end{equation} 
for 
\begin{equation}\label{f:fex}
f_{\rm ex}(s):= \ell \frac{|\log(1-s)|}{1-s}, \quad \ell>0.
\end{equation}
We write $f(1):=\infty$.
All the assumptions above are clearly satisfied by the function $f_{\rm ex}$, which is the simplest model case.

In \cite{CCGMCont}, it was shown that $\F_\eps$ $\Gamma$-converges to the sharp-interface partition energy
\begin{equation}\label{f:fzerointro}
	\F^\lambda (\beta,v):=
	\begin{cases}\displaystyle
		\int_{J_\beta} g_\lambda( \beta^-,\beta^+)\, \di\calH^{N-1}, & \text{if }
		\exists G\in L^\infty(\Omega;\G) \text{ with }
G\beta\in \SBV_0(\Omega;\On) ,\ v=1,\\
		+\infty,  & \text{otherwise in}\   L^1(\Omega; \Mno)\times L^1(\Omega),
	\end{cases}
\end{equation}
where the space $\SBV_0$ is the space of $\SBV$ functions whose distributional gradient has no diffuse part. 

The singularity of $f$ at $1$ gives rise to the logarithmic Read--Shockley behavior of the limiting surface tension $g_\lambda$ for small misorientations (see Proposition~\ref{prop:bpg} below). Different singularities of $f$
lead to other cohesive-type energy densities in the limit (as in \cite{CFI14}).

\subsection{The discrete functional}

For every $\varepsilon>0$, let $\tau_\varepsilon, \delta_\varepsilon$ be such that
\begin{equation}\label{0303241838intro}
	\lim_{\varepsilon\to 0} \frac{\tau_\varepsilon}{\varepsilon} = \lim_{\varepsilon\to 0} \frac{\tau_\varepsilon}{\delta_\varepsilon} =0,
\end{equation}
and let $\Tau_\e^{\R^N}$ be a conforming decomposition of $\R^N$ into $N$-dimensional closed simplices with disjoint interiors and edges comparable to $\tau_\varepsilon$ (see \eqref{f:boundstau}). We denote by $\calT_\eps$ the set of simplices contained in $\Omega$,
by $\calV_\e$ the family of their vertices, and
by $\Omega_\varepsilon$ their union.
For every pair of functions $(\zeta, w)\colon \calV_\e \to \Mn \times [0,1]$ we consider the discrete energy
\begin{equation}\label{0303241743intro}
	\Fd_\e (\zeta,w):=\sum_{T \in \Tau_\e}  |T| \Big( H_\e(w,T) |\nablaT \zeta |^2 +
	\AT_\e^D(w,T)  + \frac{1}{\delta_\e} \DD(\zeta, T) \Big),
\end{equation}
where $\Verti=(\alpha_i)_{i=0}^N$ denotes the vertices of $T\in\Tau_\e$, and
\begin{equation}\label{f:ATd1}
	H_\e (w,T) := \frac{1}{N{+}1}\sum_{\alpha \in \Verti}\hspace{-1em} f^2_\e (w(\alpha)), 
\end{equation}
\begin{equation}\label{f:ATd2}
	\AT_\e^D (w,T):=
	\frac{1}{N{+}1}\sum_{\alpha \in \Verti} \hspace{-1em} \frac{(1-w(\alpha))^2}{4\eps}+ \eps\, |\nabla_T w|^2,
\end{equation}
\begin{equation}\label{defDdiscr}
 	\DD(\zeta,T) := \frac{1}{N{+}1}\sum_{\alpha \in \Verti} 
 	\dist^2(\zeta(\alpha), \On) ,
 \end{equation} 
and the discrete gradient of $\zeta$ accounts for the group action through
\begin{equation}\label{f:gradT}
	|\nabla_T \zeta|:= \min_{G_0,\ldots, G_N \in \G}|L(T;(G_i\zeta (\alpha_i))_i)|,
\end{equation}
where $L(T;\cdot)$ denotes the gradient of the linear interpolation on $T$ of the prescribed nodal values, and $\nabla_T w:= L(T;(w (\alpha_i))_i)$.

The first term in \eqref{0303241743intro} is the discrete counterpart of the elastic (Dirichlet) part of the phase-field functional in \eqref{eqdefFepscont}, the second term is a discrete Modica-Mortola energy for the damage variable $w$, and the third term
penalizes the distance to $\On$ and enforces that the limit field takes values in the orthogonal group. The choice of the minimum over $\G$ in \eqref{f:gradT} ensures that jumps of $\zeta$ across adjacent simplices that are compatible with the group action -- that is, jumps within the same equivalence class in $\Mn/\G$ -- carry no elastic energy, in accordance with the invariance of the continuous functional.
In particular, this definition ensures that
	$\Fd_\e (\zeta,w)=	\Fd_\e (\zeta',w)$ whenever
	$[\zeta]=[\zeta']$ pointwise on $\calV_\e$.

\subsection{Main result}
We prove compactness and $\Gamma$-convergence
of the functionals $\Fd_\e$ to the sharp-interface limit
$\F^\lambda$ introduced in \eqref{f:fzerointro}.
For the continuum fields we use the topology introduced in \cite{CCGMCont}.

\begin{definition}\label{rem:1104251642}
For a sequence $(\beta_\varepsilon)$ in $L^1(\Omega;\Mno)$
and $\beta \in L^1(\Omega;\Mno)$,
we say that $(\beta_\varepsilon)$ $\LG$-converges to $\beta$
	if  there exists  $G_\varepsilon\in L^\infty(\Omega; \G)$ such that
	\begin{equation}\label{0602242311}
		G_\varepsilon \beta_\varepsilon \to \beta \quad \text{in }L^1(\Omega; \Mno).
	\end{equation}
					Equivalently,
	\[
	\lim_{\e \to 0} \int_\Omega \dG([\beta_\e(x)],[\beta(x)]) \dx= 0.
	\]
\end{definition}
For nodal data $(\zeta,w)\colon\calV_\eps\to\Mn\times[0,1]$, we consider two natural classes of fields defined
simplex-wise.
The set $\calA(\zeta,w)$ consists of maps that assign to every simplex $T$ a pair of affine functions   $(\beta_T, v_T)$  such that $\beta_T\in[\zeta]$
and $v_T=w$ at the vertices of $T$, and $|\nabla \beta_T|=|\nabla_T \zeta|$.
In turn, an element of $\calC(\zeta,w)$ assigns to every $T$
two constant values $(\beta_T, v_T)$ such that
$\beta_T\in[\zeta]$ for at least one vertex of $T$,
 and $v_T=w$  for at least one vertex of $T$.
 Elements of $\calA(\zeta,w)$ and
 $\calC(\zeta,w)$ can be naturally identified with functions in  $\SBV(\Omega_\eps;\Mn\times[0,1])$.
To use $L^1$ convergence, these functions are tacitly extended to $\Omega$ setting them to be zero on $\Omega\setminus\Omega_\eps$.
 For more details we refer to Section~\ref{sec:notation} below.
We say that $(\zeta_\eps, w_\eps)$ converges to $\beta$ if
\begin{equation}\label{compnew}
\text{ there is
$(\beta_\eps,v_\eps)\in\calA(\zeta_\eps,w_\eps)$ with }
\beta_\varepsilon \to \beta \text{ in }\LG(\Omega; \Mno),\quad v_\varepsilon \to 1 \text{ in }L^1(\Omega).
\end{equation}
The main result of this paper is the following.
\begin{theorem}\label{thm:mainnew}
	Assume that $f$ and $f_\eps$ satisfy \eqref{0105231047intro}--\eqref{0405230818intro}, that $\tau_\eps$, $\delta_\eps$ satisfy \eqref{0303241838intro}, that the triangulations satisfy \eqref{f:boundstau}, and that the limit $\lambda:=\lim_{\eps\to0}\eps/\delta_\eps\in[0,+\infty]$ exists. Then the following properties hold:
	\begin{itemize}
		\item[(C)] For any $(\zeta_\varepsilon, w_\varepsilon)\colon \calV_\e \to  \Mno \times[0,1]$ satisfying
		\begin{equation}\label{compestnew}
			\limsup_{\varepsilon\to 0} \Fd_\varepsilon(\zeta_\varepsilon, w_\varepsilon)<+\infty,
		\end{equation}
		there exists $\beta \in \SBV_0(\Omega; \On)$ such that, up to a subsequence,
		for every $(\beta_\eps,v_\eps)\in\calC(\zeta_\eps,w_\eps)\cup\calA(\zeta_\eps,w_\eps)$ one has
 		\begin{equation}\label{compnew2}
 			\beta_\varepsilon \to \beta \text{ in }\LG(\Omega; \Mno),\quad v_\varepsilon \to 1 \text{ in }L^1(\Omega).
			\end{equation}
		\item[(LB)]
		For any $(\zeta_\varepsilon, w_\varepsilon)\colon \calV_\e \to  \Mno \times[0,1]$ and $\beta \in \SBV_0(\Omega; \On)$ satisfying \eqref{compnew}, we have
		\begin{equation*}
			\F^\lambda(\beta,1)\leq \liminf_{\varepsilon \to 0} \Fd_\varepsilon(\zeta_\varepsilon, w_\varepsilon).
		\end{equation*}
		\item[(UB)]
		For any $\beta \in \SBV_0(\Omega; \On)$ there exists $(\zeta_\varepsilon, w_\varepsilon)\colon \calV_\e \to  \Mno \times[0,1]$  satisfying \eqref{compnew} and
		\begin{equation*}
			\F^\lambda(\beta,1)\geq \limsup_{\varepsilon \to 0} \Fd_\varepsilon(\zeta_\varepsilon, w_\varepsilon).
		\end{equation*}
	\end{itemize}
\end{theorem}
The result is stable under the addition of a discretized image-fidelity term of the same type as in \cite{CCGMCont}, since this term is a continuous perturbation.

\subsection{Overview of the proof}
\label{secoverviewproof}
The proof of Theorem~\ref{thm:mainnew} introduces several new ingredients compared with \cite{CCGMCont},
which are
needed to deal with the discrete nature of the energy.

\smallskip
\noindent\emph{Incompatible jumps and elimination of small jumps.}
The principal new technical issue in the proofs of compactness (C) and the lower bound (LB) is that the piecewise affine fields $\beta$ associated with a nodal datum $\zeta$
may exhibit discontinuities which are not compatible with the action of $\G$.
To see this, consider two simplices $T^\pm$ sharing a face.
At each vertex of this face, $\beta_{T^+}$ and $\beta_{T^-}$ agree up to an element of $\G$, but the element of $\G$ may be different for different vertices. Therefore the two affine functions
 $\beta_{T^+}$ and $\beta_{T^-}$ need not be in the same equivalence class at generic points of the face.
The incompatible part of the jump set  $\Jg_\beta:=\{x\in J_\beta\colon \beta^+(x)\notin\G\,\beta^-(x)\}$ is an obstruction to directly applying the continuum analysis of \cite{CCGMCont}, since the latter requires functions in $\SBVG$ (as defined in \eqref{f:sbvG}).

A central step of our proof  (Section~\ref{sec:smalljumps}) is therefore the \emph{elimination of small incompatible jumps}: we show that for every piecewise affine $\beta$ associated with a nodal datum $\zeta$ one can construct, on each slice in direction $\xi\in\SN$, a modification $\widehat\beta\in H^1$ that removes the
incompatible jumps 
at the price of a controlled increase of the energy. The construction is one-dimensional and can be performed away from a small set of exceptional slices.
One key fact is that, for any pair $G,G'\in \G$
the set $\Mno$ can be decomposed
into the kernel of $G-G'$ (which acts by multiplication) and its complement.
Compatible jumps,  with both traces lying in one of the kernels, can be eliminated by choosing a different representative. For generic jumps, one similarly eliminates the compatible part.
We are left with purely incompatible jumps. Since $\G$ is finite, one only needs to treat finitely many subspaces $W_i$ (the complements of the kernels), but they are not nested (if  $\G\subset \SO(2)$, the situation simplifies,
see Remark~\ref{remarkGso2simple}).
On the good slices, the components  in $W_i$  of both traces are small, but there is no control on the number of jumps.
Therefore our strategy is to eliminate at the same time all the jumps affecting the projections on any given subspace, exploiting the fact that the local orientations $\beta_\eps$ converge a.e.\ to a rotation (so a.e.\ their projections onto any of these subspaces have norm of order one on most of the domain).
In the case of a single subspace this could be  done by an explicit computation, see Lemma~\ref{lemmaphionespace} and Lemma~\ref{le:modificacomponenteunilaterale}.
 
Unfortunately, the procedure used to eliminate the jumps associated with a subspace $W_i$ may produce jumps corresponding to other subspaces $W_j$ along $\mathrm{span}(W_i \cup W_j)$.
This led us to develop a further argument, based on a suitable ordering of spaces and introduction of intermediate new subspaces, in such a way as to construct  a global modification that does not contain new jumps (see Lemma~\ref{lemmaconstrONB}, Lemma~\ref{lemmaconstrPhiONB} and Proposition~\ref{propfromWtoPhi}).

\smallskip
\noindent\emph{Compactness and lower bound.}
Once the small incompatible jumps have been eliminated, the energy of the modified field is bounded below on each slice by the continuous phase-field energy of \cite{CCGMCont} up to a multiplicative factor $1+o(1)$ and an error supported on a small set, whose contribution vanishes in the limit.
At this point, the compactness is obtained by a slicing argument similar to the one in \cite{AlbBouSep98}
(Lemma~\ref{le:varABS}), while the lower bound follows from
the continuous one-dimensional counterparts of the corresponding arguments in \cite{CCGMCont}, see Proposition~\ref{p:prelCLB}.

\smallskip
\noindent\emph{Upper bound.}
The basic strategy is to discretize the construction proposed in \cite{CCGMCont}. However,
the divergence of $f(s)$ as $s\to1$ causes a delicate issue, and it is not possible to control the Dirichlet term of the approximating energies using standard regularization and sampling procedures.
To overcome this difficulty, we develop a refined analysis of the one-dimensional cell problem associated with the surface density $g_\lambda$. 
This refinement shows that it is possible to construct a
one-dimensional continuous (almost) optimal profile maintaining the phase field $v$ strictly below 1, and stable under discretization, thereby
avoiding the singularity of $f$ while keeping the error in the energy under control (Lemma \ref{le:monot} and Lemma \ref{le:smoothv}).
The global recovery sequence is then constructed starting from these regularized one-dimensional profiles. By the density result of \cite{BellettiniChambolleGoldman2014}, it is enough to consider a polyhedral partition, and then one may reduce to the case of a single flat interface (estimating the error on junctions as in \cite{CCGMCont}). The optimal profiles are rescaled on a layer of thickness $\eps$, extended by translation in the tangential directions, and finally sampled at the nodes of the grid $\calV_\eps$.

Finally, we note that the parameters $\eps, \tau_\eps, \delta_\eps$ are required to satisfy the usual scaling \eqref{0303241838intro},
which is the natural condition ensuring that the mesh size is finer than both the phase-field width $\eps$ and the penalization scale $\delta_\eps$. Under these conditions, the analysis covers all the regimes $\lambda=\lim_\eps \eps/\delta_\eps\in[0,\infty]$ identified in \cite{CCGMCont}, and the limit functional $\F^\lambda$ keeps the dependence on $\lambda$ in the surface energy density.

 \subsection{Notation and preliminary results} \label{sec:notation}
Throughout  the paper, $\Omega$ is a bounded connected open subset of $\R^N$ with Lipschitz boundary.

\smallskip

For every $\e>0$, let $\tau_\varepsilon,  \deleps$  be such  that \eqref{0303241838intro} holds,
and let $\Tau_\e^{\R^N}$ be a decomposition of $\R^N$ into $N$-dimensional closed simplices with disjoint interiors and edges comparable to $\tau_\varepsilon$. More precisely, there exist $c_0$, $c_1 >0$ such that  for every $\e>0$ and for every simplex $T \in \Tau_\e^{\R^N}$, with vertices  $\Verti=(\alpha_i)_{i=0}^N$,
 it holds
\begin{equation}\label{f:boundstau}
\tau_\eps^N\le c_1 |T| \quad\text{ and } \quad	c_0 \tau_\varepsilon \leq  |\alpha_i-\alpha_j| \leq c_1  \tau_\varepsilon, \qquad  \forall i\neq j.
\end{equation}
For every open set $A  \subset  \R^N$, we set
\[
 \Tau_\e^A:=\{T \in \Tau_\e^{\R^N}\colon T\subset A\}, \quad
 \Tau_\e(A):=\bigcup_{\Tau_\e^A}T
 .
\]
We denote by $\calV_\e(A)$ the set of all vertices of the simplices in  $\Tau_\e^A$.  We set
\begin{equation}\label{0805261917}
\Omega_\varepsilon:= \Tau_\e(\Omega), \quad \calV_\e:=\calV_\e(\Omega), \quad \calT_\varepsilon:= \Tau_\e^\Omega.
\end{equation} 
We say that two simplices $T$, $T'$ are contiguous if they share a face, in the sense that $T,T'\in\Tau^{\R^N}_\eps$,
$T\ne T'$, and $\calH^{N-1}(T\cap T')>0$. As the grid is conforming, they necessarily share $N$ vertices.

We next introduce the space of piecewise affine functions. We let  $\calA^\eps(A; Y)$ denote
 the set of maps from $\calT_\eps^A$ to the space of affine functions from $\R^N$ to $Y$. Thus,
an element $a\in \calA^\eps(A; Y)$ assigns to each
$T\in \calT_\eps^A$ an affine map $a_T:\R^N\to Y$.
We omit the target space if it is $\R$. 
Similarly, $\calC^\eps(A; Y)$ is the set of maps
$a:\calT^A_\eps\to Y$, with elements of $Y$ identified with constant functions on $\R^N$.
Any element of these sets is associated naturally to a function in $\SBV(\calT_\eps(A);Y)$.

\smallskip

Given $(\zeta, w)\colon \calV_\e \to \Mn \times [0,1]$,
 and recalling \eqref{f:gradT}, we denote $\mathcal{A}(\zeta,w):= \calA(\zeta){\times}\calA(w)$, for
\begin{equation}\label{defAgw}
\begin{split}
\calA(\zeta)&:=\{ \beta  \in  \calA^\varepsilon(\Omega;\Mn) \colon  
[\beta_T]=[\zeta]\text{ on }\mathrm{Vert}(T) \text{ and }
  \,  |\nabla \beta_T|=|\nabla_T\zeta| \ \forall\, T\in \Tau_\e\},\\
\mathcal{A}(w)& :=\{ v \in  \calA^\varepsilon(\Omega) \colon  v_T=w\text{ on }
  \mathrm{Vert}(T)\text{ and } \nabla v_T=\nabla_T w  \ \forall\,  T\in \Tau_\e\}
\end{split}
\end{equation}
(the second condition in the definition of $\mathcal A(w)$ is a consequence of the first),
and
\begin{equation}\label{defCzw}
	\begin{split}
\calC(\zeta,w):= &\{(\beta,v)\in \calC^\varepsilon(\Omega;\Mn{\times}[0,1]) \colon \\ &
\ \forall \, T\in \calT_\varepsilon \, \exists\, \alpha,\alpha' \in \mathrm{Vert}(T) \text{ s.t.\ } [\beta_T]=[\zeta(\alpha)],\  v_T=w(\alpha')\}.
\end{split}
\end{equation}

For every $(\zeta, w)\colon \calV_\e \to \Mn \times [0,1]$ and every open set $A\subset \Omega$,  let
\begin{equation}\label{0303241743}
	\Fd_\e (\zeta,w;A):=\sum_{T \in \Tau_\e^A}  |T| \Big( H_\e(w,T) |\nablaT \zeta |^2 +
	\AT_\e^D(w,T)  + \frac{1}{\deleps} \DD(\zeta,T)  \Big) 
\end{equation} 
where, for every $T\in\Tau_\e$,  $H_\e (w,T)$, $\AT_\e^D (w,T)$, $\DD(\zeta,T)$ are defined in \eqref{f:ATd1}, \eqref{f:ATd2}, \eqref{defDdiscr}.

\smallskip 
We construct here a functional that controls the discrete functional from below up to a controlled error (see Lemma \ref{rem:equivCA'}).
Let $f_\eps$ be the damage coefficient for $\Fd_\e$ (see \eqref{0105231047intro}--\eqref{f:fex}), and 
 $f^{**}_\eps$ its convex envelope in $[0,1]$, and set
\begin{equation}\label{defolfeps}
	s_\eps:=\sup\{s\in [0,1]\colon f_\eps= f^{**}_\eps\ \text{in}\  [0,s] \}, \qquad \overline{M}_\eps:=f_\eps(s_\eps).
\end{equation} 
\begin{lemma}\label{le:olMep}
	Assuming \eqref{0105231047intro} and \eqref{0405230818intro}, with the above notation we have
	\[
	\lim_{\varepsilon\to 0^+} \frac{M_\varepsilon}{\ol M_\varepsilon}=2.
	\]
\end{lemma}
\begin{proof}
 Since $f$ is convex and $C^1$, we have
 $f_\e(s_\e)=\sqrt \e f(s_\e)<M_\eps$ and
	\[
	f^{**}_\eps(s)= 
	\begin{cases}
		\sqrt \eps f(s), & \text{ if } s\in [0,s_\eps], \\
		\sqrt \eps f(s_\eps) + \sqrt \eps f'(s_\eps)(s-s_\eps ),  & \text{ if } s\in [s_\eps,1]
	\end{cases} 
	\]
	with
	\begin{equation}\label{f:tgslope}
		\sqrt\eps f'(s_\eps)= \frac{M_\eps-\ol M_\eps}{1-s_\eps}.
	\end{equation}
	From \eqref{f:tgslope}, it follows that $s_\eps \to 1$, since otherwise $\sqrt\eps f'(s_\eps) \to 0$,
	$\ol M_\eps=\sqrt\eps f(s_\eps) \to 0$, while $M_\eps \to +\infty$, contradicting
	\eqref{f:tgslope}. Finally, by \eqref{f:tgslope}, \eqref{0105231047intro}, \eqref{0405230818intro}, and \eqref{f:fex}, we conclude that
	\[
	\lim_{\eps \to 0^+}\frac{M_\varepsilon}{\ol M_\varepsilon}=
	\lim_{\eps \to 0^+}1 + \frac{f'(s_\eps)}{f(s_\eps)}(1-s_\eps)=
	\lim_{\eps \to 0^+}1 + \frac{f'_{\rm ex}(s_\eps)}{f_{\rm ex}(s_\eps)}(1-s_\eps)=2.\qedhere
	\]
\end{proof}

For future reference, we define $\overline{f}_\eps:=\overline{M}_\eps \wedge \sqrt{\eps} f$, and 
for every open set $A\subset\Omega$ 
\begin{equation}\label{1910240942}
	\ol\F_\e (\beta,v;A):=
	\int_{A} \Big(  \ol f^2_\e(v) |\nabla \beta |^2 
	+ \frac{(1-v)^2}{4\eps}+\eps |\nabla v|^2   +
	\frac{1}{\deleps} \dist^2(\beta, \On) \Big) \dx
\end{equation}
for $(\beta ,v)\in \SBV^2(A;\Mn)\times H^1(A;[0,1])$, and $+\infty$ otherwise in $L^1(A;\Mn \times [0,1])$. We stress that this functional does not control the jump part of $D\beta$.

\smallskip
	
We conclude this section by proving a version of the coarea formula employed in Section~\ref{sec:complb} for functions that
are piecewise affine on simplices.
\begin{lemma}\label{le:discretecoarea}
	Let $\varepsilon>0$, $w \colon \calV_\e \to [0,1]$, 
		and let $E_s:=\bigcup\{T \in \mathcal{T}_\varepsilon \colon \min_{\Verti} w<s\}$ for every $s \in (0,1]$. There exists $C>0$ depending only on $N$ and $c_0, c_1$ in \eqref{f:boundstau}, such that 
	\begin{equation}\label{30061907}
		\int_0^1 \hN(\partial E_s) \, \mathrm{d}s \leq C \sum_{T \in \mathcal{T}_\varepsilon} |T| |\nabla_T w|
		+\hN(\partial\Omega_\eps)		.
	\end{equation}
\end{lemma}
\begin{proof}
	Given $s \in (0,1]$, $\partial E_s\setminus \partial \Omega_\eps$ is the union of those faces $F$ in $\partial\mathcal{T}_\varepsilon:=\bigcup\{\partial T \colon T \in \mathcal{T}_\varepsilon \}$ for which $F= T^-_F \cap T^+_F$ for some $T^\pm_F \in \mathcal{T}_\varepsilon$ satisfying $m^+_F:=\min_{\mathrm{Vert}(T^+_F)}w\geq s$ and $m^-_F:=\min_{\mathrm{Vert}(T^-_F)}w< s$.
		Then
	\begin{equation}\label{30061900}\begin{split}
		\int_0^1 \hN(\partial E_s\setminus \partial \Omega_\eps) \, \mathrm{d}s =&
		\sum_{F \mathrm{\,face \, in \,}\partial\mathcal{T}_\varepsilon\setminus \partial \Omega_\eps}\int_0^1 \chi_{ \{s\colon F\subset \partial E_s\}} \hN(F) \, \mathrm{d}s\\
		\leq &\sum_{F \mathrm{\,face \,in \,}\partial\mathcal{T}_\varepsilon\setminus \partial \Omega_\eps} \hN(F) (m^+_F-m^-_F).
		\end{split}
	\end{equation}
	As $m^+_F-m^-_F= w(x^+)- w(x^-)$ for suitable $x^\pm \in \mathrm{Vert}(T^\pm_F)$, it holds that 
	\[
	m^+_F-m^-_F \leq C\tau_\varepsilon (|\nabla_{T^+_F}w| + |\nabla_{T^-_F}w|)
	\]  by \eqref{f:boundstau}; moreover,  by \eqref{f:boundstau}, $\hN(F)\leq C \tau_\varepsilon^{N-1}$ for any $F$, and the number of faces of any simplex is bounded. Inserting these estimates in \eqref{30061900}, we obtain \eqref{30061907} (recall again \eqref{f:boundstau}).
\end{proof}

\subsection{The surface energy density  \texorpdfstring{$g_\lambda$}{g\_lambda}}
\label{subsecglamnbda}

The surface energy density $g_\lambda$ entering the limit functional \eqref{f:fzerointro} can be computed by a cell problem: for $I_L:=(-L,L)$, $L>0$, let 
\begin{equation}\label{eqdefFlbetav}
F^L(\beta,v):= \int_{-L}^L \left( f^2(v) |\beta'|^2 + \frac{(1-v)^2}{4} + |v'|^2 \right)\dt, \qquad 
(\beta,v)\in H^1(I_L;\Mno\times [0,1]),
\end{equation}
where we use the convention $f^2(1)|\beta'|^2:=0$ if $\beta'=0$ and $f^2(1)|\beta'|^2:=+\infty$ otherwise, and
\[
F^L_\lambda(\beta,v):= F^L(\beta,v)+\lambda \int_{-L}^L\dist^2(\beta, \On) \dt \quad \text{for } \lambda\in [0,+\infty).
\]
For $ R^-$, $R^+\in \On$ we let
\begin{equation}\label{eqdefcalUT}
	\calU^L[ R^-,R^+]:=  \{  ( \beta,v)  \in  H^1(I_L; \Mno \times [0,1]) \colon
	\beta(-L)= R^-,\, \beta(L)=R^+,\, v(\pm L)=1 \}
\end{equation}
be the set of admissible paths connecting $ R^-$ to $R^+$ in $I_L$, and with fixed boundary conditions, $v=1$, for the damage coefficient.
For $\lambda \in [0,+\infty)$ we set
\begin{equation}\label{glambda}
	g^*_\lambda( R^-, R^+):=
	\lim_{L\uparrow +\infty}  \inf\left\{F^L_\lambda(\beta,v)
	\colon (\beta,v)\in \calU^L[ R^-,R^+] \right\},
\end{equation}
and then
\begin{equation}\label{eqdefgstar}
	g^*_\infty( R^-, R^+):=\sup_{\lambda>0}
	g^*_\lambda( R^-, R^+).
\end{equation}
One easily checks that the limit in \eqref{glambda} exists, and it equals the infimum over all $L>0$.  In order to recover the invariance under the action of the group we then define, for $\lambda\in[0,\infty]$,
\begin{equation}\label{glambdacar}
	g_\lambda( R^-, R^+):=	\min_{G\in\G}g_\lambda^*( R^-, GR^+).
\end{equation}
Since the group is finite, in the definition of $g_\infty$ the minimum over $\G$ and the supremum over $\lambda$ commute:
\begin{equation}\label{glambdainfty}
	g_\infty( R^-, R^+):=	\min_{G\in\G}
	g_\infty^*( R^-, GR^+)
	=\sup_{\lambda>0}
	g_\lambda( R^-, R^+).
\end{equation}
Notice that $g_\lambda$ depends only on $\lambda$ and $f$, but it is independent of the choice of $M_\eps$ in \eqref{0105231047intro}.
The relevant properties of $g_\lambda$ are collected in the following result. Properties \ref{p:bpg:0}--\ref{prop:proprietag:C0} are proved in \cite[Propositions 4.1 and 4.4]{CCGMCont}; we include the short proof of \ref{p:bpg:lower}.
\begin{proposition}\label{prop:bpg}
For every $\lambda\in [0,+\infty]$,  $R,\,  R^-,\, R^+ \in \On$, $G\in \G$ it holds that 	
\begin{enumerate}
	\item\label{p:bpg:0} $g_\lambda(R, GR)=0$, $g_\lambda( R^-, R^+)=g_\lambda(R^+, R^-)$, $g_\lambda( R^-, R^+)=g_\lambda( R^-, GR^+)$.
	\item\label{p:bpg:subadd} $g_\lambda( R^-,R^+)
	\le g_\lambda(R^-, R)+g_\lambda(R,R^+)$, and the same for $g^*_\lambda$.
	\item\label{p:bgp:est1} there exists $\kappa \geq 1$ depending only on $d$ and $f$ and such that
	\begin{equation}\label{0105232216}
		g^*_\lambda( R^-, R^+) \leq 1 \wedge  \kappa  \Big(\, | R^+- R^-| \,\big|\log | R^+ - R^-|\big| +| R^+ - R^-|\Big).
	\end{equation}
	
	\item\label{prop:proprietag:RS}  For every sequence   $(R_n)_n \subset \On $  converging to  $R$, with $R_n \neq R$, there exists
	\[\lim_{n \to +\infty} \frac{g^*_\lambda(R_n, R)}{|R_n-R| \,\big|\log |R_n-R|\big|}=\frac{\ell}{2}.
	\]
	\item\label{prop:proprietag:C0}  $g^*_\lambda$ and $g_\lambda$ are continuous on $\On\times \On$.
	\item\label{p:bpg:lower} There is $c>0$, depending only on $d$ and $f$, such that
	\begin{equation}\label{eqglambdalower}
	g^*_\lambda(R^-,R^+)\ge c\,|R^+-R^-| \quad\text{and}\quad g_\lambda(R^-,R^+)\ge c\,\dG(R^-,R^+).
	\end{equation}
\end{enumerate}
\end{proposition}
\begin{proof}[Proof of \ref{p:bpg:lower}]
Since $g^*_\lambda$ is nondecreasing in $\lambda$, it suffices to consider $\lambda=0$. Let $L>0$ and $(\beta,v)\in\calU^L[R^-,R^+]$. Using $a^2/4+b^2\ge ab$ we obtain
\[
F^L(\beta,v)\ge\int_{-L}^L(1-v)\sqrt{f^2(v)|\beta'|^2+|v'|^2}\dt,
\]
so that $F^L(\beta,v)$ bounds both $\int_{-L}^L(1-v)f(v)|\beta'|\dt$ and $\int_{-L}^L(1-v)|v'|\dt$.
If $v\ge1/2$ on $I_L$, since $s\mapsto(1-s)f(s)$ is nondecreasing we get $F^L(\beta,v)\ge\frac12f(\frac12)\int_{-L}^L|\beta'|\dt\ge\frac12f(\frac12)|R^+-R^-|$.
Otherwise, $v$ goes from $1$ to a value below $1/2$ and back to $1$, so that $F^L(\beta,v)\ge2\int_{1/2}^1(1-s)\ds=\frac14$.
Since $|R^+-R^-|\le2\sqrt d$, in both cases $F^L(\beta,v)\ge c|R^+-R^-|$ with $c:=\frac12f(\frac12)\wedge\frac1{8\sqrt d}$; note that $f(1/2)>0$ since $f^{-1}(0)=\{0\}$.
Taking the infimum over $(\beta,v)$ and the limit $L\to\infty$ gives the bound for $g^*_\lambda$; the one for $g_\lambda$ follows from \eqref{glambdacar} and the definition of $\dG$.
\end{proof}

\section{Elimination of small incompatible jumps}\label{sec:jumps}
\label{sec:smalljumps}

The aim of this section is to
construct a procedure for the
\emph{elimination of small incompatible jumps}, which
we refer to below as the \emph{clean-up procedure}. The key one-dimensional result is stated in
the clean-up lemma (Lemma~\ref{lemma-essential}). It starts from an $\SBV$ function defined on an interval and constructs
a variant which does not contain incompatible jumps, that is, jumps such that the two traces are not in the
same equivalence class. The key ingredients are partial preservation of the boundary data and a quantitative estimate on the size of the correction.

A first part of the argument produces estimates on the size of small incompatible jumps (Section~\ref{secfirstestimates}).
Then we construct a Lipschitz map that eliminates such jumps (Section~\ref{secconstrmapclose}). Finally, in Section~\ref{sec:cleanup}
we combine those results to obtain the final construction
in Lemma~\ref{lemma-essential}.

\subsection{First estimates for incompatible jumps}\label{secfirstestimates}
For any $\beta \in \calA^\varepsilon(\Omega; \Mn)$  we define the set of incompatible jumps of $\beta$
\begin{equation}\label{JG}
	\Jg_\beta:=\{x \in J_\beta \colon \beta^+(x) \notin \G \beta^-(x)\}.
\end{equation}
The main difficulty in the proof of compactness and lower bound will consist in dealing with the set $\Jg_\beta$. Indeed, the function $\beta$ is affine in each simplex and at the grid points the values coincide with $\zeta$, up to an element of $\G$. Therefore $\beta$ can be discontinuous along the faces. At the vertices the different values differ by elements of $\G$, but this is not necessarily the case inside the faces.

\noindent We observe that for any pair of contiguous simplices
(which means that they share a face, as explained after~\eqref{0805261917}) the common face $\partial T \cap \partial T'$ is contained either in
$\Jg_{\beta}$  or in its complement, up to $\calH^{N-1}$-null sets.

We first provide a general estimate for two affine functions defined on contiguous simplices that coincide up to an element of $\G$ at every vertex of their common face.

\begin{lemma}\label{le:1409240732}
Given two contiguous simplices $T,\, T'\in\Tau_\e$, let $\{\alpha_i\}_{i=1}^N:= \mathrm{Vert}(T)\cap \mathrm{Vert}(T')$. Assume that $\beta_T, \beta_{T'}\colon \R^N \to\Mn$ are affine with $[\beta_T(\alpha_i)]=[\beta_{T'}(\alpha_i)]$ for all $i$. Let
\begin{equation}\label{eqdefGialphai}
G_i \in \G \text{ such that } \beta_{T'}(\alpha_i)=G_i \beta_T(\alpha_i), \quad i=1,\dots, N.
\end{equation}
Then it holds that
\begin{enumerate}
\item\label{le:1409240732i} for any $i\in \{1,\dots, N\}$,
\begin{equation}\label{1409240734}
\max_{x \in  \partial T \cap \partial T'} |\beta_{T'}(x)-G_i\beta_T(x)|\leq c_1 \tau_\e \big( |\nabla \beta_T| + |\nabla\beta_{T'} | \big);
\end{equation}
\item\label{le:1409240732ii}  there exists $C_N>0$, depending only on $N$, such that for every $h$, $i \in \{1,\dots, N\}$
\begin{equation}\label{1709241738}
\begin{split}
\max_{x \in  \partial T \cap \partial T'} \Big(|(\Id-G^{-1}_h G_i)\beta_T(x)|+|(\Id- G_iG^{-1}_h)\beta_{T'}(x)|
\Big) \leq C_N \, c_1 \tau_\e \big( |\nabla \beta_T| + |\nabla \beta_{T'}| \big);
\end{split}
\end{equation}
\end{enumerate}
\end{lemma}
\begin{proof}
\ref{le:1409240732i}: Fix
$i=1,\ldots,N$ and
$x \in \partial T \cap \partial T'$. Choose $\lambda_h\in[0,1]$, $h=1,\ldots,N$, with $\sum_{h=1}^N\lambda_h=1$ such that $x=\sum_{h=1}^{N} \lambda_h \alpha_h$. The function $\beta_{T'}-G_i\beta_{T}$ is affine on $ \partial T \cap \partial T'$, and hence
\begin{equation}\label{saltopreciso}
\beta_{T'}(x)-G_i \beta_T(x)= \sum_{h=1}^{N} \lambda_h \big(\beta_{T'}(\alpha_h)-G_i \beta_T(\alpha_h)\big).
\end{equation}
Moreover, using first \eqref{eqdefGialphai}
and then~\eqref{f:boundstau}, for every $h=1,\ldots,N$ we obtain
\begin{equation}\label{1409240824}
\begin{split}
|\beta_{T'}(\alpha_h)-G_i \beta_T(\alpha_h)|& \leq |\beta_{T'}(\alpha_h)-\beta_{T'}(\alpha_i)| + |G_i \beta_T(\alpha_h)-G_i \beta_T(\alpha_i)|
\\&
\leq |\alpha_h-\alpha_i| \big( |\nabla \beta_{T'}| + |\nabla \beta_T| \big)
	\leq c_1 \tau_\e \big( |\nabla\beta_{T} | + |\nabla\beta_{T'} | \big).
\end{split}
\end{equation}
Collecting \eqref{saltopreciso} and \eqref{1409240824}, we obtain \eqref{1409240734}.

\ref{le:1409240732ii}: Fix $i,h$. By \eqref{eqdefGialphai},
$\beta_T(\alpha_h)=G_h^{-1}\beta_{T'}(\alpha_h)$, so that
\begin{equation}\label{1409240908}
\begin{split}
|(\Id-G^{-1}_h G_i)\beta_T(\alpha_h)| & =|(G_h-G_i)\beta_T(\alpha_h)| = |(\Id-G_iG^{-1}_h)\beta_{T'}(\alpha_h)| .
\end{split}
\end{equation}
 Using first \eqref{eqdefGialphai} and then \eqref{1409240734}, \begin{equation}\label{1409240908b}
\begin{split}
|(G_h-G_i)\beta_T(\alpha_h)|
 & = |\beta_{T'}(\alpha_h)-G_i\beta_{T}(\alpha_h)|
\leq c_1 \tau_\e \big( |\nabla\beta_{T}| + |\nabla \beta_{T'}| \big).
\end{split}
\end{equation}
From the above estimate and the fact that there exists $\ol C_N$, depending only on $N$, such that for every $x \in \partial T \cap \partial T'$
\begin{equation*}
\begin{split}
|(\Id-G^{-1}_h G_i)\big(\beta_T(x)-\beta_T(\alpha_h)\big)|&\leq \ol C_N \, c_1 \tau_\varepsilon |\nabla\beta_{T}|,\\
|(\Id- G_iG^{-1}_h)\big(\beta_{T'}(x)-\beta_{T'}(\alpha_h)\big)|&\leq \ol C_N \, c_1 \tau_\varepsilon |\nabla \beta_{T'}|,
\end{split}
\end{equation*}
we deduce \eqref{1709241738}.
	\end{proof}
	
We next derive a bound for the traces on
$\Jg_{\beta}$
on a pair of contiguous simplices $T$, $T'$. This will only be relevant if
	\begin{equation}\label{f:ipsaltobad}
		\calH^{N-1}(\{x\in\partial T \cap \partial T'\cap J_{\beta} \colon \beta_{T'}(x) \not\in \G \beta_{T}(x) \})>0.
	\end{equation}
If~\eqref{f:ipsaltobad} does not hold then there exists $G\in\G$ such that
	$\beta_{T'}(x) =G \beta_{T}(x)$ for any $x$ in the relative interior of the common face.

More precisely, we show that incompatible jumps only affect the projections of the traces onto a finite number of $\G$-dependent subspaces, and we establish estimates for these projections.

Given $W$ a vector subspace of $\Rn$, we denote by $\Pi_W$ the matrix associated to the projection onto $W$.
It acts on elements of $\Mn$ by matrix multiplication on the left, i.e., columnwise.
\begin{remark}
\label{r-projection}
We often use the following basic fact:
the (columnwise) projection of any matrix $B\in \Mn$
onto any nontrivial subspace $W\neq \{0\}$ of $\Rn$ obeys
		$$
		|\Pi_W B|\geq 1-\dist(B,\On).
		$$
Namely, we choose $R\in\On$ such that $\dist(B,\On)=|B-R|$, $w\in W$ with unit norm, and set $v:=R^Tw$. Then
$|v|=1$, $w=\Pi_WRv$, and
\[
|\Pi_W Bv|=|w- \Pi_W Rv+\Pi_W B v| \geq |w|-|\Pi_W (B-R)v| \geq 1-\dist(B,\On).
\]
	\end{remark}
	
\begin{lemma}\label{cor:altrotecnico}
	With the assumptions and the notation of Lemma~\ref{le:1409240732},  let
$W_{i,k}:=( \ker(\Id-G^{-1}_k G_i))^\perp$. Then
	there exists $\widehat{C}_\G>0$, depending only on $\G$  and $N$, such that, for every
$h,i,k\in \{1,\dots, N\}$, 
it holds that
	\begin{equation}\label{stimalemmaiii}
\max_{x \in  \partial T \cap  \partial T'}\Big( \left|\Pi_{W_{i,k}}\beta_T(x)\right|+ \left|\Pi_{W_{i,k}}G_h^{-1}
\beta_{T'}(x)\right| \Big)\leq \frac{c_1}{\widehat{C}_{\G}} \tau_\e \big( |\nabla \beta_T| + |\nabla \beta_{T'}| \big).
	\end{equation}
	\end{lemma}
	\begin{proof} We define
	\begin{equation}\label{minautoval}
		 \widetilde{C}_{\G}:=\min_{G\in \G\sm \{\Id\}} \min \{ |(\Id-G) z|\colon z\in \Sn \cap ( \ker(\Id-G))^\perp \}.
	\end{equation} 
We fix $x \in  \partial T \cap  \partial T'$, $h, i,k\in \{1,\dots, N\}$, and write $W=W_{i,k}$. For any $z\in \R^d$,
by~\eqref{minautoval}
\[
|\Pi_W z|\le \frac1{\widetilde{C}_{\G}}
	|(\Id-G^{-1}_k G_i) \Pi_W z|
=\frac1{\widetilde{C}_{\G}}
	|(\Id-G^{-1}_k G_i) z|.
\]
Applying this to the columns $z_l:=\beta_T(x)e_{l}$,
$l \in \{1,\dots, d\}$, squaring and summing over $l$, and then using
\eqref{1709241738}, we obtain
\begin{equation}\label{1410240936}
|\Pi_W\beta_T(x)|\leq \frac{1}{{\widetilde{C}_{\G}}}
|(\Id-G^{-1}_k G_i)\beta_T(x)|
\leq
 \frac{C_N c_1}{{\widetilde{C}_{\G}}}
\tau_\e \big( |\nabla \beta_T| + |\nabla \beta_{T'}| \big).
		\end{equation}
Since $G_h \in \On$ and $\Pi_W$ is a projection,
\begin{equation*}
\left|\Pi_W\big(G_h^{-1}\beta_{T'}(x)- \beta_T(x)\big)\right| \le
	|G_h^{-1}\beta_{T'}(x)- \beta_T(x)|=|\beta_{T'}(x)- G_h\beta_T(x)|.
\end{equation*}
		Collecting the two estimates above, from \eqref{1409240734} and \eqref{1410240936} we deduce
		\begin{equation*}
			|\Pi_WG_h^{-1}\beta_{T'}(x)|\leq |\Pi_W\beta_T(x)| + |\beta_{T'}(x)- G_h\beta_T(x)| \leq \frac{c_1}{\widehat{C}_{\G}} \tau_\e \big( |\nabla \beta_T| + |\nabla \beta_{T'}| \big),
		\end{equation*}
		for a suitable $\widehat{C}_{\G}$. This concludes the proof.
	\end{proof}
	
We complete the argument by showing that the incompatible jumps affect only projections onto the subspaces $W_{i,k}$ introduced in Lemma~\ref{cor:altrotecnico}.
\begin{remark}\label{remarkGso2simple}
The situation, here and in the rest of this section, is much simpler if $\G\subset \SO(2)$. Indeed, in this  case also $G_k^{-1}G_i\in \SO(2)$ for any $i$, $k$.
 If it is the identity, then $W_{i,k}=\{0\}$; otherwise $W_{i,k}=\R^2$.
\end{remark}

\begin{lemma}\label{le:proiezionisuiker}
With the assumptions and notation of Lemma~\ref{le:1409240732}, let 
$ K:=\bigcap_{h,i =1}^N \ker(\Id-G_h^{-1} G_i)$.
		Then for any $h \in \{1,\dots, N\}$
				\[
\Pi_K\beta_{T}= \Pi_KG^{-1}_h \beta_{T'} \quad\text{ in }\partial T \cap  \partial T'.
		\]
	\end{lemma}
\begin{proof}
Let $x= \sum_{k=1}^N \lambda_k \alpha_k$ with $\sum_{k=1}^N \lambda_k=1$, $\lambda_k\in[0,1]$, so that
$x \in \partial T \cap  \partial T'$ and
\[
\beta_{T'}(x)=\sum_{k=1}^N \lambda_k \beta_{T'}(\alpha_k),\quad \beta_T(x)=\sum_{k=1}^N \lambda_k \beta_T(\alpha_k)=\sum_{k=1}^N \lambda_k G^{-1}_k\beta_{T'}(\alpha_k).
\]
Then,  for any $z \in K$
		and 	$h\in \{1,\dots, N\}$, $l \in \{1,\dots, d\}$
			\begin{equation*}
				\begin{split}
z\cdot \beta_{T}(x)e_{l}&=\sum_{k=1}^N \lambda_k z\cdot G^{-1}_k\beta_{T'}(\alpha_k)e_l
 = \sum_{k=1}^N \lambda_k (G_k z)\cdot \beta_{T'}(\alpha_k)e_l \\ &= \sum_{k=1}^N \lambda_k (G_h z)\cdot\beta_{T'}(\alpha_k)e_l= (G_h z)\cdot\beta_{T'}(x)e_l =z\cdot  G_h^{-1}\beta_{T'}(x)e_l ,
				\end{split}
			\end{equation*}
where in the third step we used that
$z \in K$ implies $G_k z=G_h z$.
As $z \in K$ and $l \in \{1,\dots,d\}$ are arbitrary, we conclude the proof.
		\end{proof}

\subsection{Construction of a map to eliminate the jumps}
\label{secconstrmapclose}
The aim of the next part is to construct the Lipschitz map $\Phi$
that eliminates the jumps contained in one of finitely many subspaces,
with both traces having a small projection onto the relevant subspace.
This is done in Proposition~\ref{propfromWtoPhi} below.
The construction is based on an iterative procedure that composes
a number of maps, each of which deals with one subspace.

The individual maps are constructed in Lemma~\ref{lemmaphionespace}.
The key idea is to fix an orthonormal basis $O$ of the relevant space $W$
and then shift each coordinate towards zero, so that the resulting map is
piecewise affine and all coordinates whose absolute value is smaller than
$\delta$ become zero.
The components orthogonal to $W$ are not touched.
These maps depend on the choice of $O$; therefore, they are labeled by $O$ rather than by $W$.

The maps $\varphi_O$ do not commute, and the maps applied first might destroy the structure of the jumps that are to be treated later.
This, however, can only happen if the components of the traces along some vectors of $O$ are small. We address this by inserting additional subspaces.
We introduce an algebraic notion of closure for sets of orthonormal families in $\Rn$ (see Definition~\ref{defONB}), which ensures that,
after iterating over the resulting closed family, all error terms can eventually be eliminated.

Lemma~\ref{lemmaconstrONB} establishes general properties of sets of orthonormal families.
Lemma~\ref{lemmaconstrPhiONB} contains the main construction, starting from a closed set of orthonormal bases. Combining all these ingredients,
the final construction is obtained in Proposition~\ref{propfromWtoPhi}. It depends on the family of spaces and on a small parameter $\delta$ that quantifies the ``smallness'' mentioned above.

\begin{definition}\label{defONB}
Let $\ONF$ be the set of orthonormal families in $\R^d$.

A finite subset $\calO\subset \ONF$ is closed if the following holds:
If $O, O'\in\calO$, $\# O\le \# O'$, then 
for any $S\subset O$ there is
$\hat O\in \calO$ such that
$\spa(\hat O)=\spa(S\cup O')$.
\end{definition}

A key property of this definition is that the cardinalities of $O$ and
$O'$ are ordered. Either
$\spa(O')=\spa(S\cup O')$, in which case we can take $\hat O=O'$ and the
condition is automatically satisfied, or the latter span is strictly larger than the
former, in which case $\#\hat O>\#O'$.
Therefore, for a given pair $O,O'$, the closure condition can be enforced
by adding to $\calO$ sets whose cardinality is strictly larger than those
of both $O$ and $O'$.
This strategy is implemented in Lemma~\ref{lemmaconstrONB}\ref{lemmaconstrONBW}.

\begin{lemma}\label{lemmaphionespace}
 Let $O \in  \ONF$, $\delta\ge 0$. Then there is $\varphi_{O,\delta}\in \Lip(\R^d;\R^d)$ such that
\begin{equation}\label{eqpropprojphiW}
 \text{ if } |\Pi_Wx|\le\delta \text{ then }
 \varphi_{O,\delta}(x)=\Pi_{W^\perp}x,
 \quad \text{where } W:=\spa (O),
\end{equation}
\begin{equation}\label{eqvarphiminusid}
\varphi_{O,\delta}(0)=0, \hskip1cm
\Lip(\varphi_{O,\delta})\le 1, \hskip1cm |\varphi_{O,\delta}(x)-x|\le \sqrt d\,  \delta,
\end{equation}
and
\begin{equation}\label{eqpropprojphiWxy2}
\text{ if $|x-y|\le 2\delta$ then }
\varphi_{O,\delta}(x)-
 \varphi_{O,\delta}(y)-(x-y)\in
 \spa\{\nu\in O:
 |x\cdot \nu|\wedge |y\cdot\nu|  \le \delta\}.
\end{equation}
\end{lemma}
\begin{proof}
 
For $\delta>0$ we define $\varphi_\delta:\R\to\R$ by
\begin{equation}
 \varphi_\delta(t):=\begin{cases} t+\delta, & \text{ if } t<-\delta,\\
              0, & \text{ if } -\delta\le t\le\delta,\\
              t-\delta, &\text{ if } t>\delta.
             \end{cases}
\end{equation}
For $\nu\in \Sn$ we define $\varphi_{\nu,\delta}:\R^d\to\R^d$ by
\begin{equation}
 \varphi_{\nu,\delta}(x):=x+(\varphi_\delta(x\cdot\nu)-x\cdot \nu)\nu.
\end{equation}
We finally set
\begin{equation}\label{eqdefphiWdelta}
 \varphi_{O,\delta}(x):=x+\sum_{\nu\in O}(\varphi_\delta(x\cdot\nu)-x\cdot \nu)\nu.
\end{equation}
We remark that, fixing any ordering of $O$, one can write
 $\varphi_{O,\delta}=\varphi_{\nu_1,\delta}\circ
  \varphi_{\nu_2,\delta}\circ
  \dots\circ
  \varphi_{\nu_k,\delta}$,  where $O=\{\nu_1, \dots, \nu_k\}$.  Indeed, orthogonality of the directions implies commutativity of the $\varphi_{\nu,\delta}$.

Since $O$ is orthonormal, $\varphi_{O,\delta}(x)=\Pi_{W^\perp}x+\sum_{\nu\in O}\varphi_\delta(x\cdot\nu)\nu$. If $|\Pi_Wx|\le\delta$, then $|x\cdot\nu|\le\delta$ and hence $\varphi_\delta(x\cdot\nu)=0$ for all $\nu\in O$, which gives \eqref{eqpropprojphiW}. Obviously $\varphi_{O,\delta}(0)=0$. As $\varphi_\delta$ is $1$-Lipschitz and $|\varphi_\delta(t)-t|\le\delta$ for all $t$,
\[
|\varphi_{O,\delta}(x)-\varphi_{O,\delta}(y)|^2=|\Pi_{W^\perp}(x-y)|^2+\sum_{\nu\in O}|\varphi_\delta(x\cdot\nu)-\varphi_\delta(y\cdot\nu)|^2\le|x-y|^2
\]
and
\[
|\varphi_{O,\delta}(x)-x|^2=\sum_{\nu\in O}|\varphi_\delta(x\cdot\nu)-x\cdot\nu|^2\le d\,\delta^2,
\]
which proves \eqref{eqvarphiminusid}.
Finally, $\varphi_{O,\delta}(x)-\varphi_{O,\delta}(y)-(x-y)=\sum_{\nu\in O}\alpha_\nu\nu$ with $\alpha_\nu:=g(x\cdot\nu)-g(y\cdot\nu)$, where $g(t):=\varphi_\delta(t)-t$ equals $\delta$ on $(-\infty,-\delta]$ and $-\delta$ on $[\delta,\infty)$.
Let $\nu\in O$ with $|x\cdot\nu|>\delta$ and $|y\cdot\nu|>\delta$. If $x\cdot\nu$ and $y\cdot\nu$ have the same sign, then $\alpha_\nu=0$; otherwise $|x-y|\ge|(x-y)\cdot\nu|=|x\cdot\nu|+|y\cdot\nu|>2\delta$. Therefore, if $|x-y|\le2\delta$, then $\alpha_\nu=0$ for all $\nu\in O$ with $|x\cdot\nu|\wedge|y\cdot\nu|>\delta$, which is \eqref{eqpropprojphiWxy2}.

In the case $\delta=0$ it suffices to take the identity map.
\end{proof}

\begin{lemma}\label{lemmaconstrONB}
The following holds.\begin{enumerate}
 \item \label{lemmaconstrONBW}
Given a finite set $\calO\subset \ONF$, there
is a finite closed subset $\calO_*\subset \ONF$ such that
$\calO\subset\calO_*$.

\item\label{lemmaconstrONBtogli} If $\calO$ is closed, 
and $O\in \calO$ is such that
$\#O\le \# O'$ for any $O'\in \calO$, 
then $\calO\setminus \{O\}$ is closed.
\end{enumerate}
\end{lemma}

\begin{proof}
We first prove~\ref{lemmaconstrONBW}.
We define a map $\calB:\ONF\times\ONF\to\ONF$ by extending orthonormal families as follows. For any $O,S\in\ONF$, we fix
$\calB(O,S)\in\ONF$ such that
\begin{equation}
 O\subset \calB(O,S), \quad \spa (\calB(O,S))=\spa(O\cup S).
\end{equation}
Given a finite set $\calO\subset \ONF$, we define $\calE\calO\subset \ONF$ by
\begin{equation}
 \calE\calO:=\{ \calB(O,S): O,O'\in\calO, \# O'\le \#O, S\subset O'\}.
\end{equation}
From $\calB(O,O)=O$ we obtain $\calO\subset \calE\calO$.
If $\calE\calO=\calO$, then $\calO$ is closed (the converse is not true, since there might be different choices of basis for some of the spaces). 

For $\calO\subset \ONF$, $h\in\N$, we write
\begin{equation}
 \calO_{\le h}:=\{O\in \calO: \#O\le h\}.
\end{equation}
We shall show below that for any $h$
\begin{equation}\label{eqcalEh}
(\calE^{h+1}\calO)_{\le h}=(\calE^h\calO)_{\le h}. \end{equation}
We first observe that this property for $h=d$ means that $\calE (\calE^d\calO)=\calE^d\calO$, so that $\calO_*:=\calE^d\calO$ is closed, which would conclude the proof.

It remains to prove \eqref{eqcalEh}. We do this by induction on $h$.
For $h=0$, there are two cases: either $\emptyset\in\calO$, and then it is also in $\calE\calO$, or $\emptyset\not\in\calO$, and then it is also not in $\calE\calO$.

Assume \eqref{eqcalEh} holds for $h-1$, we need to prove it for $h$.
One inclusion follows immediately from the fact that $\hat\calO\subset \calE \hat \calO$ for any $\hat\calO$.
To prove the other inclusion, assume that there is $B\in \calE^{h+1}\calO\setminus \calE^h\calO$
with $\# B\le h$. Then $B=\calB(O,S)$ for 
some $O, O'\in \calE^h\calO$, $S\subset O'$, $\# O'\le \# O$. We know that $O\subset B$.
If $\#O =h$, then $B=O\in \calE^h\calO$, a contradiction. Therefore $\#O'\le \#O<h$. By the inductive assumption,
\begin{equation}
O, O'\in 
(\calE^{h}\calO)_{\le h-1}=(\calE^{h-1}\calO)_{\le h-1}
\subset \calE^{h-1}\calO.
\end{equation}
By the definition of $\calE$, this implies
\begin{equation}
 B=\calB(O,S)\in \calE (\calE^{h-1}\calO)
 =\calE^{h}\calO,
\end{equation}
also a contradiction. This concludes the proof of \eqref{eqcalEh}.

To prove \ref{lemmaconstrONBtogli}, let $O_1,O_2\in\calO\setminus\{O\}$ with $\#O_1\le\#O_2$, and $S\subset O_1$. Since $\calO$ is closed, there is $\hat O\in\calO$ with $\spa\hat O=\spa(S\cup O_2)$. If $\hat O\ne O$ we are done. If $\hat O=O$, then $\dim\spa(S\cup O_2)=\#O\le\#O_2$, hence $\spa(S\cup O_2)=\spa O_2$, and $O_2$ itself has the required property.
\end{proof}

\begin{lemma}\label{lemmaconstrPhiONB}
For any $C_0\ge 1$, $n\in\N$, there is $C_1=C_1(C_0,n)$
(implicitly depending on $d$) such that the following holds. If $\delta>0$, $\calO\subset \ONF$ is closed,
$\#\calO=n$, and
\begin{equation}\label{eqchoiceCSSa}
 |x|\le C_0(|\Pi_{\spa S} x|+ |\Pi_{\spa S'} x|)
 \quad\text{ for all $x\in \spa(S\cup S')$,
 $S\subset O\in \calO$, $S'\subset O'\in \calO$,}
\end{equation}
then there is $\Phi:\R^d\to\R^d$ which is the composition of $n$ functions of the type defined in \eqref{eqdefphiWdelta}, in the sense that
 \begin{equation}\label{eqPhicirc}
  \Phi=\varphi_{O_1, \delta_1}\circ \dots \circ
  \varphi_{O_n,\delta_n} \quad\text{ for some } O_i\in \calO, \delta_i\ge 0,
 \end{equation}
 and obeys
 \begin{equation}\label{eqPhiinduct1}
|\Phi(x)-x|\le C_1(C_0,n) \delta
\quad\text{ for any $x\in\R^d$},
 \end{equation}
as well as, for any
$x,y\in \R^d$ and $O\in \calO$,
\begin{equation}\label{eqassWixyO}
\text{if } x-y\in W:=\spa (O) \quad \text{ and }\quad
|\Pi_{W}x|\vee|\Pi_{W}y|\le\delta,
\text{ then }
\Phi(x)=\Phi(y).
\end{equation}
 \end{lemma}
\begin{proof}
If $\calO=\emptyset$ then $\Phi(x)=x$, $C_1=0$ will do, if $\emptyset\in \calO$ we can eliminate this element without changing $\Phi$. Therefore we can assume that $\calO$ is not empty, and its elements are not empty.

The proof is by induction on $n$.
 If $n=1$, then there is only one orthonormal family, call it $O$, and
 the function
  $\varphi_{O,\delta}$ from Lemma~\ref{lemmaphionespace} has the desired properties.  Namely,~\eqref{eqPhiinduct1} with $C_1(C_0,1):=\sqrt d$ follows from the third of
  \eqref{eqvarphiminusid}.
  In turn, for any $x,y$ with
  $x-y\in W=\spa O$ and $|\Pi_Wx|\vee |\Pi_Wy|\le\delta$
    by
  \eqref{eqpropprojphiW}
  we have $\varphi_{O,\delta}(x)-\varphi_{O,\delta}(y)=\Pi_{W^\perp} (x-y)$, and therefore $\varphi_{O,\delta}(x)-\varphi_{O,\delta}(y)=0$. This proves~\eqref{eqassWixyO}.

\newcommand\Omin{O_\mathrm{min}}
We consider $n>1$ and assume that the lemma holds for $n_*:=n-1$.
Choose $\Omin\in \calO$ with minimal cardinality, that is, $\#\Omin\leq \#O$ for every $O\in \calO$. By
Lemma~\ref{lemmaconstrONB}\ref{lemmaconstrONBtogli}
the family $\calO_*:=\calO\setminus \{\Omin\}$ is closed;
since $\calO_*\subset \calO$ it satisfies \eqref{eqchoiceCSSa} with the same $C_0$.
We set $\delta_*:=C_2(C_0,n) \delta $
where $C_2(C_0,n)>0$ will be chosen below, after~\eqref{eqPiWstxstfin}.
By the inductive assumption, the lemma applied to  $\calO_*$, $n_*$, and $\delta_*$ gives a map $\Phi_*:\R^d\to\R^d$ with properties~\eqref{eqPhicirc}, \eqref{eqPhiinduct1} and \eqref{eqassWixyO}.
We set
\begin{equation}\label{01072037}
 \Phi:=\Phi_*\circ \varphi_{\Omin, \delta}
\end{equation}
and show that it also has these three properties.
Condition \eqref{eqPhicirc} is immediate. To obtain~\eqref{eqPhiinduct1}, for any $x\in\R^d$ we set $x_*:=\varphi_{\Omin, \delta}(x)$ and write
 \begin{equation}
  |\Phi(x)-x|\le |\Phi_*(x_*)-x_*|+|\varphi_{\Omin,\delta}(x)-x|
  \le  C_1(C_0,n-1) \delta_* + \sqrt d \delta
 \end{equation}
 where we used~\eqref{eqPhiinduct1} and the
 last inequality in~\eqref{eqvarphiminusid}. This proves~\eqref{eqPhiinduct1} with $C_1(C_0,n):=C_1(C_0,n-1) C_2(C_0,n) + \sqrt d $.

To conclude, it suffices to fix $x,y\in\R^d$, $O'\in\calO$ with
\begin{equation}\label{eqassWixyOpr}
x-y\in \spa O' \quad \text{ and }\quad
|\Pi_{\spa O'}x|\vee|\Pi_{\spa O'}y|\le\delta,
\end{equation}
which imply $|x-y|\le2\delta$,
and to prove that $\Phi(x)=\Phi(y)$. We set
\begin{equation}\label{01072015}
x_*:=\varphi_{\Omin, \delta}(x),\quad y_*:=\varphi_{\Omin, \delta}(y).
\end{equation}
From~\eqref{eqpropprojphiWxy2}
 we obtain
\begin{equation}\label{eqvarphiwdeltav}
 x_*-y_*=
 x-y+v, \quad
 v\in \spa(S),\quad
 S:=\{\nu\in \Omin:  |x\cdot \nu|\wedge |y\cdot \nu| \le \delta\}.
\end{equation}
Let $\hat{W}:=\spa(S\cup O')$.
If $\hat{W}=\spa \Omin$, then minimality of $\Omin$  implies
$\dim \hat{W}\le \#O'$,
and since $\spa  O'\subset \hat{W}$
we have $\spa O'=\hat{W}=\spa \Omin$, and~\eqref{eqassWixyOpr} holds with $\Omin$ in place of $O'$. As in the $n=1$ case,
\eqref{eqpropprojphiW} and
\eqref{eqvarphiminusid} imply
$x_*=y_*$ and we are done.

It remains to treat the case
$\hat{W}\ne \spa \Omin$.
Since $\calO$ is closed, there is $\hat{O}\in\calO$ such that
$\spa \hat{O}=\hat{W}$. Since $\hat{W}\ne\spa \Omin$, necessarily $\hat{O}\in \calO_*$.
Recalling the definition of $\hat{W}$, the first of
\eqref{eqassWixyOpr}
and \eqref{eqvarphiwdeltav},
\begin{equation*}
x_*-y_*=x-y+v \in \spa (O'\cup S)=\hat{W}.
\end{equation*}
To obtain the bound on $|\Pi_{\hat{W}}x_*|$ we recall that by~\eqref{eqchoiceCSSa}
\begin{equation}\label{eqprojspa}
 |w|\le C_0 (|\Pi_{\spa O'} w|+  |\Pi_{\spa S} w|)
 \quad\text{ for any $w\in \hat{W}$}.
\end{equation}
By~\eqref{eqvarphiminusid}
and  the second of~\eqref{eqassWixyOpr} we have
$|x-x_*|\le \sqrt d\delta$ and
$|\Pi_{\spa O'} x|\le \delta$, respectively.
From the definition of $S$ in~\eqref{eqvarphiwdeltav} and $|x-y|\le2\delta$ one obtains that
$|x\cdot \nu|\le 3\delta$ for any $\nu\in S$ (it suffices to separate two cases, either $|x\cdot\nu|\le\delta$, or
$|x\cdot\nu|\le |y\cdot\nu|+|x-y|\le 3\delta$),
so that $|\Pi_{\spa S} x|\le 3\sqrt d \delta$.
Using the triangle inequality and then~\eqref{eqprojspa} for $w:=\Pi_{\hat W} x$ gives
\begin{equation}\label{eqPiWstxstfin}
 |\Pi_{\hat{W}}x_*|\le|x-x_*|+
  |\Pi_{\hat{W}}x|\le|x-x_*|+
 C_0(|\Pi_{\spa O'}x|
+ |\Pi_{\spa S}x|)
 \le (\sqrt d + C_0(1+3\sqrt d)) \delta .
\end{equation}
The same holds for $y_*$.
We set $C_2(C_0, n):=\sqrt d + C_0(1+3\sqrt d)$ and observe
that~\eqref{eqassWixyO} for $\Phi_*$, $x_*$, $y_*$, $\hat O$, and $\delta_*$ implies
$\Phi_*(x_*)=\Phi_*(y_*)$, which concludes the proof.
\end{proof}
We are finally ready to obtain the main result of this section.
\begin{proposition}\label{propfromWtoPhi}
 Let  $W_1, \dots, W_n$ be vector subspaces of $\R^d$, $m\in\N$.
Then there is $C=C(d,W_1, \dots, W_n)>0$  such that for any $\delta>0$ there is  $\Phi\in\Lip(\R^{d\times m};\R^{d\times m})$ such that
 \begin{equation}\label{eqPhiLipLinft}
\Phi(0)=0, \quad  \Lip(\Phi)\le 1, \quad |\Phi(x)-x|\le C\delta \sqrt m,
 \end{equation}
and the following is true: If $x,y\in \R^{d\times m}$ are such that
\begin{equation}\label{eqassWixy}
 |\Pi_{W_i}x|\vee|\Pi_{W_i}y|\le\delta, 
 \quad
x-y\in W_i\otimes \R^m \quad \text{for some $i\in \{1,\dots, n\}$  }
\end{equation}
then $\Phi(x)=\Phi(y)$.
\end{proposition}
\begin{proof}
Assume the statement holds for $m=1$, and let $\Phi_1$ be the result. Then one easily checks that $\Phi(x):=\sum_{j=1}^m \Phi_1(x e_j)\otimes e_j$ obeys the claim.

To prove the assertion for $m=1$,
we fix an orthonormal basis $O_i$ of
each $W_i$.
Let $\calO':=\{O_1, \dots, O_n\}$. By
Lemma~\ref{lemmaconstrONB}\ref{lemmaconstrONBW} there is
$\calO$ closed that contains $\calO'$.
We define
\begin{equation}\label{eqchoiceCSS2}
C_0:=\max \{C(S,S'): S\subset O\in \calO, \,\, S'\subset O'\in \calO\},
\end{equation}
where
\begin{equation}\label{eqchoiceCSS1}
C(S,S'):=\max \Bigl\{\frac{|x|}{|\Pi_{\spa S} x|+ |\Pi_{\spa S'} x|}: x\in \spa(S\cup S'), |x|=1\Bigr\},
\end{equation}
with $C(\emptyset,\emptyset)=1$. The first maximum exists because there are finitely many choices, the second by continuity and compactness.

We now apply Lemma~\ref{lemmaconstrPhiONB} to
$\calO$, $C_0$, and $n':=\#\calO$.
 The first two properties  in \eqref{eqPhiLipLinft} follow from~\eqref{eqPhicirc}
 and Lemma~\ref{lemmaphionespace}: indeed, $\varphi_{O,\delta}(0)=0$,  $\Lip(\varphi_{O,\delta})\le1$, and the same holds for the composition. The other properties are~\eqref{eqPhiinduct1} and~\eqref{eqassWixyO}.
\end{proof}

\subsection{The clean-up lemma}\label{sec:cleanup}

The main result of this section is the clean-up lemma, Lemma~\ref{lemma-essential}, which is based on the algorithm for closing small jumps obtained above in Proposition~\ref{propfromWtoPhi}.
One key ingredient is the localization to regions where $\beta$ is close to rotations and therefore its projections are not small.
To preserve the boundary data on the additional internal boundaries, we use a further one-dimensional modification of functions of bounded variation, which we present first in Lemma~\ref{le:modificacomponenteunilaterale}. Using this, we give the local construction in Lemma~\ref{lemma-essential-internal} and conclude the section with the proof of Lemma~\ref{lemma-essential}.

\begin{lemma}
\label{lemma-essential}
Let $W_1,\dots,W_n$ be subspaces of $\Rn$.
Then there are $\gamma_0$, $\ol C>0$
such that the following holds.
Assume
$ \gamma\in (0,\gamma_0]$ and
$\beta\in \SBV(I;\Mn)$, with
$I\subset\R$ a bounded open interval,
$\sharp J_\beta<+\infty$, such that
for any $t\in J_\beta$
\begin{equation}
\label{eq-lemma-ess}
|\Pi_{W_i}\beta^{+}(t)|\vee
|\Pi_{W_i}\beta^{-}(t)|\leq \gamma \quad \text{ and}  \quad \beta^+(t)- \beta^-(t)\in W_i\otimes \R^d
\quad\text{for some $i\in \{1,\ldots, n\}$}.
\end{equation}
Then there exists a function $\tbeta\in W^{1,1}(I;\Mn)$ such that
\begin{equation}
\label{eq-lemma-ess-tesi}
|\D \tbeta|\leq (1+\ol C  \gamma)|\D \beta|, \quad |\beta-\tbeta|\leq \ol C\gamma
(1+|\beta|), \quad
\dist(\tbeta,\On)\le (1+\ol C\gamma)
\dist(\beta,\On).
\end{equation}
The first bound in~\eqref{eq-lemma-ess-tesi} is an inequality between measures, and implies 
$|\tbeta'|\leq (1+\ol C  \gamma)|\beta'|$. The others can be interpreted pointwise.
\end{lemma}

We start with the preliminary results.
\begin{lemma}\label{le:modificacomponenteunilaterale}
Let $C_0\ge 1$.  Then there are $C_1>0$ and $\gamma_1>0$ such that for any $\gamma\in(0,\gamma_1]$,
any bounded open interval $I\subset\R$, any
$f \in BV(I; \R^m)$ with  $\frac1{C_0}\le |f(a)|\le C_0$,  $|f(b)|\le C_0 \gamma$,
where $a$ and $b$ are the endpoints of $I$,
there exists $\hf\in BV(I; \R^m)$ with $\hf(a)=f(a)$, $\hf(b)=0$, and
\begin{equation}\label{eqmodificacomp}
|\D \hf|\leq (1+C_1 \gamma )|\D f|, \quad |f-\hf|\leq C_1\gamma (1+|f|).
\end{equation}
\end{lemma}
As usual, values on $\partial I$ are understood in the sense of traces.
\begin{proof}
Let
$\gamma_1:=1/(2C_0^2)$ and $C_1:=2C_0^3$.
We define
\begin{equation}
 v:=\frac{f(b)-f(a)}{|f(b)-f(a)|^2},
\end{equation}
so that $|v|\le  2C_0$,
and then
\begin{equation}
 \hf(t):=f(t)-f(b) v\cdot (f(t)-f(a)).
\end{equation}
Clearly, $\hf(a)=f(a)$ and $\hf(b)=0$.
We estimate
\begin{equation}
 |\D\hf-\D f|\le |f(b)|\, |v|\,|\D f|\le  2 C_0^2  \, \gamma \, |\D f|
\end{equation}
and
\begin{equation}
 |\hf-f|\le |f(b)|\, |v|\,|f-f(a)|\le   2C_0^2 \,    \gamma(C_0+|f|)
\le 2 C_0^3 \,    \gamma(1+|f|).
\end{equation}
\end{proof}

\begin{lemma}
\label{lemma-essential-internal}
Let $W_1,\dots,W_n$ be subspaces of $\Rn$.
Then there are $\gamma_2,  C_2>0$
such that the following holds.
Assume
$ \gamma\in (0,\gamma_2]$ and
$\beta\in \SBV((t_0,t_1);\Mn)$ obey~\eqref{eq-lemma-ess},
$\sharp {J_\beta}<+\infty$,
and
\begin{equation}\label{f:distj1d}
\dist(\beta^+(t),\On)\wedge
\dist(\beta^-(t),\On)>3/4
\text{ for any } t\in J_\beta.
\end{equation}
Then there exists $\tbeta\in W^{1,1}((t_0,t_1);\Mn)$ such that
\begin{equation}
\label{eq-lemma-ess-tesi-int}
|\D \tbeta|\leq (1+C_2 \gamma)|\D \beta|, \quad |\beta-\tbeta|\leq C_2\gamma
(1+|\beta|),
\end{equation}
and \begin{equation}\label{eqbdry12}
 \text{ if }t\in \{t_0,t_1\} \text{ is such that
} \dist(\beta(t),\On)\le 1/2, \text{ then }\widetilde\beta(t)=\beta(t).
\end{equation}
\end{lemma}

\begin{proof}
If $J_\beta=\emptyset$ it suffices to set $\tbeta=\beta$, therefore we can  assume $J_\beta\ne\emptyset$.
By Proposition~\ref{propfromWtoPhi} with $m=d$ and $\delta=\gamma$ there is a 1-Lipschitz map $\Phi:\Mn\to\Mn$ such
that $\Phi(\beta^+(t))=\Phi(\beta^-(t))$ for all $t\in J_\beta$ (so $\Phi\circ\beta\in W^{1,1}$),
and
\begin{equation}\label{10050745}
|D(\Phi\circ\beta)|\le |D\beta|, \quad |\Phi\circ\beta-\beta|\le C\gamma,
\end{equation}
with $C=C(d,\{W_i\})$.
These bounds imply \eqref{eq-lemma-ess-tesi-int}.
It remains to modify  $\Phi\circ \beta$
so that it also obeys
\eqref{eqbdry12}.
Let
\begin{equation*}
 a:=\inf\{t\in (t_0,t_1):
 \dist(\beta(t),\On )\ge\frac34\}, \quad
 b:=\sup\{t\in (t_0,t_1):
 \dist(\beta(t),\On )\ge\frac34\}.
\end{equation*}
From~\eqref{f:distj1d} and $J_\beta\ne\emptyset$ one obtains that $a$ and $b$ are well defined, and that $J_\beta\subset (a,b)$; in particular, the precise representative of $\beta$ is continuous at $a$ and $b$.

We treat $t_1$ explicitly, the other side is analogous.
If $\dist(\beta(t_1),\On)>1/
2$, then \eqref{eqbdry12} is vacuous on this side,
and we can use $\tbeta_1:=\Phi\circ\beta$ on $(b,t_1)$.
Otherwise,
$\dist(\beta(t_1),\On)\le1/
2$ implies $b<t_1$. We define
\begin{equation*}
f_1:=\beta-(\Phi\circ \beta)(b)\in \SBV((b,t_1);\Mn).
\end{equation*}
By~\eqref{10050745},
$|f_1(b)|\le C\gamma$.
We shall choose later
$\gamma_2\le 1/(8C)$, so that
\begin{equation}
 |f_1(t_1)|\le2\sqrt d+
\dist(\beta(t_1),\On)+\dist(\Phi(\beta(b)),\On)
\le 2\sqrt d +\frac12+C\gamma+\frac34
\le 2\sqrt d+2
\end{equation}
and
\begin{equation}
 |f_1(t_1)|\ge
\dist(\Phi(\beta(b)),\On)-\dist(\beta(t_1),\On)
\ge \frac34-C\gamma-\frac12
\ge\frac18.
\end{equation}
Let $C_1$, $\gamma_1$ be as in
Lemma~\ref{le:modificacomponenteunilaterale} with
$C_0:=C \vee (2\sqrt d+2)\vee 8$. We apply it on the interval $(b,t_1)$ with the roles of the endpoints exchanged: $t_1$ plays the role of the endpoint $a$ in Lemma~\ref{le:modificacomponenteunilaterale} (where $|f_1|\in[1/C_0,C_0]$ and the value is preserved), and $b$ plays the role of the endpoint where $|f_1|<C_0\gamma$ and the modified function vanishes.
We pick $\gamma_2:= (8C)^{-1}\wedge \gamma_1$ and
set $\tbeta_1:=\tilde f_1+(\Phi\circ\beta)(b)$,
where $\tilde f_1$ is the function obtained from
Lemma~\ref{le:modificacomponenteunilaterale}.
Since both $\beta$ and $\tilde f_1$ have no jumps in this segment, we have $\tbeta_1\in W^{1,1}((b,t_1);\Mn)$.
By a similar procedure we construct $\tbeta_0$
in $(t_0,a)$. We finally set
\begin{equation}
 \tbeta:= \begin{cases}
\tbeta_0, & \text{ in } (t_0,a),\\
\Phi\circ \beta, & \text{ in } (a,b),\\
\tbeta_1, & \text{ in } (b,t_1).
\end{cases}
\end{equation}
One easily checks that this function has the desired properties.
 \end{proof}

 \begin{proof}[Proof of Lemma~\ref{lemma-essential}]
From $\beta\in\BV(I;\Mn)$ we obtain $\dist(\beta,\On)\in\BV(I;\R)$. We choose $\lambda\in(1/4,1/2)$ such that
\begin{equation}\label{eqdefAfromIlambda}
 A:=\{t\in I: \dist(\beta(t),\On)>\lambda\},
\end{equation}
defined using the precise representative,
has finite perimeter, so that it can be written as a finite union of open intervals, $A=\bigcup_j I_j$.
 We may assume  that $\gamma_0< 1/4$, so that
the first of \eqref{eq-lemma-ess} and Remark \ref{r-projection} imply
\begin{equation}\label{f:distj1dpf}
\dist(\beta^+(t),\On)\wedge
\dist(\beta^-(t),\On)>3/4
\text{ for any } t\in J_\beta.
\end{equation}
We let $\tbeta_j\in W^{1,1}(I_j;\Mn)$ be the function obtained from Lemma~\ref{lemma-essential-internal} on the interval $I_j$, and then set
\begin{equation}
\tbeta:= \beta\chi_{I\sm A}+\sum_j \tbeta_j \chi_{I_j}\in \SBV(I;\Mn).
\end{equation}
By \eqref{f:distj1dpf} we have  $J_\beta\subset A$.
In each point of $I\cap \partial A$ we have
$\dist(\beta,\On)=\lambda$, therefore by
\eqref{eqbdry12}
$\tbeta$ does not have jumps on $I\cap \partial A$.
Hence $J_{\tbeta}=\emptyset$ and
$\tbeta\in W^{1,1}(I;\Mn)$.

It remains to check~\eqref{eq-lemma-ess-tesi}. On $I\setminus A$ this is immediate. On $A$, the first two follow from~\eqref{eq-lemma-ess-tesi-int}. From
the second of~\eqref{eq-lemma-ess-tesi-int},
\eqref{eqdefAfromIlambda}
and $|\beta|\le \sqrt d + \dist(\beta,\On)$
we obtain
\begin{equation*}\begin{split}
 \dist(\tbeta, \On)
 \le& \dist(\beta, \On)+|\tbeta-\beta|
 \le \dist(\beta, \On)+
 C_2\gamma (1+|\beta|)\\
 \le &
 (1+C_2\gamma(4(1+\sqrt d)+1))
 \dist(\beta, \On)
 \end{split}
\end{equation*}
where we used
that~\eqref{eqdefAfromIlambda} implies
$1\le 4\lambda\le 4 \dist(\beta,\On)$ on $A$.
\end{proof}

\section{Compactness and Lower Bound}\label{sec:complb}
	
The estimates needed for compactness and lower bound are obtained by a slicing procedure.
For a fixed  $\xi\in \SN:=\{ \xi\in\R^N\colon |\xi|=1\}$ and  $A\subset \R^N$ we set
\[
A_y^\xi:=\{t\in\R\colon\ y+t\xi \in A\},
\quad
\Pi_{\xi^\perp}A=\{y\in\R^N\colon y\cdot \xi=0,\ A_y^\xi\neq \emptyset\},
\]
and for any function $u\colon A \to X$ we define  the slices $u_y^\xi\colon A_y^\xi\to X$ by
$u_y^\xi(t):=u(y+t\xi).$

Given  $\zeta\colon \calV_\e \to  \Mno$ and $\beta \in \calA(\zeta)$, we show that, outside an exceptional
set of $y\in \Pi_{\xi^\perp}\Omega_\eps$, the incompatible jumps of $\beta_y^\xi$ are small, and hence
can be cleaned by Lemma \ref{lemma-essential}.

We recall (see \eqref{0805261917}) that we write $\Omega_\varepsilon$ for $\calT_{\e}(\Omega)$ and $\calT_\e$ for $\calT_\e^\Omega$.

\begin{theorem}\label{thm:modificaslices}
There exist $C$,
$\gamma_0$, $\ol C>0$  depending only on $d$, $\G$, $N$, and the constants $c_0$, $c_1$ in \eqref{f:boundstau}, with the following property.
For any
$\varepsilon,\sigma\in (0,1]$,
$\gamma \in (0,\gamma_0]$,
$(\zeta, w)\colon \calV_\e \to  \Mno \times[0,1]$ such that
\begin{equation}\label{thmcomp:2a}
f(\sigma)\le \frac{M_\eps}{\sqrt{\eps}}
\end{equation}
there is
$E'_{\eps,\sigma,\gamma}\subset \Omega_\eps$ which is a
finite union of simplices in $\calT_{\e}$ with
\begin{equation}\label{thmcomp:2}
\hn(\partial E'_{\eps,\sigma,\gamma})\le C \frac{\tau_\varepsilon}{\e}
\bigl(\frac1{\gamma^2 f^{2}(\sigma)}
+\frac1{\sigma^2}\bigr)
\F_\varepsilon^D(\zeta, w)
\end{equation}
and $|\nabla_Tw|\le \sigma/\tau_\eps$ for every $T\in  \calT_\e$ with $T\not\subset E'_{\eps,\sigma,\gamma}$.

Further, writing $E_{\eps,\sigma}:=\bigcup\{T \in \calT_\varepsilon \colon \min_{\mathrm{Vert}(T)} w<\sigma\}$, for any
$(\beta,v) \in \calA(\zeta,w)$,
$\xi \in \SN$ and $\hN$-a.e.\
$y \in (\Pi_{\xi^\perp}\Omega_\varepsilon)\sm
(\Pi_{\xi^\perp} E'_{\eps,\sigma,\gamma})$
there is
$\widehat{\beta}^{\xi,y} \in H^1((\Omega_\varepsilon\sm E_{\eps,\sigma})\xy; \Mn)$ such that
\begin{equation}\label{thmcompcond}
\begin{split}
|(\widehat{\beta}^{\xi,y})'|& \leq (1+\ol C  \gamma )|(\beta\xy)'|, \quad \dG(\widehat{\beta}^{\xi,y},\beta\xy)\leq \ol C\gamma (1+|\beta\xy|), \,\\
&\dist(\widehat{\beta}^{\xi,y},\On)\le (1+\ol C\gamma)\,
\dist(\beta\xy,\On) \quad \text{in }(\Omega_\varepsilon\sm E_{\eps,\sigma})\xy.
\end{split}
\end{equation}
\end{theorem}
\begin{proof}
 The values of $C$, $\gamma_0$, $\ol C$ will be chosen below.

 We define
(recall the notation of Lemma~\ref{cor:altrotecnico})
\begin{equation}\label{f:t1'}
\widehat{\Tau}_{\eps,\sigma,\gamma}:=\Big\{T \in \mathcal{T}_\varepsilon \colon  \min_{\mathrm{Vert}(T)} w \geq \sigma \text{ and }
|\nabla_T \zeta| >\frac{\widehat{C}_\G}{c_1}\frac{\gamma}{\tau_\varepsilon}\Big\}, \
\widehat{\Tau}_{\eps,\sigma,\gamma}':=\Big\{T \in \mathcal{T}_\varepsilon \colon
|\nabla_Tw|\ge
\frac{\sigma}{\tau_\eps}\Big\}.
\end{equation}
Using first
\eqref{f:boundstau} and~\eqref{f:t1'}, then
the definition of $\calF^D_\eps$
in \eqref{0105231047intro}, \eqref{0303241743intro}, \eqref{f:ATd1}, \eqref{f:ATd2}  and~\eqref{thmcomp:2a},
we obtain
\begin{equation*}
\begin{split}
\# \widehat\Tau_{\eps,\sigma,\gamma}\, \tau_\eps^{N-2}\,
\gamma^{2} \eps f^2(\sigma)
\le
C' \sum_{T\in \widehat\Tau_{\eps,\sigma,\gamma}} |T|\, \e \, f^2(\sigma)|\nabla_T\zeta|^2
\le C' \F_\varepsilon^D(\zeta, w).
\end{split}
\end{equation*}
Similarly,
\begin{equation*}
\begin{split}
\# \widehat\Tau_{\eps,\sigma,\gamma}'\, \tau_\eps^{N-2}\,
\sigma^{2} \eps
\le
C' \sum_{T\in \widehat\Tau_{\eps,\sigma,\gamma}'} |T|\, \e  |\nabla_Tw|^2
\le C' \F_\varepsilon^D(\zeta, w).
\end{split}
\end{equation*}
We set $E'_{\eps,\sigma,\gamma}:=\bigcup_{T\in \widehat\Tau_{\eps,\sigma,\gamma}\cup \widehat\Tau'_{\eps,\sigma,\gamma}}
T$.
With~\eqref{f:boundstau}  we obtain
$\hN(\partial T)\le C'' \tau_\eps^{N-1}$ for any $T\in\calT_\eps$, and therefore~\eqref{thmcomp:2}. This defines the constant $C$ in the statement.

We next  construct the modifications $\widehat \beta^{\xi,y}$.
We fix $\xi$ and drop it from the notation.
We first observe that,
for $y$ outside an $\hN$-null set $N_\xi$, we can assume that  for any $t\in \R$, the point $y+t\xi$ belongs to either exactly one simplex of $\Tau^{\R^N}$
(and is then in its interior) or to exactly two (and is then in the relative interior of the shared face). In particular, the function $\beta^\xi_y$ is piecewise affine
on $(\Omega_\eps)^\xi_y$, with finitely many pieces, and all of its jump points
are at the boundary between two contiguous simplices of $\calT_\eps$.

We fix $y \in (\Pi_{\xi^\perp}\Omega_\varepsilon)\sm
(\Pi_{\xi^\perp} E'_{\eps,\sigma,\gamma})\sm N_\xi$
and consider $\beta_y$ as a piecewise affine function
on the set $(\Omega_\eps\setminus E_{\eps,\sigma})_y\subset\R$.
Let $t$ be a jump point of $\beta_y$.
We distinguish two cases.
\begin{enumerate}
 \item\label{enumcpt1dcompatible}
 If $\beta_y^-(t)\in \G\beta_y^+(t)$ we can choose $G(t)\in\G$
(implicitly depending on $y$)
such that  $\beta_y^-(t)=G(t)\beta_y^+(t)$.

 \item If not,
$y+t\xi$ belongs to the common boundary of a pair of
contiguous simplices with
property~\eqref{f:ipsaltobad}. We use the notation of Lemma~\ref{le:1409240732}.
By Lemma~\ref{le:proiezionisuiker} there are finitely many spaces $K_p$, $p=1,\dots, P$, of the form $K_p=\ker(\Id-G^p)$, $G^p\in \G$,
such that  $K:=\cap_p K_p$ has the property
$\Pi_K \beta_y^-(t)=\Pi_K G(t) \beta_y^+(t)$,
where $G(t)$ was defined as any of the $G_h$ from Lemma~\ref{le:proiezionisuiker}.
From Lemma~\ref{cor:altrotecnico}
we also obtain
\begin{equation}
|\Pi_{K_p^\perp} \beta^-_y(t)|
+|\Pi_{K_p^\perp} G(t)\beta^+_y(t)|
\le
  \frac{c_1}{\widehat{C}_{\G}} \tau_\e \big( |\nabla \beta_T| + |\nabla \beta_{T'}| \big)\le 2\gamma
\end{equation}
for any $p$, where in the last step we used
$y+t\xi\not\in E'_{\eps,\sigma,\gamma}\cup E_{\eps,\sigma}$.
Without loss of generality the $K_p$ are distinct, so that $P\le\#\G$.
We set $W:=\sum_p K_p^\perp$. From $(A+B)^\perp=A^\perp\cap B^\perp$ one obtains $W=K^\perp$.
To estimate the projections onto $W$ we use the following elementary fact. For subspaces $V_1,\dots,V_P$ of $\R^d$ with $V:=\sum_pV_p$, the quantity
\[
C(V_1,\dots,V_P):=\max\Bigl\{\frac{|z|}{\sum_p|\Pi_{V_p}z|}\colon z\in V,\ |z|=1\Bigr\}
\]
is finite, because the denominator is continuous and positive on the unit sphere of $V$ (if $\Pi_{V_p}z=0$ for all $p$, then $z\perp V$). Since $\Pi_{V_p}\Pi_V=\Pi_{V_p}$, applying the definition to $\Pi_Vz$ gives $|\Pi_Vz|\le C(V_1,\dots,V_P)\sum_p|\Pi_{V_p}z|$ for all $z\in\R^d$; applying this to the columns, $|\Pi_VB|\le \sqrt d\,C(V_1,\dots,V_P)\sum_p|\Pi_{V_p}B|$ for all $B\in\Mn$.
Each $K_p^\perp$ is of the form $(\ker(\Id-G))^\perp$ with $G\in\G$, so that only finitely many families $(K_p^\perp)_p$ can occur. Therefore
$|\Pi_W\beta^-_y(t)|+|\Pi_WG(t)\beta^+_y(t)|\le C_\calW\gamma$, where $C_\calW:=2\sqrt d\,\#\G\max C(V_1,\dots,V_P)$, the maximum being taken over all families of distinct subspaces of the form $(\ker(\Id-G))^\perp$, $G\in\G$.
\end{enumerate}
We define the finite set of subspaces of $\R^d$
\begin{equation}\label{eqdefcalWSG}
 \calW:=\{ \sum_{G\in S} (\ker (\Id-G))^\perp: S\subset \G,\, S\ne\emptyset\}.
\end{equation}
The argument above shows that for any jump point $t
\in(\Omega_\eps\setminus E_{\eps,\sigma})_y$ of $\beta_y$
there are $G(t)\in\G$ and
$W\in\calW$ with
\begin{equation}\label{eqbetaPiWG}
|\Pi_{W} \beta^-_y(t)|
+|\Pi_{W} G(t)\beta^+_y(t)|
\le C_\calW \, \gamma, \hskip1cm
\beta^-_y(t)-G(t)\beta^+_y(t)\in W\otimes \R^d.
\end{equation}
Case~\ref{enumcpt1dcompatible} corresponds to the choice $W=\{0\}$, which is obtained picking $S=\{\Id\}$ in~\eqref{eqdefcalWSG}.

At this point we are ready to start the construction.
If there is no jump point, it suffices to take $\widehat\beta^{\xi,y}=\beta_y$.
Otherwise, let $t_1<t_2<\dots< t_J$
be the jump points of $\beta_y$ in $(\Omega_\eps\setminus E_{\eps,\sigma})_y$, set $t_{J+1}=\infty$.
We define $H:\R\to\G$ by $H(s):=\prod_{j: t_j\le s} G(t_j)$,
in the sense that
\begin{equation}\label{eqdefHfromGtj}
\text{$H(s)=\Id$ for $s<t_1$, \hskip3mm$H(s)=G(t_1)G(t_2)\dots G(t_j)$ for $t_j\le s<t_{j+1}$}
\end{equation}
(this specifies the order in the product).
We then define $\overline\beta_y(s):=H(s)\beta_y(s)$, so that $\ol\beta_y$ is piecewise affine, and by
\eqref{eqbetaPiWG} for any jump point $t
\in(\Omega_\eps\setminus E_{\eps,\sigma})_y$  of $\ol\beta_y$
there is $W\in\calW$ with
\begin{equation}\label{eqolbetaPiWG}
|\Pi_{W} \ol\beta^+_y(t)|
+|\Pi_{W} \ \ol\beta^-_y(t)|
\le C_\calW \,\gamma, \hskip1cm
 \ol\beta^+_y(t)- \ol\beta^-_y(t)\in W\otimes \R^d
\end{equation}
(we used that $G\calW=\calW$ for every $G\in\G$: indeed, $G(\ker(\Id-G''))^\perp=(\ker(\Id-GG''G^{-1}))^\perp$ for all $G,G''\in\G$, so that $G\sum_{G''\in S}(\ker(\Id-G''))^\perp=\sum_{G''\in GSG^{-1}}(\ker(\Id-G''))^\perp$).
Finally, we use Lemma~\ref{lemma-essential} with the set
$\calW$ (which depends only on $\G$) to obtain $\widehat\beta^{\xi,y}$ from $\ol\beta_y$.
Up to the factor $C_\calW$
(see~\eqref{eqbetaPiWG}), the constants $\ol C$ and $\gamma_0$ are from Lemma~\ref{lemma-essential}.
By~\eqref{eqolbetaPiWG} and~\eqref{eq-lemma-ess}
$\widehat\beta^{\xi,y}$
belongs to
$W^{1,1}((\Omega_\eps\setminus E_{\eps,\sigma})_y;\Mn)$.
Further, from~\eqref{eq-lemma-ess-tesi}
\begin{equation}\label{f:gradbd}
 |(\widehat{\beta}^{\xi,y})'|
 \le (1+\ol C\gamma)
 |(\overline\beta_y)'|=(1+\ol C\gamma) |(\beta_y)'| ,
\end{equation}
\begin{equation}
 \dG(\widehat{\beta}^{\xi,y},\beta\xy)
 =\dG(\widehat{\beta}^{\xi,y},\overline{\beta}_{y})
 \leq
 |\widehat\beta^{\xi,y}-\overline\beta_y|
 \le \ol C\gamma (1+|\beta_y|),
\end{equation}
and
\begin{equation}
\dist(\widehat{\beta}^{\xi,y},\On)\le
 (1+\ol C\gamma)
\dist(\overline\beta_y,\On)=
(1+\ol C\gamma)\dist(\beta_y,\On),
\end{equation}
which are
the bounds in~\eqref{thmcompcond}. By \eqref{f:gradbd} we have 
$\widehat{\beta}^{\xi,y}\in W^{1,\infty}((\Omega_\eps\setminus E_{\eps,\sigma})_y;\Mn)$.
\end{proof}

In order to get compactness of sequences satisfying the energy bound from the estimates on their slices, we will use the following variant of \cite[Theorem 6.6]{AlbBouSep98} for sequences valued in proper metric spaces. We recall that a metric space is called proper if any closed ball is compact. This is stronger than being locally compact, as the example $(\R, |x-y|\wedge 1)$ shows.

\begin{lemma}\label{le:varABS}
Let 
$(X,d_X)$ be a proper metric space, $x_0\in X$,
let $\Omega\subset\R^N$ be open and bounded, let  $(\xi_i)_{i=1}^N$ be a basis of unit vectors of $\R^N$, and let $g_n\in L^1(\Omega;X)$
be such that for any $\delta>0$ there exist
maps
$h_n^{i,\delta}\colon \Pi_{\xi_i^\perp}\Omega\to L^1(\R;X)$
and maps $\varphi_n^{i,\delta}$, $\psi_n^{i,\delta}\in L^1(\Pi_{\xi_i^\perp}\Omega;\hN)$
such that
\begin{equation}\label{eqABSLinfty}
\|d_X(h_n^{i,\delta}(y,\cdot),x_0)\|^2_{L^2(\Omega^{\xi_i}_y)}\le \psi_n^{i,\delta}(y) \text{ a.e., and }
 \int_{\Pi_{\xi_i^\perp}\Omega}
 \psi_n^{i,\delta}
 d\hN\le C_0,
\end{equation}
\begin{equation}\label{eqlevarABSl}
\|d_X(h_n^{i,\delta}(y,\cdot)
 , (g_n)^{\xi_i}_y)\|_{L^1(\Omega^{\xi_i}_y)}
\le
 \varphi_n^{i,\delta}(y) \text{ a.e., and }
  \int_{\Pi_{\xi_i^\perp}\Omega} \varphi_n^{i,\delta} d\hN<\delta,
\end{equation}
for all $n\in\N$ and $i\in\{1,\dots,N\}$, with $C_0$ independent of $n$ and $\delta$, and $((h_n^{i,\delta})(y,\cdot ))_n$ is precompact in $L^1(\Omega^{\xi_i}_y;X)$ for every $i \in \{1,\dots, N\}$ and almost every $y\in \Pi_{\xi_i^\perp}\Omega$. Then $(g_n)_n$ is precompact in $L^1(\Omega;X)$.
\end{lemma}

\begin{proof}

We extend $g_n$ and $h^{i,\delta}_n$ to be $x_0$ outside $\Omega$, and $\varphi_n^{i,\delta}$, $\psi_n^{i,\delta}$ to be 0 outside $\Pi_i\Omega$. Here and in the rest of this proof we write $\Pi_i$ for $\Pi_{\xi_i^\perp}$. Then all integrals above can be extended to $\R$ or $\Pi_i\R^N$.
We do not assume measurability of the functions $h_n^{i,\delta}$. Let us fix $\delta\in(0,1]$,  $i\in\{1,\dots,N\}$, and write $h^i_n:=h^{i,\delta}_n$.

In order to exploit Theorem~\ref{theoFKmetric} we introduce 
\begin{equation}\label{eq-Winyr}
	W^i_n(y,s):=\int_{\R} d_X((g_n)^{\xi_i}_y(t+s),(g_n)^{\xi_i}_y(t))\,\dt.
\end{equation}
By Tonelli's theorem these functions are well defined away from a null set, which we ignore, and measurable. 

We first use the precompactness along slices in direction $\xi_i$ of the $h^i_n(y,\cdot)$ for $y\in\Pi_{i}\Omega$. Using Theorem~\ref{theoFKmetric} we obtain that
\[
\omega^i_{y}(s):= \sup_{n \in \N} \int_{\R} d_X(h^i_n(y,t+s),h^i_n(y,t)) \,\dt\]
satisfies $\lim_{s\to0} \omega^i_y(s)=0$ pointwise in $y$ a.e.

From \eqref{eqlevarABSl}, Cauchy--Schwarz and \eqref{eqABSLinfty}
we obtain $W^i_n(y,s) \le 2 \varphi_n^{i}(y) + C\sqrt{\psi_n^{i}}(y)$, where $C$ depends on $\Omega$.
Similarly, $\sup_n (W^i_n(y,s)-2 \varphi_n^{i}(y)) \le
\omega^i_y(s)$. 
Therefore we define
\begin{equation}
  V^i_n(y,s):=(W^i_n(y,s)-2\varphi_n^{i}(y))_+.
\end{equation}
We know that $\sup_n V_n^i(y,s)\to0$ as  $s\to0$,
and that $\sup_s V_n^i(y,s)\le C \sqrt{\psi^i_n(y)}$ pointwise a.e.

Further, let
\begin{equation}
\ol\omega^i(s):=\sup_n\int_{\Pi_i\R^N}
V_n^i(y,s)
\,d\hN(y),
\end{equation}
so that
\begin{equation}\label{eqintegralWin}
 \sup_n \int_{\Pi_i\R^N} W^i_n(y,s) d\hN(y)\le 2\delta
 + \ol\omega^i(s).
\end{equation}

We claim that
\begin{equation}\label{eqvarABSomegabar}
 \lim_{s\to0} \ol\omega^i(s)=0.
\end{equation}
To see this, fix $K>0$, and let
$E_s^n:=\{V_n^i(y,s)<K\}$.
Then, by dominated convergence,
\begin{equation}\label{eqvarABSomegabar1}
\sup_n \int_{\Pi_i\R^N\cap E_s^n}
V_n^i(y,s)
\,d\hN(y)\le
\int_{\Pi_i\R^N}
\sup_n  (V_n^i(y,s)\chi_{E_s^n})
\,d\hN(y)\to0.
\end{equation}
For the other term we use
$V_n^i(y,s)\le C \sqrt{\psi^i_n(y)}$ and
\eqref{eqABSLinfty}
\begin{equation}\label{eqvarABSomegabar2}
\int_{\Pi_i\R^N\setminus E_s^n}
V_n^i(y,s)
\,d\hN(y)
\le C\int_{\Pi_i\R^N \setminus E_s^n}
\sqrt{\psi^i_n}d\hN \le C^2\frac {C_0}K.
\end{equation}
Combining the two proves~\eqref{eqvarABSomegabar}.

For $x\in\Omega$ and $q\in\R^N$,
writing $q=\sum_i \alpha_i\xi_i$, and setting $z^i:=x+\sum_{j\le i} \alpha_j\xi_j$ (so that $z^0=x$ and $z^N=x+q$),
one has
\begin{equation}
 d_X(g_n(x+q), g_n(x))\le \sum_{i=1}^N
 d_X(g_n(z^i), g_n(z^{i-1})).
\end{equation}
All these functions vanish outside a neighbourhood of $\Omega$ of size $C_\xi|q|$, with $C_\xi$ depending only on the basis $(\xi_i)_i$. We integrate over $\R^N$ each term separately, use
\eqref{eqintegralWin} for $s=\alpha_i$  and obtain
\begin{equation}\label{20041005}
\sup_n \|d_X(g_n(\cdot + q),g_n)\|_{L^1(\Omega)} \leq 2N\delta+\sum_{i=1}^N\ol\omega^i(|\alpha_i|) .
\end{equation}
The left-hand side of \eqref{20041005} does not depend on $\delta$, and by~\eqref{eqvarABSomegabar} the right-hand side tends to $2N\delta$ as $|q|\to0$, for every $\delta$. Therefore the sequence $(g_n)$ satisfies the equicontinuity condition \ref{theoFKmetricequic} of Theorem~\ref{theoFKmetric}.

Next, for any measurable $E\subset\Omega$, by the triangle inequality, 
the Cauchy--Schwarz inequality,  \eqref{eqABSLinfty}, and \eqref{eqlevarABSl}  for a.e. $y\in \Pi_1 E$ we get
\begin{equation*}
\begin{split}
 \int_{E_y^{\xi_1}} d_X((g_n)^{\xi_1}_y,x_0)\dt\,
\leq & \int_{E_y^{\xi_1}} d_X((g_n)^{\xi_1}_y,h^1_n(y,\cdot))
 +d_X(h^1_n(y,\cdot),x_0)\dt \\
 \le&\,
\varphi_n^1(y) + |E_y^{\xi_1}|^{1/2}
\sqrt{\psi_n^1(y)}.
  \end{split}
\end{equation*}
Then integrating over $y$ we have
\begin{equation*}	\begin{split}
		\int_E d_X(g_n,x_0)\dx &=\int_{\Pi_1 E} \int_{E_y^{\xi_1}} d_X((g_n)^{\xi_1}_y,x_0)\dt \, \dh(y)\le
		\delta+|E|^{1/2}C_0^{1/2}.
	\end{split}
\end{equation*}
Since $\delta$ is arbitrary, the functions $d_X(g_n,x_0)$ are bounded in $L^1(\Omega)$ and uniformly integrable, so that, by the de la Vall\'ee-Poussin criterion, condition \ref{theoFKmetricequii} of Theorem~\ref{theoFKmetric} holds. By Theorem~\ref{theoFKmetric}, $(g_n)$ is precompact in $L^1(\Omega;X)$.

\end{proof}

The following result provides a lower bound for the discrete functional \eqref{0303241743} by the corresponding continuous functional defined in \eqref{1910240942}, which will allow us to use the compactness result proved in \cite{CCGMCont}.
In order to obtain the lower bound it is convenient to modify the definition in~\eqref{1910240942} and take
\begin{equation}\label{1910240942b}
	\ol\F_\e (\beta,v;A,E):=
	\int_{A} \Big(  \ol f^2_\e(v) |\nabla \beta |^2
	+ \frac{(1-v)^2}{4\eps}+\eps |\nabla v|^2\Big) \dx   +\int_{A\setminus E}
	\frac{1}{\deleps} \dist^2(\beta, \On) \dx
\end{equation}
(as usual, $\ol\F_\e (\beta,v;A)=
\ol\F_\e (\beta,v;A,\emptyset)$, which was the functional in~\eqref{1910240942},
and
$\ol\F_\e (\beta,v)=
\ol\F_\e (\beta,v;\Omega)$).
\begin{lemma}\label{rem:equivCA'}
Let $\eps$, $\sigma\in(0,1]$, $(\zeta,w)\colon \calV_\e \to \Mn \times [0,1]$, $(\beta,v) \in \mathcal{A}(\zeta,w)$, and set $E_{\eps,\sigma}:=\bigcup\{T \in \calT_\varepsilon \colon \min_{\mathrm{Vert}(T)} w<\sigma\}$.
Assume $f(\sigma)\le \frac{M_\eps}{\sqrt{\eps}}$.
Then for every $\varrho\in(0,1]$  one has
\begin{equation}\label{f:lowerest}
\ol \F_{\varepsilon}(\beta,v; \, \Omega_\varepsilon , E_{\eps,\sigma}) \leq
\Fd_\varepsilon(\zeta,w; \Omega_\varepsilon ) \Big( 1+ \varrho + 2c_1^2 \frac{\tau_\varepsilon^2}{\varepsilon f^2(\sigma) \deleps \varrho} \Big).\end{equation}
\end{lemma}
\begin{proof}
Recalling \eqref{defolfeps} and \eqref{1910240942},
using that   $\overline{f}_\eps\leq f^{**}_\eps\leq f_\eps$, that $\beta$ and $v$ are affine on every $T\in\Tau_\e$, that $|\nabla \beta|= |\nabla_T \zeta|$, $|\nabla v|= |\nabla_T w|$ on $T$, and that $f_\varepsilon^{**}$ and  $s \mapsto (1-s)^2$ are convex, we have
\[
\begin{split}
&\int_{T}  \bigl(\ol f^2_\e(v) |\nabla \beta |^2
+ \frac{(1-v)^2}{4\eps}+\eps |\nabla v|^2\bigr) \dx
\\
& \qquad \leq \frac{|T|}{N+1}
\sum_{\alpha \in \Verti}\hspace{-1em} \bigl( f^2_\e (w(\alpha))
|\nabla_T \zeta|^2
+\frac{(1-w(\alpha))^2}{4\eps}\bigr) + |T|  \eps\, |\nabla_T w|^2.
\end{split}\]

Moreover, we claim that for any  $T \in \mathcal{T}_\varepsilon$
\begin{equation}\label{06061023}
	\max_{T} \dist^2(\beta, \Od) \leq  (1+\varrho) \min_{\Verti} \dist^2(\zeta, \Od) + \frac{2c_1^2}{\varrho} \tau_\varepsilon^2 |\nabla_T \zeta|^2.
\end{equation}
Namely, let $\ol x\in T$, $\ol \alpha \in \Verti$ be such that $\max_{T} \dist^2(\beta, \Od)= \dist^2(\beta(\ol x), \Od)$ and $\min_{\Verti} \dist^2(\zeta, \Od)=\dist^2(\beta(\ol \alpha), \Od)$ respectively.
Using that the distance from $\Od$ is a 1-Lipschitz function and Young's inequality we get
\[
\begin{split}
\dist^2(\beta(\ol x), \Od)& \leq \left( \dist(\beta(\ol \alpha), \Od)+|\beta(\ol x)-\beta(\ol \alpha)|\right)^2
\\ &
 \leq (1+\varrho) \dist^2(\beta(\ol \alpha), \Od)+ (1+\varrho^{-1})|\beta(\ol x)-\beta(\ol \alpha)|^2
\end{split}
\]
and \eqref{06061023} follows from the estimate $|\beta(\ol x)-\beta(\ol \alpha)|\leq c_1\tau_\eps |\nabla_T \zeta|$.

Finally, since  $f_\eps(\sigma)= \varepsilon^{1/2} f(\sigma)$, it holds that
\begin{equation}\label{06061040}
	|T| |\nabla_T \zeta|^2 \leq \frac{1}{\varepsilon f^2(\sigma)} |T|\, H_\e(w,T)\, |\nabla_T \zeta|^2, \qquad \forall T\in\Tau_\eps,\ T\not\subset E_{\eps ,\sigma}.
\end{equation}
Collecting the previous estimates we get
\begin{equation}\label{06060958}
	\begin{split}
\ol \F_{\varepsilon}(\beta,v; \, & \Omega_\varepsilon , E_{\eps,\sigma}) \leq  \hspace{-1em}\sum_{T \subset \Omega_\varepsilon \sm E_{\eps,\sigma}} \hspace{-1em}  |T| \frac{\varrho}{\deleps}\DD(\zeta, T) +
2c_1^2  \frac{\tau_\varepsilon^2}{\varrho\varepsilon f^2(\sigma) \deleps} \F_\varepsilon^D(\zeta, w; \Omega_\varepsilon \sm E_{\eps,\sigma})
		\\ & +
\Fd_\varepsilon(\zeta,w; \Omega_\varepsilon )
		\leq \Fd_\varepsilon(\zeta,w; \Omega_\varepsilon ) \Big( 1+ \varrho + 2c_1^2
\frac{\tau_\varepsilon^2}{\varrho\varepsilon f^2(\sigma) \deleps} \Big),
	\end{split}
\end{equation}
concluding the proof.
\end{proof}
 
 For convenience, we state the compactness theorem \cite[Theorem 1.1(C) and (LB)]{CCGMCont} below, in the special case of Sobolev functions $\beta_\eps$ (in \cite{CCGMCont} it is formulated on $\SBVG$, which contains $H^1$). 
 It applies to $\ol \F_{\varepsilon}$ since $\overline M_\eps\to\infty$ by Lemma~\ref{le:olMep}.
 We shall use it for $N=1$.
\begin{theorem}\label{t:contcomp}
Let $A\subset\R^N$ be a bounded open set with Lipschitz boundary, and let $(\beta_\eps,v_\eps) \subset H^1(A; \Mn\times[0,1])$ be such that $\limsup_{\eps \to 0}\ol \F_{\varepsilon}(\beta_\eps,v_\eps; A) <\infty$. Then there exists a function $\beta \in \SBV_0(A;\On)$ such that, up to a subsequence, $\beta_\eps \to \beta$ in $L^1_\G(A;\Mn)$ and $v_\eps \to 1$ in $L^1(A)$.
Further, if $N=1$ then
\begin{equation}
 \sum_{t\in J_{\beta}}
 g_\lambda(\beta^+(t),\beta^-(t)) \le \liminf_\eps
 \ol \F_{\varepsilon}(\beta_\eps,v_\eps; A).
\end{equation}
\end{theorem}

The basic idea of the proof of compactness is to use the one-dimensional construction from
Theorem~\ref{thm:modificaslices}
to obtain a Sobolev version of the continuous interpolation on large subsets of slices, and then
the one-dimensional continuous compactness from Theorem~\ref{t:contcomp}. The passage from compactness on slices to compactness in $\R^N$ is done with Lemma~\ref{le:varABS}. The comparison with the continuum functional is done in
Lemma~\ref{rem:equivCA'}. However, there are a few difficulties. One is that the correction in
Theorem~\ref{thm:modificaslices} is small only in the $d_\G$-distance, and is performed independently for every slice. Therefore we work with the equivalence classes in $\Mno/\G$,
and use a lifting result to obtain compactness first in $L^1(\Omega;\Mno/\G)$ and then
in $L^1_{\G}(\Omega;\Mno)$.
Another one is that there is a small exceptional set, 
called $E_n$, to which the regularization procedure does not apply-
It may have finite perimeter and influence the limit, and is therefore treated separately. The parts of the argument common to the lower bound and the compactness proof are collected in the following result. Here and below, for a sequence $\eps_n\to0$ we write $\Omega_n:=\Omega_{\eps_n}$ and $\tau_n:=\tau_{\eps_n}$, and recall that the functions in $\calA(\zeta_n,w_n)$ are extended by zero to $\Omega\setminus\Omega_n$.

\begin{proposition}\label{p:prelCLB}
	Let  $(\zeta_n, w_n) \colon \calV_{\e_n} \to  \Mno \times[0,1]$  be such that 
	\begin{equation}\label{compestnewP}
		M:=\liminf_n \F_{\varepsilon_n}^D(\zeta_n, w_n) <+\infty,
	\end{equation}
	and $(\beta_n,v_n)\in\calA(\zeta_n,w_n)$. Then
there is a subsequence such that:
	\begin{enumerate}
		\item\label{p:prelCLBL1L2} $v_n\to1$ in $L^2(\Omega)$ and there exists $C_M>0$ such that
		\begin{equation}\label{f:l2bound}
			\| \beta_n\|_{L^2(\Omega)}\leq C_M, \qquad \forall\,  n\in\N;
		\end{equation}
		\item\label{p:prelCLBEn} for every $\theta\in (0,1]$ there exist $C^\theta_M>0$ and $\sigma_n \in (\theta/4, \theta/2)$ such that
		\begin{equation}\label{thmcomp:2'}
			E_n := \bigcup\{T \in \calT_{\eps_n}\colon \min_{\mathrm{Vert}(T)}w_n<\sigma_n \}\ \text{satisfies}\ 	\hn(\partial E_n)\leq C_M^\theta, \ \Ln(E_n)\leq C_M^\theta\varepsilon_n;
		\end{equation} 
	\item\label{p:prelCLBhatbeta} there is $\theta_0\in(0,1]$, depending only on $N$ and $c_1$, such that for every $\theta\in(0,\theta_0]$, $\eta\in(0,1]$, $\xi\in \SN$ and $\hN$-a.e.\ $y\in \Pi_{\xi^\perp}\Omega$ there are a subsequence $n_k\to\infty$ and $\beta^{\xi,y}\in \SBV_0(\Omega_y^\xi;\On)$ (both depending on $y$, $\theta$ and $\eta$) such that
	\begin{equation}\label{eqcptbetankcptslice}
		d_\G((\beta_{n_k})^\xi_y, \beta^{\xi,y})\to0 \text{ in } L^1(\Omega_y^\xi)
	\end{equation}
	and that the functions $\beta^{\xi,y}$ obey
	\begin{equation}\label{eqcpt1dlb}
		\sum_{t\in J_{\beta^{\xi,y}}}
		g_\lambda((\beta^{\xi,y})^+(t),(\beta^{\xi,y})^-(t)) \le L(y), \hskip5mm
				\int_{\xi^\perp}
L(y)		d\hN(y)\le (1+C\theta)  (M+C^\theta_M\eta),
	\end{equation}
	for some measurable $L:\xi^\perp\to[0,\infty]$,
	where $C$ depends only on $N$ and $c_1$;
	\item\label{p:prelCLBABS} for every $\theta\in(0,\theta_0]$, $\xi\in\SN$ and $\delta>0$ there are functions $h^\delta_n\colon\Pi_{\xi^\perp}\Omega\times\R\to\Mno/\G$,
	and $\varphi_n$, $\psi_n\in L^1(\Pi_{\xi^\perp}\Omega)$,
$n\in\N$, such that
	\begin{equation}\label{eqprelCLBABS}
		\begin{split}
\|\dG(h^\delta_n(y,\cdot),(\beta_n)^\xi_y)\|_{L^1(\Omega^\xi_y)}
\le \varphi_n(y), \hskip5mm & \|\varphi_n\|_{L^1(\Pi_{\xi^\perp}\Omega;\hN)}<\
\delta,\\
\|\dG(h^\delta_n(y,\cdot),[0])\|^2_{L^2(\Omega^\xi_y)}
\le \psi_n(y), \hskip5mm & \|\psi_n\|_{L^1(\Pi_{\xi^\perp}\Omega;\hN)}
\le C'_M
	\end{split}
	\end{equation}
	for all $n$, with $C'_M$ independent of $n$ and $\delta$, and such that $(h^\delta_n(y,\cdot))_n$ is precompact in $L^1(\Omega^\xi_y;\Mno/\G)$ for $\hN$-a.e.\ $y\in\Pi_{\xi^\perp}\Omega$.
	\end{enumerate}
\end{proposition}

\begin{proof}
\ref{p:prelCLBL1L2}. Passing to a subsequence, we can assume that $\F_{\varepsilon_n}^D(\zeta_n, w_n)\to M$; in particular, $\F_{\varepsilon_n}^D(\zeta_n, w_n)\le M+1$ for all $n$. Since $v_n$ is affine on each $T\in\calT_{\eps_n}$ and $s\mapsto(1-s)^2$ is convex,
\[
\int_{\Omega_n} \frac{(1-v_n)^2}{4\eps_n}\dx\le\sum_{T\in\calT_{\eps_n}}\frac{|T|}{N+1}\sum_{\alpha\in\Verti}\frac{(1-w_n(\alpha))^2}{4\eps_n}\le M+1.
\]
Therefore $\|1-v_n\|^2_{L^2(\Omega_n)}\le4\eps_n(M+1)\to0$, which together with $\calL^N(\Omega\setminus\Omega_n)\to0$ (recall that $v_n=0$ on $\Omega\setminus\Omega_n$) gives $v_n\to1$ in $L^2(\Omega)$.

Further, for every $T\in\Tau_{\e_n}$ the functions $|\beta_n|^2$ are convex in $T$, and then there exists
$\ol\alpha_n\in\Verti$ such that $\max_T |\beta_n|^2 = |\zeta_n(\ol\alpha_n)|^2$ so that
\[
\int_T |\beta_n|^2 \dx \leq |T|  |\zeta_n(\ol\alpha_n)|^2 \leq 2|T|(N+1)(d+\DD(\zeta_n,T)),
\]
showing that there exists $C_M>0$ such that \eqref{f:l2bound} holds. 

\medskip

\ref{p:prelCLBEn}.   Defining $\widehat{w}_n:= \psi(w_n)$, for $\psi(t):=t-t^2/2$ (which is increasing on $[0,1]$, with $\psi'(t)=1-t$), we have that for every $T \in \Tau_{\eps_n}$, $\alpha, \alpha'\in \Verti$,
\begin{equation}
	\widehat w_n(\alpha)-\widehat w_n(\alpha')=
	\frac{ (1-w_n(\alpha))+(1-w_n(\alpha'))}2 (w_n(\alpha)- w_n(\alpha'))
\end{equation}
and therefore, using $|w_n(\alpha')- w_n(\alpha)|\le c_1\tau_n |\nabla_T w_n|$,
\begin{equation}\label{eq431}
	|\nabla_T\widehat{w}_n| \leq
	C\sum_{\alpha\in\Verti} \Bigl(\frac{(1-w_n(\alpha))^2}{\eps_n}
	+ \eps_n |\nabla_T w_n|^2\Bigr)
	\le C \, \AT^D_{\eps_n}(w_n,T).
\end{equation}
We then apply the discrete coarea formula (Lemma \ref{le:discretecoarea}) to $\widehat{w}_n$, 
setting 
\[
\widehat E_{n,s}:= \bigcup\{T \in \calT_{\eps_n}\colon \min_{\mathrm{Vert}(T)}\widehat w_n<s \}
\]
(these are the sets $E_s$ of Lemma~\ref{le:discretecoarea} for the function $\widehat w_n$, which takes values in $[0,1/2]$).
Since $\F_{\varepsilon_n}^D(\zeta_n, w_n) \le M+1$ for all $n$, with
\eqref{eq431} we have
\[
\int_0^{1/2} \calH^{N-1}(\partial\widehat E_{n,s})\, \mathrm{d} s \leq C \sum_{T \in \Tau_{\e_n}} |T|  |\nabla_T\widehat{w}_n|+
\calH^{N-1}(\partial \Omega_n) \leq C(M+1) +
\calH^{N-1}(\partial \Omega_n).
\]
We estimate $\calH^{N-1}(\partial \Omega_n)
\le C\tau_n^{-1} \calL^N((\partial\Omega_n)_{c_1\tau_n})
\le C \calH^{N-1}(\partial \Omega)\le C$ and
we choose $\lambda_n\in (\psi(\theta/4),\psi(\theta/2))$ such that
\[
\left(\psi(\theta/2)-\psi(\theta/4)\right) \calH^{N-1}(\partial\widehat E_{n,\lambda_n}) \leq \int_{\psi(\theta/4)}^{\psi(\theta/2)}\calH^{N-1}(\partial\widehat E_{n,s})\, \mathrm{d} s\le C_M.
\]
Setting $\sigma_n:=\psi^{-1}(\lambda_n)\in(\theta/4,\theta/2)$, we have $E_n=\widehat E_{n,\lambda_n}$, since $\psi$ is increasing, and
the first estimate in \eqref{thmcomp:2'} follows. The second one can be derived from
\[
\calL^N(E_n) \frac{(1-\sigma_n)^2}{4\eps_n}\leq \sum_{T \subset E_n} |T| 
\sum_{\alpha \in\Verti}\frac{(1-w_n(\alpha))^2}{4\eps_n}
\leq (N+1)(M+1).
\]

\ref{p:prelCLBhatbeta} and \ref{p:prelCLBABS}.
Let $\theta\in(0,1]$ and $\eta\in(0,1]$; the value of $\theta_0$ will be fixed below.
We fix $\varrho_n\to 0$ such that
$\tau_n^2 (\varrho_n \varepsilon_n \delta_{\varepsilon_n})^{-1}\to 0$. For $n$ large we have $f(\sigma_n)\le M_{\eps_n}/\sqrt{\eps_n}$ and $f(\sigma_n)\ge f(\theta/4)>0$, so that Lemma~\ref{rem:equivCA'} and the choice of the subsequence in \ref{p:prelCLBL1L2} give
\begin{equation}\label{06061109}
	\limsup_n
	\ol \F_{\varepsilon_n}(\beta_n, v_n; \Omega_n , E_n)\leq M.
\end{equation}
In the notation of \ref{p:prelCLBEn},
we fix $\gamma_n:=(\tau_n/\eps_n)^{1/3}\to0$ and apply Theorem~\ref{thm:modificaslices} to $\eps_n$, $\sigma_n$, $(\beta_n, v_n)$.
For $n$ sufficiently large both
$f(\sigma_n)\le \frac{M_{\eps_n}}{\sqrt{\eps_n}}$ and  $\gamma_n<\gamma_0$ hold. We obtain
sets $E'_n$ which are unions of simplices in $\Tau_{\eps_n}$
with
\begin{equation}\label{thmcomp:2n}
	\hn(\partial E'_n)\le C_\theta \frac{\tau_n}{\e_n \gamma_n^2}(M+1)
	=C_\theta\gamma_n (M+1)
\end{equation}
and, for all
$y \in \Pi_{\xi^\perp}\Omega_n\sm (\Pi_{\xi^\perp} E'_{n}\cup \calN)$, where $\calN\subset\xi^\perp$ is an $\hN$-null set which does not depend on $n$,
a function
$\widehat{\beta}^{\xi,y}_n \in H^1((\Omega_n\sm E_n)^{\xi}_y; \Mn)$
with the properties in~\eqref{thmcompcond}.
We extend it by setting $\widehat\beta_n^{\xi,y}:=\Id$ on
$(E_n)^{\xi}_y$ and $\widehat\beta_n^{\xi,y}:=0$ on $(\Omega\setminus\Omega_n)^\xi_y$ (where also $\beta_n=0$). Then \eqref{thmcompcond} implies that the functionals introduced in~\eqref{1910240942b} obey
\begin{equation}\label{eqolFwidehbb}
	\begin{split}
\ol\F_{\varepsilon_n}(\widehat\beta_n^{\xi,y}, (v_n)^{\xi}_y;
	(\Omega_n)^\xi_y,(E_n)^{\xi}_y)
	 & \le (1+C\gamma_n)^2e_n(y),\\
		e_n(y) & :=
	\ol\F_{\varepsilon_n}({(\beta_n)}^\xi_y, (v_n)^{\xi}_y;(\Omega_n)^{\xi}_y,(E_n)^{\xi}_y),
	\end{split}
\end{equation}
\begin{equation}\label{eqbetankcptslice}
	\|
	d_\G(\widehat \beta_n^{\xi,y}, (\beta_n)^\xi_y)
	\|_{L^1((\Omega_n\setminus E_n)^\xi_y)}
	\le C  \gamma_n
	(1+\|(\beta_n)^\xi_y\|_{L^1(\Omega_y^\xi)}),
\end{equation}
and
\begin{equation}\label{eqhatbetaL2}
|\widehat{\beta}^{\xi,y}_n|\le (1+\ol{C}\gamma_n)|(\beta_n)^\xi_y|+\ol{C}\gamma_n+\sqrt d \quad\text{in }\Omega^\xi_y.
\end{equation}
For $y\in \Pi_{\xi^\perp} E'_{n}\cup \calN$
we set $e_n(y):=0$ and
$\widehat \beta_n^{\xi,y}:=\Id$,
for $y\in \Pi_{\xi^\perp}\Omega\setminus \Pi_{\xi^\perp} \Omega_n$
we set $e_n(y):=0$ and
$\widehat \beta_n^{\xi,y}:=0$. 
We claim that
\begin{equation}\label{eqvnunifsmall}
	\text{If } y\not\in \Pi_{\xi^\perp} E'_{n}\text{ and } t\in (E_n)^\xi_y\quad\text{ then }\quad
	(v_n)^\xi_y(t)\le C\theta.
\end{equation}
To see this, observe that $t\in (E_n)^\xi_y$
implies that $y+t\xi$ is contained in a simplex which has a vertex where $w_n$ is below $\sigma_n\le \theta/2$. At the same time, $y\not\in \Pi_{\xi^\perp} E'_{n}$ implies that on that simplex $|\nabla_Tw_n|\le \sigma_n/\tau_n$.
Therefore $v_n(y+t\xi)\le \theta/2+c_1\sigma_n\le C\theta$.

We define $h_n:\xi^\perp\to[0,\infty]$ by
\begin{equation}\label{eqdefhny}
	h_n(y):=e_n(y)
	+ {\eta}{\# \partial [(E_n)^{\xi}_y]}
	+ \frac{\calL^1( (E_n)^\xi_y)}{\eps_n^{1/2}}
	+\frac{\chi_{\Pi_{\xi^\perp} E_n'}(y)}{\gamma_n^{1/2}}
	+ {\eta}{\|(\beta_n)^\xi_y\|^2_{L^2(\Omega^\xi_y)}}
\end{equation}
(which vanishes outside $\Pi_{\xi^\perp}\Omega$).
By the properties of slicing,
\begin{equation*}
\int_{\xi^\perp} e_n(y)
	d\hN(y)
	\le
	\ol \F_{\varepsilon_n}(\beta_n, v_n; \Omega_n , E_n),
\end{equation*}
\begin{equation*}
\int_{\xi^\perp}\#\partial[(E_n)^\xi_y]\,d\hN(y)\le\hN(\partial E_n), \hskip5mm\int_{\xi^\perp}\calL^1((E_n)^\xi_y)\,d\hN(y)=\calL^N(E_n),
\end{equation*}
\begin{equation*}
\int_{\xi^\perp}\|(\beta_n)^\xi_y\|^2_{L^2(\Omega^\xi_y)}\,d\hN(y)=\|\beta_n\|^2_{L^2(\Omega)}, \text{ and }\hN(\Pi_{\xi^\perp} E_n')
\le \hN(\partial E_n').
\end{equation*}
Recalling  \eqref{06061109},
\eqref{thmcomp:2'}, \eqref{thmcomp:2n} and  \eqref{f:l2bound} we obtain
\begin{equation}\label{eqsliceforA}
	\limsup_n \int_{\xi^\perp} h_n(y)
	d\hN(y)\leq M+C_M^\theta\eta .
\end{equation}

\emph{Claim.} Let $C$ be the constant in \eqref{eqvnunifsmall}, and assume $4C\theta\le1$. Let $K\ge0$, let $y\in\Pi_{\xi^\perp}\Omega\setminus \calN$ and let $(n_k)_k$ be a subsequence such that $h_{n_k}(y)\le K$ for all $k$. Then there are a further subsequence, not relabeled, and $\beta\in\SBV_0(\Omega^\xi_y;\On)$ such that
\begin{equation}\label{eqclaimslice}
	\begin{split}
\dG\bigl((\beta_{n_k})^\xi_y,\beta\bigr) & +\dG\bigl(\widehat{\beta}^{\xi,y}_{n_k},\beta\bigr)\to0\ \text{ in }L^1(\Omega^\xi_y)
\quad\text{and}\\
(1-2C\theta) & \sum_{t\in J_\beta}g_\lambda(\beta^+(t),\beta^-(t))\le\liminf_k h_{n_k}(y).
\end{split}
\end{equation}

\emph{Proof of the claim.} We shorten $\beta_k:=(\beta_{n_k})^\xi_y$, $\widehat{\beta}_k:=\widehat{\beta}^{\xi,y}_{n_k}$, $v_k:=(v_{n_k})^\xi_y$, and $E_k:=(E_{n_k})^\xi_y$.
Since $\gamma_n\to0$, the bound $h_{n_k}(y)\le K$ and \eqref{eqdefhny} imply $y\not\in\Pi_{\xi^\perp}E'_{n_k}$ for $k$ large; dropping finitely many indices, we can assume this for all $k$. Further, \eqref{eqdefhny} gives
\[
e_{n_k}(y)\le K,\qquad \#\partial E_k\le\frac K\eta,\qquad \calL^1(E_k)\le K\eps_{n_k}^{1/2},\qquad \|\beta_k\|^2_{L^2(\Omega^\xi_y)}\le\frac K\eta .
\]
In particular, $\int_{(\Omega_{n_k})^\xi_y}(1-v_k)^2\dt\le4\eps_{n_k}K\to0$. Since $\Omega_n$ contains all points of $\Omega$ at distance larger than $c_1\tau_n$ from $\partial\Omega$, we have $\calL^1((\Omega\setminus\Omega_{n})^\xi_y)\to0$, and therefore $v_k\to1$ in $L^1(\Omega^\xi_y)$.
Passing to a subsequence, we can assume that for some $m\in\N$ each set $E_k$ consists of exactly $m$ segments, and that their endpoints (as a vector in $\R^{2m}$) converge. Since $\calL^1(E_k)\to0$, each segment shrinks to a point. Let $\Sigma_y$ be the set of these limit points, so that $\#\Sigma_y\le m$, and $\Sigma_y':=\Sigma_y\cap\Omega^\xi_y$.

\emph{Step a: compactness away from $\Sigma_y$.} Let $\omega$ be a finite union of open intervals with $\overline\omega\subset\Omega^\xi_y\setminus \Sigma_y$. For $k$ large we have $\omega\subset(\Omega_{n_k}\setminus E_{n_k})^\xi_y$, so that $\widehat{\beta}_k\in H^1(\omega;\Mn)$ and, by \eqref{eqolFwidehbb},
\begin{equation}\label{eqliminfolFhatb}
	\limsup_k  \ol\F_{\varepsilon_{n_k}}(\widehat{\beta}_k, v_k;\omega) \le \limsup_k h_{n_k}(y)\le K.
\end{equation}
By Theorem~\ref{t:contcomp}, a subsequence obeys $\dG(\widehat{\beta}_k,\beta_\omega)\to0$ in $L^1(\omega)$ for some $\beta_\omega\in\SBV_0(\omega;\On)$, and
\begin{equation}\label{eqclaimstepa}
\sum_{t\in J_{\beta_\omega}}g_\lambda(\beta_\omega^+(t),\beta_\omega^-(t))\le\liminf_k  \ol\F_{\varepsilon_{n_k}}(\widehat{\beta}_k, v_k;\omega).
\end{equation}
We choose an increasing sequence $(\omega_j)_j$ of such sets with $\bigcup_j\omega_j=\Omega^\xi_y\setminus \Sigma_y$ and, by a diagonal argument, a subsequence such that the above holds for every $\omega_j$. As limits in $L^1_\G$ are unique up to the action of $\G$, $[\beta_{\omega_{j+1}}]=[\beta_{\omega_j}]$ almost everywhere in $\omega_j$. Hence $u:=[\beta_{\omega_j}]$ in $\omega_j$ defines $u\colon\Omega^\xi_y\setminus \Sigma_y\to\On/\G$, with $\dG(\widehat{\beta}_k,u)\to0$ in $L^1_\loc(\Omega^\xi_y\setminus \Sigma_y)$. Since $g_\lambda$ is $\G$-invariant (Proposition~\ref{prop:bpg}\ref{p:bpg:0}), $g_\lambda(u^+,u^-)$ is well defined at the jump points of $u$.

\emph{Step b: estimate on the jumps.} Fix $\rho>0$ so small that $(\Sigma_y')_\rho$ consists of $J:=\#\Sigma_y'$ disjoint intervals of length $2\rho$ contained in $\Omega^\xi_y$, and let $\omega$ be as in Step a with $\overline\omega\cap\overline{(\Sigma_y)_\rho}=\emptyset$. Writing $\Sigma_y'=\{s_1,\dots,s_J\}$, by \eqref{eqvnunifsmall} and the definition of $\Sigma_y$, for each $j$ there is a sequence $t_k^j\to s_j$ such that $v_k(t_k^j)\le C\theta$. For any $j$ we have, with $\psi(s)=s-s^2/2$ as in the proof of \ref{p:prelCLBEn},
\begin{equation*}
	\psi(\max_{[t_k^j,s_j+\rho]} v_k)-
	\psi(C\theta)
	\le
	\int_{t_k^j}^{s_j+\rho}|\psi(v_k)'| \dt
	\le
	\int_{t_k^j}^{s_j+\rho}
	\frac{(1-v_k)^2}{4\eps_{n_k}}
	+\eps_{n_k} |v_k'|^2 \dt,
\end{equation*}
and the same on the other side. Taking the limit, and recalling that $v_k\to 1$ in $L^1(\Omega_y^\xi)$,
\begin{equation*}
	2J \bigl(\psi(1)-
	\psi(C\theta)\bigr)
	\le\liminf_k
	\int_{(\Sigma_y')_\rho}
	\frac{(1-v_k)^2}{4\eps_{n_k}}
	+\eps_{n_k} |v_k'|^2 \dt
	\le  \liminf_k  \ol\F_{\varepsilon_{n_k}}(\widehat{\beta}_k, v_k;(\Sigma_y')_\rho,(\Sigma_y')_\rho).
\end{equation*}
Since $2(\psi(1)-\psi(C\theta))=(1-C\theta)^2\ge 1-2C\theta$, the left-hand side is at least $(1-2C\theta)J$.
For $k$ large we have $E_k\subset(\Sigma_y)_\rho$ and $\omega\cup(\Sigma_y')_\rho\subset(\Omega_{n_k})^\xi_y$, so that, by \eqref{eqolFwidehbb} and \eqref{eqdefhny},
\[
\ol\F_{\varepsilon_{n_k}}(\widehat{\beta}_k, v_k;\omega\cup(\Sigma_y')_\rho,(\Sigma_y')_\rho)\le \ol\F_{\varepsilon_{n_k}}(\widehat{\beta}_k, v_k;(\Omega_{n_k})^\xi_y,E_k)\le(1+C\gamma_{n_k})^2h_{n_k}(y).
\]
Together with \eqref{eqclaimstepa} this gives
\begin{equation}\label{eqclaimjumps}
(1-2C\theta)\Bigl(\sum_{t\in J_u\cap\omega}g_\lambda(u^+(t),u^-(t))+\#\Sigma_y'\Bigr)\le\liminf_k h_{n_k}(y).
\end{equation}
Taking the supremum over $\omega$ and letting $\rho\to0$, \eqref{eqclaimjumps} holds with $J_u\cap\omega$ replaced by $J_u\setminus \Sigma_y$.
By Proposition~\ref{prop:bpg}\ref{p:bpg:lower}, this bounds $\sum_{t\in J_u\setminus \Sigma_y}\dG(u^+(t),u^-(t))$. Hence $u\in\SBV_0(\Omega^\xi_y\setminus \Sigma_y;\On/\G)$ with finite total variation and, $\Sigma_y$ being finite, $u\in\SBV_0(\Omega^\xi_y;\On/\G)$. Using $g_\lambda\le1$ at the points of $\Sigma_y'$, we obtain $(1-2C\theta)\sum_{t\in J_u}g_\lambda(u^+(t),u^-(t))\le\liminf_k h_{n_k}(y)$.
By the lifting result \cite[Theorem 2.12 and Remark 2.13]{CCGMCont} there is $\beta\in\SBV_0(\Omega^\xi_y;\On)$ with $[\beta]=u$ almost everywhere. Since $g_\lambda$ is $\G$-invariant and $g_\lambda(R,GR)=0$, this proves the second assertion in \eqref{eqclaimslice}.

\emph{Step c: convergence.} By \eqref{eqhatbetaL2} and the bound on $\|\beta_k\|_{L^2(\Omega^\xi_y)}$, the sequence $(\widehat{\beta}_k)$ is bounded in $L^2(\Omega^\xi_y)$. Together with the convergence in $L^1_\loc(\Omega^\xi_y\setminus \Sigma_y)$, $\Sigma_y$ being finite, this gives $\dG(\widehat{\beta}_k,\beta)\to0$ in $L^1(\Omega^\xi_y)$.
Further, $\dG(\beta_k,\widehat{\beta}_k)\to0$ in $L^1(\Omega^\xi_y)$: on $(\Omega_{n_k}\setminus E_{n_k})^\xi_y$ this follows from \eqref{eqbetankcptslice}; on $E_k$ we have $\dG(\beta_k,\widehat{\beta}_k)\le|\beta_k|+\sqrt d$, with $\calL^1(E_k)\to0$ and $(\beta_k)$ bounded in $L^2$; and $\beta_k=\widehat\beta_k=0$ on $(\Omega\setminus\Omega_{n_k})^\xi_y$. This concludes the proof of the claim.

\emph{Proof of \ref{p:prelCLBhatbeta}.} We choose $\theta_0$ such that $4C\theta_0\le1$, and let $\theta\in(0,\theta_0]$. By Fatou's Lemma and \eqref{eqsliceforA},
\begin{equation}\label{eqLyfatou}
	L(y):=\liminf_n h_n(y)
	\quad\text{ obeys }\quad
	\int_{\xi^\perp}L(y) d\hN(y) \le M+C_M^\theta\eta.
\end{equation}
For $\hN$-a.e.\ $y$ we have $L(y)<\infty$ and $y\not\in \calN$. We choose a subsequence with $h_{n_k}(y)\to L(y)$, and apply the Claim with $K:=L(y)+1$. This gives a further subsequence and $\beta^{\xi,y}:=\beta$ with \eqref{eqcptbetankcptslice} and $(1-2C\theta)\sum_{t\in J_{\beta^{\xi,y}}}g_\lambda((\beta^{\xi,y})^+(t),(\beta^{\xi,y})^-(t))\le L(y)$. Integrating over $y$ and using $(1-2C\theta)^{-1}\le 1+4C\theta$, we obtain \eqref{eqcpt1dlb}.

\emph{Proof of \ref{p:prelCLBABS}.} We use the construction above with $\eta:=1$. By \eqref{eqsliceforA} there are $n_1\in\N$ and $A^\theta_M>0$ with $\int_{\xi^\perp}h_n\,d\hN\le A^\theta_M$ for all $n\ge n_1$. For $K>0$ and $n\ge n_1$ we define $h^K_n\colon\Pi_{\xi^\perp}\Omega\times\R\to\Mno/\G$ by
\[
h^K_n(y,\cdot):=\begin{cases}
[\widehat\beta^{\xi,y}_n] & \text{ if } h_n(y)\le K \text{ and } y\not\in \calN,\\
[0] & \text{ otherwise.}
\end{cases}
\]
\emph{Precompactness.} Let $y\in\Pi_{\xi^\perp}\Omega\setminus \calN$, and consider any subsequence. If $h_n(y)>K$ for infinitely many of its indices, then along those indices $h^K_n(y,\cdot)=[0]$ is constant. Otherwise, $h_n(y)\le K$ for infinitely many of its indices, and the Claim gives a further subsequence along which $h^K_n(y,\cdot)$ converges in $L^1(\Omega^\xi_y;\Mno/\G)$.

\emph{$L^2$ bound.} By \eqref{eqhatbetaL2} and \eqref{f:l2bound}, 
$\|\dG(h^K_n(y,\cdot),0)\|^2_{L^2(\Omega^\xi_y)}\le \psi_n(y):=C+C\|(\beta_n)^{\xi}_y\|^2_{L^2(\Omega^\xi_y)}$, with $\psi_n$  bounded in $L^2$.

\emph{$L^1$ estimate.} Let $n$ be so large that $\gamma_n^{-1/2}>K$. If $h_n(y)\le K$ and $y\not\in \calN$, then $y\not\in\Pi_{\xi^\perp}E'_n$ and, arguing as in Step c,
$\|\dG(h^K_n(y,\cdot),(\beta_n)^\xi_y)\|_{L^1(\Omega^\xi_y)}\le \varphi_n(y)$, with

\[
\varphi_n(y):= C\gamma_n(1+\|(\beta_n)^\xi_y\|_{L^1(\Omega^\xi_y)})+\sqrt d\,\calL^1((E_n)^\xi_y)+\calL^1((E_n)^\xi_y)^{1/2}\|(\beta_n)^\xi_y\|_{L^2(\Omega^\xi_y)}.
\]
If instead $h_n(y)>K$, then \[\|\dG(h^K_n(y,\cdot),(\beta_n)^\xi_y)\|_{L^1(\Omega^\xi_y)}=\|(\beta_n)^\xi_y\|_{L^1(\Omega^\xi_y)}\le(\diam\Omega)^{1/2}\|(\beta_n)^\xi_y\|_{L^2(\Omega^\xi_y)}=:\varphi_n(y),\] and $\hN(\{h_n>K\})\le A^\theta_M/K$. Integrating over $y$ and using the Cauchy--Schwarz inequality and \eqref{f:l2bound},
\[
\int_{\Pi_{\xi^\perp}\Omega} \varphi_n(y)\,d\hN(y)\le C\gamma_n(1+C_M)+\sqrt d\,\calL^N(E_n)+\calL^N(E_n)^{1/2}C_M+C\Bigl(\frac{A^\theta_M}{K}\Bigr)^{1/2}C_M.
\]
Given $\delta>0$, we choose $K$ such that the last term is smaller than $\delta/2$, and then $n_\delta\ge n_1$ such that $\gamma_n^{-1/2}>K$ and the sum of the other terms is smaller than $\delta/2$ for all $n\ge n_\delta$ (recall that $\gamma_n\to0$ and $\calL^N(E_n)\to0$). We set $h^\delta_n:=h^K_n$ for $n\ge n_\delta$. For $n<n_\delta$ we set $h^\delta_n(y,\cdot):=[(\beta_n)^\xi_y]$ and replace $\varphi_n$ by zero. Changing finitely many terms does not affect precompactness, and \eqref{eqprelCLBABS} follows with $C'_M:=C(1+C_M^2)$.
\end{proof}

The next proof uses in a single but crucial point the theory of $L^p$ and $BV$ functions taking values in metric spaces, as developed by Ambrosio~\cite{Amb90SBVX} and Reshetnyak~\cite{Resh}. A short summary of the key definitions and results was presented in 
\cite[Section~2.3]{CCGMCont}, we do not repeat it here for conciseness.

 \begin{proof}[Proof of Theorem~\ref{thm:mainnew}(C)]
We are given $(\zeta_n, w_n) \colon \calV_{\e_n} \to  \Mno \times[0,1]$ such that  \eqref{compestnewP} holds.
 Passing to a subsequence, we can assume that 
  \begin{equation}\label{compestnew2}
  \F_{\varepsilon_n}^D(\zeta_n, w_n) \le M+1 \quad\text{and}\quad
  f(\frac12)\le\frac{M_{\eps_n}}{\eps_n^{1/2}}\quad
  \text{ for all $n$.}
 \end{equation}
We fix $\theta:=\theta_0$, with $\theta_0$ from Proposition~\ref{p:prelCLB}\ref{p:prelCLBhatbeta}, and apply Proposition~\ref{p:prelCLB}, denoting with $(\zeta_n, w_n)$ the subsequence so obtained.

We have to prove that there exists $\beta \in \SBV_0(\Omega; \On)$ and a subsequence such that
for every $(\beta_n,v_n)\in\calC(\zeta_n,w_n)\cup\calA(\zeta_n,w_n)$ one has
\begin{equation}\label{f:compn}
	\beta_n \to \beta \text{ in }\LG(\Omega; \Mno),\quad v_n \to 1 \text{ in }L^1(\Omega).
\end{equation}

\medskip

As a first step we show that if there are $(\beta_n, v_n)\in\calA(\zeta_n,w_n)$ that satisfy \eqref{f:compn} then  any other
 $(\ol \beta_n, \ol v_n)\in \calA(\zeta_n,w_n)\cup \calC(\zeta_n,w_n)$ shares the same property.

 Namely, for a vanishing sequence $\kappa_n>0$, set
 $E^{w}_n:=\bigcup_{T\in \Tau^{w}_n}T$, $E^{\zeta}_n:=\bigcup_{T\in \Tau^{\zeta}_n}T$ for
 \[
\Tau^{w}_n := \left\{ T\in\Tau_{\eps_n}\colon |\nabla_T w_n|>\kappa_n\tau_n^{-1} \right\}, \quad 
\Tau^{\zeta}_n := \left\{ T\in\Tau_{\eps_n}\colon T\not\subset E_n, |\nabla_T \zeta_n|>\kappa_n\tau_n^{-1} \right\}.
 \]
 By the energy estimate \eqref{compestnew2} we have
 \[
 \left| E^{w}_n  \right|=
 \sum_{T\in \Tau^{w}_n} |T|\le 
 \frac{\tau_n^2}{\eps_n\kappa_n^2} 
 \sum_{T\in \calT_{\eps_n}} \eps_n |T|\, |\nabla_T w_n|^2
 \le \frac{\tau_n^2}{\eps_n\kappa_n^2} (M+1)
 \]
and similarly for the other one, so that 
 \[
 \left| E^{w}_n  \right| \leq  \frac{\tau_n^2}{\eps_n\kappa_n^2} (M+1), \qquad  \left| E^{\zeta}_n  \right| \leq  \frac{\tau_n^2}{\eps_n f^2(\sigma_n)\kappa_n^2} (M+1).
 \]
 Since for all $(\ol \beta_n, \ol v_n)\in \calA(\zeta_n,w_n)\cup \calC(\zeta_n,w_n)$  we have
 \[
\dG(\ol\beta_n,\beta_n) \leq 2c_1\kappa_n \quad \text{in } \Omega_n \setminus E^{\zeta}_n\setminus E_n  \qquad\text{and}\qquad
|\ol v_n-v_n|   \leq c_1\kappa_n \quad \text{in } \Omega_n \setminus E^{w}_n,
 \]
 with $
|\ol v_n-v_n|\le 1$ and
$\dG(\ol\beta_n,\beta_n)\le 2\max_T|\beta_n|$ on each simplex $T$ of the complement, where $|T|\max_T|\beta_n|^2\le C\int_T|\beta_n|^2\dx$ since $\beta_n$ is affine on $T$, using \eqref{f:l2bound}, $\calL^N(E_n)\to0$ (see \eqref{thmcomp:2'}), and the Cauchy--Schwarz inequality,
 the claim is proved choosing $(\kappa_n)$ such that  $\left| E^{w}_n  \right|, \left| E^{\zeta}_n  \right| \to 0$ (for example, $\kappa_n=\tau_n^{1/2}$ will do).

\medskip

It remains to find a subsequence which obeys \eqref{f:compn} for a given $(\beta_n, v_n)\in \calA(\zeta_n,w_n)$. Convergence of $v_n$  was proven in Proposition~\ref{p:prelCLB}\ref{p:prelCLBL1L2}, here we need to deal with $\beta_n$.
Since our topology is the one of $L^1_\G$ convergence, it is natural to work
in the metric space $X:=\Mno/\G$, with $x_0:=[0]$; note that $d_X([B],x_0)=|B|$ for all $B\in\Mno$. We set $u_n:=[\beta_n]\colon\Omega\to X$, which is bounded in $L^2(\Omega;X)$ by \eqref{f:l2bound}.

Pick an orthonormal basis $(\xi_i)$ of $\R^N$. For every $i$ and $\delta>0$, Proposition~\ref{p:prelCLB}\ref{p:prelCLBABS} with $\xi=\xi_i$ gives functions $h^{i,\delta}_n$ which obey \eqref{eqABSLinfty}, \eqref{eqlevarABSl}, and the precompactness assumption of Lemma~\ref{le:varABS}. By Lemma~\ref{le:varABS}, the sequence $(u_n)$ is precompact in $L^1(\Omega;X)$, so it has a subsequence $u_{n_k}$ converging
to some limit
$u\in
L^1(\Omega;X)$.

We next show that $u\in\SBV_0(\Omega;\On/\G)$. Fix $i$. By Fubini's theorem, passing to a further subsequence, $(u_{n_k})^{\xi_i}_y\to u^{\xi_i}_y$ in $L^1(\Omega^{\xi_i}_y;X)$ for $\hN$-a.e.\ $y$. We apply Proposition~\ref{p:prelCLB} to the sequence $(\zeta_{n_k},w_{n_k})$, whose energy is bounded by $M+1$, with $\theta=\theta_0$ and $\eta=1$. By \ref{p:prelCLBhatbeta}, for $\hN$-a.e.\ $y$ there are a further subsequence and $\beta^{\xi_i,y}\in\SBV_0(\Omega^{\xi_i}_y;\On)$ such that $\dG((\beta_{n_k})^{\xi_i}_y,\beta^{\xi_i,y})\to0$ in $L^1(\Omega^{\xi_i}_y)$ along it. Therefore
$u_y^{\xi_i}=[\beta^{\xi_i,y}]\in \SBV_0(\Omega_y^{\xi_i};\On/\G)$. By~\eqref{eqcpt1dlb}
and Proposition~\ref{prop:bpg}\ref{p:bpg:lower} we have
\begin{equation}
 \max_i \int_{{\xi_i}^\perp}
  |Du^{\xi_i}_y|(\Omega_y^{\xi_i})
 d\hN(y)\le \frac1c(1+C\theta_0)(M+1+C^{\theta_0}_{M+1}),
\end{equation}
which implies that $u\in BV$. Since each slice is in $\SBV_0(\Omega_y^{\xi_i};\On/\G)$, we conclude
$u\in \SBV_0(\Omega; \On/\G)$.

It remains to reconstruct an $\On$-valued function. For this we use the lifting result 
by Canevari and Orlandi \cite{CanOrl20JFA}
in the form obtained in 
\cite[Theorem 2.12 and Remark 2.13]{CCGMCont}, 
which states that for any $u\in \SBV_0(\Omega; \On/\G)$ there is $\beta\in 
 \SBV_0(\Omega; \On)$ with $u=[\beta]$ almost everywhere.

By definition of $\LG$-convergence, $\beta_{n_k} \to \beta$
in $\LG(\Omega;\Mn)$. This concludes the proof of compactness.
\end{proof}

 \begin{proof}[Proof of Theorem~\ref{thm:mainnew}(LB)]
Let $(\zeta_n, w_n) \colon \calV_{\e_n} \to  \Mno \times[0,1]$, $\beta \in L^1(\Omega; \On)$,
and $(\beta_n, v_n) \in \calA(\zeta_n, w_n)$
be such that \eqref{compnew} holds along the sequence $(\varepsilon_n)_n$.
We know that $\beta_n\to \beta$ in $L^1_\G$.
We can also assume that 
\[
\lim_{n \to \infty} \calF^D_{\eps_n}(\zeta_n, w_n)=M<+\infty,
\]
by (C) we can also assume $\beta \in \SBV_0(\Omega; \On)$.

Fix $\xi\in \SN$. Since $\beta_n\to\beta$ in $L^1_\G(\Omega;\Mno)$, by Fubini's theorem, passing to a subsequence (which may depend on $\xi$; this is irrelevant, since $\calF^D_{\eps_n}(\zeta_n,w_n)\to M$), we can assume that $(\beta_n)_y^\xi\to \beta_y^\xi$ in $L^1_\G(\Omega^\xi_y;\Mno)$ for $\hN$-a.e.\ $y$.
We fix $\theta\in(0,\theta_0]$ and $\eta\in(0,1]$, and apply Proposition~\ref{p:prelCLB} to this subsequence. By \ref{p:prelCLBhatbeta}, for $\hN$-a.e.\ $y\in \Pi_{\xi^\perp}(\Omega)$ there are a further subsequence and $\beta^{\xi,y}$ such that
$(\beta_{n_k})\xy \to \beta^{\xi,y}$ in $L^1_\G$, and \eqref{eqcpt1dlb} holds.
Therefore $[\beta_y^\xi]=[\beta^{\xi,y}]$ almost everywhere, for almost all $y$. Being both functions in $BV$, the condition holds also pointwise for the traces on the jump set. Since $g_\lambda$ is $\G$-invariant (recall Proposition~\ref{prop:bpg}\ref{p:bpg:0}), \eqref{eqcpt1dlb} gives
\begin{equation}\label{f:estonsl}
\int_{\xi^\perp}
\sum_{t\in J_{\beta^{\xi}_y}}
g_\lambda((\beta^{\xi}_y)^+(t),(\beta^{\xi}_y)^-(t)) d\hN(y)\le
(1+C\theta)(M+C^\theta_M\eta).
\end{equation}
The left-hand side of \eqref{f:estonsl} depends neither on $\theta$ nor on $\eta$. Letting first $\eta\to0$ and then $\theta\to0$, and using the slicing formula, we obtain
that for any $\xi\in \SN$ we have
 (shortening $\beta^\pm:=(\beta^{\xi}_y)^\pm$)
\begin{equation}\label{eqlbslicOmega}
	\begin{split}
	\int_{\Omega\cap J_\beta} g_\lambda(\beta^+,\beta^-)|\nu\cdot\xi| d\hN
	& =\int_{\xi^\perp} \sum_{t\in \Omega^\xi_y\cap J_{\beta_y^\xi}}
	g_\lambda(\beta^+,\beta^-) d\hN  \\ & \leq \liminf_{n \to \infty} \calF^D_{\eps_n}(\zeta_n, w_n; \Omega).
\end{split}
\end{equation}
Let  $A\subset\subset\Omega$ be a Lipschitz set. 
Then $\beta_n\to \beta$ also in $L^1_\G(A;\Mno)$, for the same $\beta$. The argument leading to~\eqref{eqlbslicOmega} then implies
 \begin{equation}\label{eqlbslicAlip}
 	\begin{split}
	\int_{A\cap J_\beta} g_\lambda(\beta^+,\beta^-)|\nu\cdot\xi| d\hN
	& =\int_{\xi^\perp} \sum_{t\in A^\xi_y\cap J_{\beta_y^\xi}}
	g_\lambda(\beta^+,\beta^-) d\hN \\ & \leq \liminf_{n \to \infty} \calF^D_{\eps_n}(\zeta_n, w_n; A).
	\end{split}
\end{equation}
We obtain the following:
if $A_1,\dots, A_J$ are open and Lipschitz,
their closures are disjoint and contained in $\Omega$, and $\xi_1,\dots, \xi_J\in \SN$, then
summing~\eqref{eqlbslicAlip} leads to
\begin{equation}
	\begin{split}
 \sum_j \int_{A_j\cap J_\beta}
 g_\lambda(\beta^+,\beta^-)|\nu\cdot\xi_j| d\hN
&  \le \sum_j \liminf_n \F_{\varepsilon_n}^D(\zeta_n, w_n; A_j) \\ &
 \le \liminf_n \F_{\varepsilon_n}^D(\zeta_n, w_n; \Omega). 
 \end{split}
\end{equation}
We can drop the assumption that the $A_j$ are Lipschitz, because 
for any $A_j\subset\subset\Omega$ there is a smooth set $A_j'$ with $A_j\subset A_j'\subset\subset\Omega$; choosing $A_j'$ in a sufficiently small neighborhood of $\overline{A_j}$, the closures of the $A_j'$ are still pairwise disjoint.
The lower bound (LB) then follows from a classical localization argument
(see  for example \cite[Lemma~15.2]{Bra02}).
\end{proof}

\section{Upper bound}\label{sec:ub}

The upper bound is proven through an explicit construction, similar to the one used for the continuum case in \cite{CCGMCont}. There are a few simplifications, since the discrete structure of the problem does not require test functions to be in $\SBVG$, it is only important that we control the energy. At the same time, there are additional difficulties, due to the fact that the construction 
in \cite{CCGMCont}
gives good control of the continuum energy, and we need to make sure that the estimates are still valid after interpolation. This is mostly relevant for the $f_\eps^2(v)|\nabla \beta|^2$ term, and is solved by showing that the 
phase-field variable in the one-dimensional cell problem can be chosen to be smooth and monotone. Therefore we start by revisiting the construction in Section~\ref{subsecglamnbda} (see \eqref{eqdefFlbetav}). 

We set for $L \geq 4$
\begin{equation}\label{eqdefregUT}
	\begin{split}
		\calU^L_{\mathrm{reg}} [ R^-,R^+]:= & \{   ( \beta,v)  \in   \,C^\infty(\R; \Mno \times [0,1]) \colon \\ &
		v\text{ nondecreasing in }\R^+,\ \text{nonincreasing in }\R^-,\\&
		v=1\text{ in }\R \sm I_{L-1},
		\beta'=0 \text{ on } \{v>1-\eta\} \text{ for some }\eta>0,\\
		&\beta=R^- \text{ in }(-\infty, -L+3),\,
		\beta=R^+ \text{ in }(L-3,+\infty)\,,\ \|\beta\|_\infty\leq\sqrt{d}\}.
	\end{split}
\end{equation}

\begin{lemma}\label{le:monot}
	Given $v\in H^1([a,b];[0,1])$, let $t_0\in \argmin v$. Then  there exists $v_*$ nonincreasing in $[a,t_0]$, nondecreasing in $[t_0,b]$ and such that
	\[
	v_* \in  H^1([a,b];[0,1]),\quad v_*\leq v, \quad
	v_*'=v'\chi_{\{v=v_*\}}.
	\]
\end{lemma}

\begin{proof}
	We show that the function
	\[
	v_*(t) :=
	\begin{cases}
		\min_{s\in [t,b] }v(s), & t \in [t_0,b], \\
		\min_{s\in [a,t]}v(s), & t \in [a,t_0] 
	\end{cases}
	\]
	satisfies the required properties. Clearly, $v_*\le v$, and $v_*$ is nonincreasing in $[a,t_0]$ and nondecreasing in $[t_0,b]$; both definitions give $v_*(t_0)=v(t_0)$.
	
	Let $t_0\le s<t\le b$. If $v_*(t)>v_*(s)$, then $v_*(s)=\min_{[s,t]}v=v(r)$ for some $r\in[s,t]$, since $v_*(s)=\bigl(\min_{[s,t]}v\bigr)\wedge v_*(t)$. Therefore
	\[
	0\le v_*(t)-v_*(s)\le v(t)-v(r)\le\int_s^t|v'(\varsigma)|\,d\varsigma,
	\]
	and the same estimate holds trivially if $v_*(t)=v_*(s)$. By symmetry, the analogous estimate holds in $[a,t_0]$. Hence $v_*$ is absolutely continuous, with $|v_*'|\le|v'|$ almost everywhere; in particular, $v_*\in H^1([a,b];[0,1])$.
	
	If $t\in(t_0,b)$ and $v_*(t)<v(t)$, by continuity of $v$ there is $\eps>0$ such that $v>v_*(t)$ in $(t-\eps,t+\eps)$. Since $v_*(t)=v(\ol t)$ for some $\ol t\in[t,b]$, necessarily $\ol t\ge t+\eps$, and therefore $v_*=v_*(t)$ in $(t-\eps,t+\eps)$. The same holds in $(a,t_0)$, so that $v_*'=0$ on the open set $\{v_*<v\}$. Finally, at almost every point of $\{v_*=v\}$ both functions are differentiable and the point is an accumulation point of $\{v_*=v\}$, so that $v_*'=v'$ there. This proves $v_*'=v'\chi_{\{v=v_*\}}$.
\end{proof}

\begin{lemma}\label{le:smoothv}
	Assume $R^+$, $R^- \in \On$, and fix $\theta\in(0,1]$. The following holds:
	\begin{enumerate}
		\item\label{le:smoothv1} 
		If $\lambda\in [0,+\infty)$,
		there exists   $L_0\ge 4$
		such that, for any $L\ge L_0$ there exists $(\beta_{L,\lambda},v_{L,\lambda})\in \calU^L_{\mathrm{reg}} [ R^-,R^+]$
				such that 
		\begin{equation}\label{profileeta}
			\hspace{2em} F_\lambda^L(\beta_{L,\lambda},v_{L,\lambda})
			\le
			g^*_\lambda(R^-,R^+) +\theta.
		\end{equation}
		If $\lambda=+\infty$ and  $g^*_\infty(R^-,R^+)<1$,  there exists   $L_0\ge 4$
		such that, for any $L\ge L_0$ there exists $(\beta_{L},v_{L})\in \calU^L_{\mathrm{reg}} [ R^-,R^+]$
		with $\beta_L(t)\in \On$ almost everywhere for which \eqref{profileeta} holds with
		\begin{equation}\label{profileetabis}
 	F_{\infty}^{L}(\beta,v):=
 	\begin{cases} F^{L}(\beta, v),& \text{ for } (\beta,v)\in H^1([-L,L];\On\times [0,1]),\\
 	 \infty, & \text{ otherwise.}
 	\end{cases}
\end{equation}	
		\item\label{le:smoothv2}
		There is $L_0\ge4$, depending only on $\theta$, such that for any $L\ge L_0$ and $\lambda \in [1,+\infty)$
		there exists $(\beta_{L,\lambda}, v_{L,\lambda})\in \calU^L_{\mathrm{reg}} [ R^-,R^+]$
		such that
		\begin{equation}\label{eql2boundbetatla'}\begin{split}
				F^L_{\lambda}(\beta_{L,\lambda}, v_{L,\lambda})
				\le 1+ \theta, \quad
				&\beta_{L,\lambda}(t)=R^+  \text{ for }  t >\frac\theta\lambda, \quad \beta_{L,\lambda}(t)=R^-  \text{ for }  t <-\frac\theta\lambda,\\
				&	v_{L,\lambda}(t)= 0 \qquad \text{for }  |t|\leq \frac{\theta}{4}.
			\end{split}
		\end{equation}
		Moreover, $v_{L,\lambda}$ does not depend on $\lambda$, and
		\begin{equation}\label{eq-lemma-ii-stima}
			\|v'_{L,\lambda}\|_{L^\infty}+
			\|v''_{L,\lambda}\|_{L^\infty}\le \frac{C_0}{\theta}
		\end{equation}
		for a universal constant $C_0>0$.
\end{enumerate}
\end{lemma}

\newcommand{\labelinizio}{a}
\newcommand{\labelmineta}{b}
\newcommand{\labelreparam}{c}
\newcommand{\labellemma}{d}
\newcommand{\labelshift}{e}
\newcommand{\labelmoll}{{f}}
\newcommand{\labelsemifinal}{g}

\begin{proof}
To prove \ref{le:smoothv1},
we first choose 
$L_\theta>0$ and
a couple  $(\beta, v) \in \mathcal{U}^{L_\theta}[R^-, R^+]$ as follows.

If $\lambda<\infty$
by the definition in \eqref{glambda}
we can choose 
$(\beta, v)$ which satisfies
\begin{equation}\label{1902261320}
	F_{\lambda}^{L_\theta}(\beta, v)< g^*_\lambda(R^-, R^+) +\theta.
\end{equation}

If $\lambda=\infty$ and $g^*_\infty(R^-, R^+)<1$, 
we choose $(\beta, v)$ which satisfies
\begin{equation}\label{1902261320bis}
	F_{\infty}^{L_\theta}(\beta,v)< g^*_\infty(R^-, R^+) +\theta.
\end{equation}
This can be done by
\cite[Lemma~4.5(ii)]{CCGMCont}.

We notice that we can assume that $\|\beta\|_\infty \leq \sqrt{d}$, otherwise we
truncate $\beta$ by using
the function 
\begin{equation}\label{f:proj}
	\Phi(B):=\begin{cases}
		B\quad &\hbox{if } |B|\leq  \sqrt d,\\
		\displaystyle{\sqrt d \frac{B}{|B|}} \quad &\hbox{if } |B|> \sqrt d.
	\end{cases}
\end{equation}
In fact, from the definition of $\Phi$ one has
$\dist(\Phi(B), \On)\leq \dist(B, \On)$ for any matrix $B$, and
since $\Phi$ is 1--Lipschitz we deduce that
$|\nabla {\Phi}(\beta)| \leq |\nabla \beta|$.  In conclusion, \eqref{1902261320} holds for ${\Phi}(\beta)$.

By the monotonicity of $f$, for any $\eta\in(0,1/4)$, setting 
$v_\eta(t):=v(t) \wedge (1-\eta)$, we have
\begin{equation}\label{1902261716}
	F_\lambda^{L_\theta}(\beta,v_\eta)\leq  F_\lambda^{L_\theta}(\beta,v) + L_\theta\eta^2.
\end{equation}

By Young's inequality, it holds that
\begin{equation}
	\int_{-L_\theta}^{L_\theta} \sqrt{(1-v_\eta)^2 + 4\lambda \, \dist^2(\beta, \On)} \sqrt{f^2(v_\eta) |\beta'|^2+|v_\eta'|^2} \dt
	\leq  F_\lambda^{L_\theta}(\beta,v_\eta),
\end{equation}
where, if $\lambda=\infty$, since $\beta\in\On$ almost everywhere, the term $4\lambda\,\dist^2(\beta,\On)$ is understood as $0$.

In \cite[Proposition~4.2]{CCGMCont} it is proved that
\begin{equation}\label{invpar}
	\begin{split}
		g^*_\lambda(R^-, R^+) &=\ol g_\lambda(R^-, R^+):=\inf_{(\tbeta, \tv) \in \mathcal{U}^1[R^-, R^+]} \Fgeo_{\lambda}(\tbeta, \tv), \qquad 
		\lambda \in [0,+\infty), \\
		g^*_\infty(R^-, R^+) & = \sup_{\lambda>0} \ol g_\lambda(R^-, R^+),
	\end{split}
\end{equation}
where $\Fgeo_{\lambda}$ denotes the $\eps$-independent geodesic functional,
\begin{equation}\label{gbarla'}
	\begin{split}
		\Fgeo_{\lambda}(\tbeta, \tv):=\int_{-1}^1 \sqrt{(1-\tv)^2 + 4\lambda \, \dist^2(\tbeta, \On)} \sqrt{f^2(\tv) |\tbeta'|^2+|\tv'|^2} \dt.
	\end{split}
\end{equation} 

By reparametrization, one can replace $(\beta, v_\eta)$ with a pair 
$(\tbeta, \tv_\eta)\in H^1([-1,1];\Mn\times[0,1])$ such that
\begin{equation}
	\Fgeo_\lambda(\tbeta, \tv_\eta)
	\leq  F_\lambda^{L_\theta}(\beta,v_\eta).\end{equation}
We can further assume (recall~\eqref{eqdefcalUT})
\begin{equation}\label{eqbchattbetaveta}
	\text{
		$(\tbeta, \tv_\eta)=(R^-,1-\eta)$  on $(-1,-1/2)$, and 
		$(\tbeta, \tv_\eta)=(R^+,1-\eta)$  on $(1/2,1)$.}
\end{equation}
By Lemma~\ref{le:monot}, there is $v_*$ with $v_*\le  \tv_\eta$ which is nonincreasing in $[-1,\ol t]$ and nondecreasing in $[\ol t,1]$ for some $\ol t\in (-1,1)$ such that
\begin{equation}
	\begin{split}
		\int_{\{v_*\neq  \tv_\eta\}}& \sqrt{1 + 4\lambda \, \frac{\dist^2(\tbeta, \On)}{(1-v_*)^2}} \sqrt{(1-v_*)^2f^2(v_*) |\tbeta'|^2} \dt\\
		&\leq 	\int_{\{v_*\neq  \tv_\eta\}} \sqrt{1 + 4\lambda \, \frac{\dist^2(\tbeta, \On)}{(1- \tv_\eta)^2}} \sqrt{(1- \tv_\eta)^2f^2( \tv_\eta) |\tbeta'|^2} \dt,
	\end{split}
\end{equation}
where we used  that the map $s\mapsto (1-s)f(s)$ is nondecreasing. Then as a consequence of  \eqref{gbarla'} and the fact that $v_*'=0$ on the set $\{v_*\ne   \tv_\eta\}$ we conclude
$$
\Fgeo_\lambda(\tbeta,v_*)\leq \Fgeo_\lambda(\tbeta,  \tv_\eta).
$$
In order to obtain smooth functions, we mollify. To preserve the monotonicity of $v_*$ it is important to separate the two regions in which the function is monotone (increasing and decreasing respectively), so that we first introduce a flat region around the minimum.
We then set
\begin{equation}
	(\hbeta, \hv)(t):=
	\begin{cases}
		(\tbeta, v_*)(t+\eta), & \text{ if } t\in (-1,\ol t-\eta),\\
		(\tbeta, v_*)(\ol t), & \text{ if } t\in (\ol t-\eta, \ol t+\eta),\\
		(\tbeta, v_*)(t-\eta), & \text{ if } t\in (\ol t+\eta,1). 
	\end{cases}
\end{equation}
It is immediate that $\Fgeo_\lambda(\hbeta,\hv)= \Fgeo_\lambda(\tbeta, v_*)$, and 
\begin{equation}\label{eqbchattbv}
	\text{
		$(\hbeta, \hv)=(R^-,1-\eta)$  on $(-1,-3/4)$, and 
		$(\hbeta, \hv)=(R^+,1-\eta)$  on $(3/4,1)$.}
\end{equation}
Now for $\rho$ small enough chosen below, and $\varphi\in C_c^\infty(0,1)$, $\|\varphi\|_{L^1}=1$, we define
$\varphi_\rho(s):=\rho^{-1}\varphi(s/\rho)$ and then, for $\lambda<\infty$,
\begin{equation*}
	(\beta^\rho, v^\rho):= (\hbeta,  \hv) \ast \varphi_{\rho}.
\end{equation*}
If $\lambda=\infty$, then $\hbeta$ is a continuous function taking values in the manifold $\On$, then $\hbeta\ast \varphi_{\rho}$ is uniformly close to $\On$. In this case, 
\begin{equation}\label{eqdefbetamoll}
	(\beta^\rho, v^\rho):= (\Pi_{\On}(\hbeta\ast \varphi_{\rho}),
	\hv \ast \varphi_{\rho}),
\end{equation}
where $\Pi_{\On}$ is the projection onto $\On$, which is smooth in a neighbourhood of $\On$.
These functions are smooth, obey \eqref{eqbchattbetaveta} on the smaller intervals $(-1,-7/8)$, $(7/8,1)$, $v^\rho$ still has the required monotonicity. Since $v^\rho\le 1-\eta$ uniformly, the integrand in $\Fgeo_\lambda$ is continuous, and we easily obtain
\begin{equation}
	\lim_{\rho\to0} \Fgeo_\lambda(\beta^\rho, v^\rho)=\Fgeo_\lambda(\hbeta, \hv). 
\end{equation}
Therefore we can fix a $\bar\rho\in(0,\eta\wedge\frac18)$ such that
\begin{equation}
	\Fgeo_\lambda(\beta^{\bar\rho}, v^{\bar\rho})\le \Fgeo_\lambda(\hbeta, \hv)+\theta.
\end{equation}

Setting $(\ol\beta, \ol v):=(\beta^{\bar\rho}, v^{\bar\rho})$ and putting things together,
up to now we have shown that for any $\eta\in (0,( \theta/L_\theta)^{1/2}\wedge\theta\wedge1/4)$ there is a pair $(\ol\beta,\ol v)\in C^\infty([-1,1], \Mn \times [0,1])$ such that
\begin{equation}\label{eqestollambda4theta}
	\begin{split}
		\Fgeo_\lambda( \ol\beta,\ol v)& \leq   g^*_\lambda(R^-, R^+) +3\theta, \ \|\ol \beta\|_\infty\leq \sqrt d,
		\ \text{$\ol v\le 1-\eta$, monotone on $[-1, \ol t]$ and $[\ol t, 1]$,}\\
		& \text{
			$(\ol \beta, \ol v)=(R^-,1-\eta)$  on $(-1,-7/8)$, and 
			$(\ol \beta, \ol v)=(R^+,1-\eta)$  on $(7/8,1)$.}
	\end{split}
\end{equation}
Moreover, if $\lambda=+\infty$, we have $\ol\beta(t)\in\On$ almost everywhere.

In order to go back to the functional $F^L_\lambda$, we need to reparametrize again, in a controlled way that does not destroy the regularity properties we gained.  Further, we need to fix the boundary values of $\ol v$.
Following \cite[Proposition~4.2]{CCGMCont} we define the reparametrization function by
\begin{equation}\label{1902241041}
	\psi_\eta(t):=2 \int_{\ol t}^t  \sqrt{\frac{f^2(\ol v) |\ol \beta'|^2+|\ol v'|^2+\eta}{(1-\ol v)^2 + 4 \lambda \, \dist^2(\ol \beta, \On)}}  \,\mathrm{d}s, \qquad t\in[-1,1],
\end{equation} 
which is smooth, with smooth inverse, and $\psi_\eta(\ol{t})=0$. We then set
$L_\eta:=4 + (\psi_\eta(1) \vee (-\psi_\eta(-1)))$,
fix $\phi\in C^\infty(\R)$ nondecreasing, with $\phi=0$ on $(-\infty,0]$ and $\phi=1$ on $[1,\infty)$,
and define
\begin{equation}\label{eqdefbetavsemifinal}
	\begin{split}
		\beta_{L_\eta,\lambda} (t):= &
		\begin{cases}
			R^-, & t\le\psi_\eta(-1), \\
			\ol{\beta}(\psi_\eta^{-1} (t)), & \psi_\eta(-1)\le t\le\psi_\eta(1), \\
			R^+, & t\ge\psi_\eta(1),
		\end{cases}
		\\
		v_{L_\eta,\lambda}(t):= &
		\begin{cases}
			\ol{v} (\psi_\eta^{-1} (t)), & \psi_\eta(-1)\le t\le\psi_\eta(1),\\
			1-\eta+\eta\,\phi(t-\psi_\eta(1)-1), & t\ge\psi_\eta(1), \\
			1-\eta+\eta\,\phi(\psi_\eta(-1)-1-t), & t\le\psi_\eta(-1).
		\end{cases}
	\end{split}
\end{equation}
Then $v_{L_\eta,\lambda}=1-\eta$ on $[\psi_\eta(1),\psi_\eta(1)+1]$ and on $[\psi_\eta(-1)-1,\psi_\eta(-1)]$, $v_{L_\eta,\lambda}=1$ outside $[\psi_\eta(-1)-2,\psi_\eta(1)+2]\subset I_{L_\eta-2}$, and $\beta_{L_\eta,\lambda}'\ne0$ only in $[\psi_\eta(-1),\psi_\eta(1)]\subset I_{L_\eta-4}$, where $v_{L_\eta,\lambda}\le1-\eta$. By \eqref{eqestollambda4theta}, these functions are smooth and $v_{L_\eta,\lambda}$ has the required monotonicity, so that $(\beta_{L_\eta,\lambda}, v_{L_\eta,\lambda})\in \calU^{L}_{\mathrm{reg}} [ R^-,R^+]$ for every $L\ge L_\eta$.
A straightforward computation, using that $\ol{\beta}$ is bounded by $\sqrt{d}$, shows that the part of the energy in $[\psi_\eta(-1),\psi_\eta(1)]$ is at most $c_\lambda\sqrt\eta+\Fgeo_\lambda(\ol{\beta},\ol{v})$, for some constant $c_\lambda>0$ depending only on $\lambda$ and $d$. Outside this interval $\beta_{L_\eta,\lambda}$ is constant, and $v_{L_\eta,\lambda}$ differs from $1$ only on two intervals of length $2$, where $1-v_{L_\eta,\lambda}\le\eta$ and $|v_{L_\eta,\lambda}'|\le\eta\|\phi'\|_{L^\infty}$. Therefore, for every $L\ge L_\eta$,
\begin{equation}\label{1902261715a}
	F^{L}_\lambda(\beta_{L_\eta,\lambda}, v_{L_\eta,\lambda})\leq
	c_\lambda	\sqrt\eta + C_\phi\eta^2 + \Fgeo_\lambda(\ol{\beta},\ol{v}),
\end{equation}
with $C_\phi:=1+2\|\phi'\|_{L^\infty}^2$.
Recalling \eqref{eqestollambda4theta}, we see that we can choose $\eta$ sufficiently small to have
\begin{equation}\label{1902261715b}
	F^{L}_\lambda(\beta_{L_\eta,\lambda}, v_{L_\eta,\lambda})\leq  g^*_\lambda(R^-, R^+) +4\theta
	\qquad\text{for all }L\ge L_\eta.
\end{equation}
Replacing $\theta$ by $\theta/4$, this concludes the proof of \ref{le:smoothv1}, with $L_0:=L_\eta$ and $(\beta_{L,\lambda},v_{L,\lambda}):=(\beta_{L_\eta,\lambda}, v_{L_\eta,\lambda})$ for all $L\ge L_0$. 	

\medskip

We next prove \ref{le:smoothv2}, which will be the starting point for the construction of the competitors
for the upper bound
in the case $g^*_\infty(R^-, R^+)=1$.
It is a minor modification of
the competitors constructed explicitly in \cite[Lemma~4.5(iii)]{CCGMCont}; the main difference is that the width of the region where $v$ vanishes does not depend on $\lambda$.
Let $L\ge4$ and $\lambda\ge1$, and set $\eta:=\theta/(16d\lambda)\le\theta/16$ and $\rho:=\theta/8$. With the mollifier $\varphi_\rho$ of \eqref{eqdefbetamoll} we set $v_{L,\lambda}:=\varphi_\rho\ast\hat{v}$, where
\begin{equation*}
	\hat{v}(t):=
	\begin{cases}
		0, &\text{ if } 0\le |t|<\theta/2,\\
		1-e^{(\theta/2-|t|)/2},
		&\text{ if } \theta/2\le |t|\le L-5/3,\\
		\text{affine}
		&\text{ if } L-5/3< |t|< L-4/3,\\
		1,
		&\text{ if } |t|\ge L-4/3,
	\end{cases}
\end{equation*}
and, with $\widehat{\phi}\in C^\infty(\R;[0,1])$ such that $\widehat{\phi}=0$ on $(-\infty,-1]$ and $\widehat{\phi}=1$ on $[1,\infty)$,
\begin{equation*}
	\beta_{L,\lambda}(t):=R^-+(R^+-R^-)\,\widehat{\phi}\Big(\frac t\eta\Big).
\end{equation*}
Then $\beta_{L,\lambda}=R^\pm$ for $\pm t\ge\eta$, $|\beta_{L,\lambda}|\le\sqrt d$ by convexity of the norm, and, since $\varphi_\rho$ is supported in $(0,\rho)$, $v_{L,\lambda}=0$ on $(-\theta/2+\rho,\theta/2)\supset[-\theta/4,\theta/4]\supset[-\eta,\eta]$. Mollification preserves the monotonicity of $\hat{v}$ on $\R^-$ and on $\R^+$ (because $\hat{v}=0$ on $(-\theta/2,\theta/2)$ and $\rho<\theta/2$), and $v_{L,\lambda}=1$ outside $I_{L-1}$; therefore $(\beta_{L,\lambda}, v_{L,\lambda})\in\calU^L_{\mathrm{reg}}[R^-,R^+]$.
Since $s\mapsto(1-s)^2$ and $p\mapsto|p|^2$ are convex, by Jensen's inequality the Modica--Mortola part $\int\frac14(1-v)^2+|v'|^2\dt$ of the energy does not increase under mollification. Further, $f^2(v_{L,\lambda})|\beta_{L,\lambda}'|^2=0$, and $\dist^2(\beta_{L,\lambda},\On)\le|R^+-R^-|^2\le4d$ on $(-\eta,\eta)$, and $=0$ elsewhere. A direct computation then gives
\begin{equation*}
	F_\lambda^L(\beta_{L,\lambda}, v_{L,\lambda})
	\le \frac\theta4+1+Ce^{-L/2}+8d\lambda\eta=1+\frac{3\theta}4+Ce^{-L/2},
\end{equation*}
with $C$ universal: the region $\{|t|<\theta/2\}$ contributes $\theta/4$, each of the two exponential profiles at most $\frac12$, and the affine parts at most $Ce^{-L/2}$.
Choosing $L_0\ge4$ such that $Ce^{-L_0/2}\le\theta/4$ we obtain \eqref{eql2boundbetatla'}, since $\eta\le\theta/\lambda$.
Finally, $v_{L,\lambda}$ does not depend on $\lambda$, $\|v_{L,\lambda}'\|_{L^\infty}\le\|\hat{v}'\|_{L^\infty}\le2$, and $\|v_{L,\lambda}''\|_{L^\infty}\le\|\varphi_\rho'\|_{L^1}\|\hat{v}'\|_{L^\infty}\le C/\rho$, which gives \eqref{eq-lemma-ii-stima}.

\end{proof}

\begin{proof}[Proof of Theorem~\ref{thm:mainnew}(UB)] Let $\beta \in \SBV_0(\Omega;\On)$ be given. We can assume without loss of generality that $G$ in~\eqref{f:fzerointro} is the identity. The proof is divided into three steps.
\\
\noindent \textit{Step 1: Preliminaries.}
As in \cite[Theorem~5.6]{CCGMCont}, we use
the density result	\cite[Lemma~4.1]{BellettiniChambolleGoldman2014}
to obtain that 
there exist open sets $\Omega_k \supset\supset \Omega$ and functions $\beta_k \in \SBV_0(\Omega_k;\On)$ such that
\[
\beta_k \to \beta \quad \text{in } L^1(\Omega;\On),
\qquad
\F^\lambda(\beta,1)
=
\lim_{k\to\infty}\F^\lambda(\beta_k,1;\Omega_k),
\]
and $J_{\beta_k}$ is a finite union of $(N{-}1)$-dimensional simplices.
 As done in the proof of \cite[Theorem~5.6]{CCGMCont}, we remark that  $\beta_k$ takes values in $\On$ since it coincides pointwise with suitable values of $\beta$.

Therefore, it suffices to prove the statement under the additional assumptions that $\Omega \subset\subset \Omega'$,
$\beta \in \SBV_0(\Omega';\On)$ is piecewise constant on finitely many polyhedra,
and the jump set is a finite union of $(N{-}1)$-dimensional simplices $F_l$.

Let $R_l^\pm \in \On$ denote the two traces of $\beta$ on $F_l$. Then
\[
\F^\lambda(\beta,1;\Omega')
=
\sum_l \calH^{N-1}(F_l)\, g_\lambda(R_l^-,R_l^+).
\]
\noindent\textit{Step 2: Construction around a single infinite interface.}
We first assume that the limit function is of the form
\begin{equation}\label{eqsingleinterface}
 \beta(x)=\begin{cases}
           R^+, & \text{ if } (x-x_0)\cdot\nu>0 , x\in\Omega, \\
           R^-, & \text{ if } (x-x_0)\cdot\nu\le 0, x\in\Omega\\
          \end{cases}
\end{equation}
for some $\nu\in \SN$, $x_0\in\R^N$, $R^\pm\in \On$.
We
choose $G\in\G$ realizing the optimal value
$
g_\lambda(R^-,R^+)
=
g_\lambda^*(R^-,G^{-1}R^+)
$. 
 To simplify notation we assume that
$$
g_\lambda(R^-,R^+)
=
g_\lambda^*(R^-,R^+).
$$
This amounts to replacing $R^+$ by $G^{-1}R^+$; since the discrete energy depends on $\zeta$ only through $[\zeta]$ (see the discussion after \eqref{f:gradT}) and convergence is in $L^1_\G$, this does not affect the argument, also when several interfaces are combined in Step~3.
Fix  $\theta>0$, its
value will tend to zero at the end. Define
 $\hat\lambda\in [0,\infty]$ by
 \begin{equation}\label{11051312}
 	\hat\lambda:=\hat\lambda_\eps:=\begin{cases}
 		\frac{\eps}{\deleps}, & \text{ if } \lambda=\infty \text{ and } g^*_\infty(R^-,R^+)=1 \\
	\lambda, & \text{ otherwise}.
 	\end{cases}
 \end{equation}
 We then fix $L$ as  in Lemma~\ref{le:smoothv}. Then 
there exist $(\widetilde\beta,\widetilde v)\in  \calU^L_{\mathrm{reg}} [ R^-,R^+]$  such that
\begin{equation}
	\label{eq-UB-estimate1}
F_{\hat\lambda}^L(\widetilde\beta,\widetilde v)
\le
g_{\lambda}(R^-,R^+)+ \theta .
\end{equation}
We denote by $\eta$ the corresponding parameter from the definition of $\calU^L_{\mathrm{reg}} [ R^-,R^+]$, and set,
\begin{equation}\label{eqlimsupdefwidetildevt}
  \widetilde v^\theta(t) :=
 \begin{cases}
  \widetilde v(t+\theta), & \text{ if }  t\le -\theta,\\
 \widetilde v(0), & \text{ if } -\theta< t<\theta,\\
\widetilde v(t-\theta), & \text{ if } \theta\le t.
   \end{cases}
\end{equation}
Then $\widetilde v^\theta(t)\le \widetilde v(t')$ whenever $|t-t'|\le \theta$, $\widetilde v^\theta(t)=1$
if $|t|\ge L$.
We then define
\begin{equation}\label{11051311}
  (\beta_\varepsilon,v_\varepsilon^\theta)(x) :=
 (\widetilde \beta, \widetilde v^\theta)\left(\frac{(x-x_0)\cdot \nu}{\eps}\right),
\end{equation}
with $x_0$ and $\nu$ as in \eqref{eqsingleinterface}. We also write $v_\eps(x):=\widetilde{v}((x-x_0)\cdot \nu/\eps)$ for the unshifted profile, and we set
\begin{equation}\label{eqlimsupdefweps}
	(\zeta_\eps, w_\eps)(x):=
	(\beta_\eps, v_\eps^\theta)(x) \hskip5mm
	\text{ for } x\in \calV_\eps.
\end{equation}
We next estimate the energy in a portion of this interface. For a fixed $(N-1)$-dimensional convex polytope $F\subset \{x: (x-x_0)\cdot\nu=0\}$, our goal is to show that
\begin{equation}\label{11050921}
\limsup_{\eps\to0} \Fd_\e (\zeta_\eps,w_\eps;F+\R\nu)\le
\calH^{N-1}(F)\left(g_\lambda(R^-,R^+) +  C\theta\right)  .
\end{equation}
Pick a simplex $T\in \calT_\eps$ with $T\subset F+\R \nu$. For every
$\alpha\in \Verti$  and every $x\in T$
we have
$|\alpha-x|\le c_1\tau_\eps\le \theta\eps$, and therefore
$w_\eps(\alpha)\le v_\varepsilon(x)$. By monotonicity of $f_\eps$, this implies that
\begin{equation}\label{eqHepsfeps}
 H_\e (w_\e,T)\le f_\eps^2(v_\varepsilon(x)).
\end{equation}
We next estimate
\begin{equation}\label{eqestimatebetaepsT}
\sum_{T\in \calT_\eps^{F+\R\nu}}
 H_\e (w_\e,T)
|T| \, |\nabla_T\zeta_\eps|^2.
\end{equation}
We distinguish the two cases, as in~\eqref{11051312}. If $\lambda=\infty$ and $g_\infty^*(R^-,R^+)=1$, then, recalling Lemma~\ref{le:smoothv}\ref{le:smoothv2}, $\beta_\eps$ is constant at distance larger than $\theta\eps/\hat\lambda_\eps\le\theta\eps/2$ from the interface (for $\eps$ small). Since $\widetilde{v}(0)=0$, by \eqref{eqlimsupdefwidetildevt} we have $w_\eps=0$ at every node at distance less than $\theta\eps$ from the interface. As the diameter of $T$ is less than $\theta\eps/2$ for $\eps$ small, $w_\eps=0$ at all vertices of every simplex on which $\zeta_\eps$ is not constant, so that $H_\eps(w_\eps,T)=0$ there (recall $f(0)=0$), and \eqref{eqestimatebetaepsT} is zero.

In the other case, $\tbeta$ belongs to $W^{2,\infty}(\R)$.
We observe that
$|\nabla_T\zeta_\eps|\le
|L(T; \zeta_\eps)|$.
Here and below we shorten
$L(T; \zeta_\eps)=L(T; \zeta_\eps(\Verti))$.
Further, we observe that
it suffices to consider the simplices
$T\subset F+(-L\eps, L\eps)\nu$, because outside this set $L(T;\zeta_\eps)$ vanishes.
The total volume of this set is $2L\eps \calH^{N-1}(F)$.

Since for any function $h\in C^2(\R^N,\Mn)$,
one has
\begin{equation}\label{eqnablahT}
 \|L(T,h)-\nabla h\|_{L^\infty(T)}\le
 C \diam(T) \|\nabla^2 h\|_{L^\infty(T)},
\end{equation}
with $C$ depending only on the two parameters $c_0$ and $c_1$ in \eqref{f:boundstau}, then
from \eqref{eqnablahT} we obtain, using $\tbeta\in W^{2,\infty}(\R)$,
\begin{equation}
 \|\nabla\beta_\eps-L(T; \zeta_\eps)\|_{L^\infty(T)}
 \le C \diam(T) \|\nabla^2\beta_\eps\|_{L^\infty(T)}
 \le C \tau_\eps \frac{1}{\e^2} \|\beta''\|_{L^\infty(\R)} .\end{equation}
In particular, for any $\rho>0$ we have
\begin{equation}
 |T|\, |L(T; \zeta_\eps)|^2
 \le
 (1+\rho)\int_T |\nabla\beta_\eps|^2 \dx
 + \frac{C}{\rho} |T|\frac{\tau_\eps^2}{\e^4}  \|\tbeta''\|^2_{L^\infty(\R)},
\end{equation}
so that, recalling the pointwise estimate \eqref{eqHepsfeps},
\begin{equation}\label{eqestimatebetaepsTpart12}
\sum_{T\in \calT_\eps^{F+\R\nu}}
 H_\e (w_\e,T)
|T| \, |\nabla_T\zeta_\eps|^2
\le
(1+\rho)
\int_{F+\R\nu}
f_\eps^2(v_\e(x))|\nabla\beta_\eps|^2 \dx
+ \mathrm{II}.
\end{equation}

The second term only involves simplices on which $\zeta_\eps$ is not constant. At all vertices of such simplices $w_\eps\le1-\eta$, since $\widetilde{\beta}'\ne0$ only where $\widetilde{v}\le1-\eta$ (see \eqref{eqdefregUT}) and $w_\eps(\alpha)\le \widetilde{v}(t)$ whenever $|t-(\alpha-x_0)\cdot\nu/\eps|\le\theta$. Using this and
recalling that $f(s)\le C|\ln(1-s)|/(1-s)$,
we have
\begin{equation}\label{eqestimatebetaepsTpart12b}
\begin{split}
\mathrm{II}:=&\sum_{T\in \calT_\eps^{F+(-L\eps, L\eps)\nu}} H_\eps(w_\eps, T) \frac{C}{\rho} |T|\frac{\tau_\eps^2}{\e^4} \|\tbeta''\|^2_{L^\infty(\R)}\,
\\
\le& \sum_{T\in \calT_\eps^{F+(-L\eps, L\eps)\nu}}\frac{C \eps\ln^2\eta}{\eta^2\rho}
|T|\frac{\tau_\eps^2}{\e^4} \|\tbeta''\|^2_{L^\infty(\R)}
= \frac{C \ln^2\eta}{\eta^2\rho}
\frac{\tau_\eps^2}{\e^3}\calH^{N-1}(F)2\eps  \,L  \|\tbeta''\|^2_{L^\infty(\R)}.
\end{split}\end{equation}

We next address the  $\AT_\eps^D$  term. Recall that $\tv\in W^{2,\infty}(\R)$ and in the case $\lambda=\infty$ and $g_\infty(R^-,R^+)=1$ satisfies \eqref{eq-lemma-ii-stima}.
For the gradient term we can repeat the argument above (the shift in \eqref{eqlimsupdefwidetildevt} does not change the Dirichlet integral),  and obtain,
similarly to \eqref{eqestimatebetaepsTpart12},
for any $\rho>0$
\begin{equation}
 |T|\, | \nabla_T w_\varepsilon |^2
 \le
 (1+\rho)\int_T |\nabla v^\theta_\eps|^2 \dx
 + \frac{C}{\rho} |T|\frac{\tau_\eps^2}{\e^4}\| \tv''\|_{L^\infty(\R)},
\end{equation}
and summing
\begin{equation}\label{eqestimatevepsTpart12a}
\eps\sum_{T\in \calT_\eps^{F+\R\nu}}
 |T| \, | \nabla_T w_\varepsilon |^2
\le
\eps(1+\rho)
\int_{F+\R\nu}
|\nabla v_\eps|^2 \dx
 + \eps \calH^{N-1}(F)L\eps
 \frac{C}{\rho}\frac{\tau_\eps^2}{\e^4}\| \tv''\|^2_{L^\infty(\R)}.
\end{equation}
It remains to estimate the $(1-v)^2/\eps$ term.
For any $x\in T$ and $\alpha\in \Verti$, 
\begin{equation}
 |v^\theta_\eps(x)-v^\theta_\eps(\alpha)|\le C  \frac{\tau_\eps}{\eps}\|\tv'\|_{L^\infty(\R)}
\end{equation}
so that
\begin{equation}
\frac{|T|}{N+1}
	\sum_{\alpha \in \Verti}  \frac{(1-w_\eps(\alpha))^2}{4\e} 
\le 
 (1+\rho) \int_T  \frac{(1-v^\theta_\eps(x))^2}{4\e}
	\dx
	+ \frac{C}{\rho\eps} |T|  \frac{\tau_\eps^2}{\eps^2}\|\tv'\|^2_{L^\infty(\R)}
	\end{equation}
and summing over all simplices
\begin{equation}\label{eqestimatevepsTpart12}
	\begin{split}
\sum_{T\in \calT_\eps^{F+\R\nu}}
&\frac{|T|}{N+1}
\sum_{\alpha \in \Verti}  \frac{(1- w_\varepsilon(\alpha))^2}{4\e} \\
&\le 
(1+\rho) \int_{F+\R\nu}  \frac{(1-v^\theta_\eps(x))^2}{4\e}
\dx
+ \frac{C}{\rho\eps}   \frac{\tau_\eps^2}{\eps^2}\calH^{N-1}(F) L\eps \|\tv'\|^2_{L^\infty(\R)}\\
&
\le (1+\rho) \int_{F+\R\nu}  \frac{(1-v_\eps(x))^2}{4\e}
\dx
+ \frac{C}{\rho\eps}   \frac{\tau_\eps^2}{\eps^2}\calH^{N-1}(F) L\eps \|\tv'\|^2_{L^\infty(\R)}+ \theta \calH^{N-1}(F).
	\end{split}
\end{equation}
Finally, we need to estimate the penalization term  $\frac{1}{\deleps}\sum_{T\in \calT_\eps^{F+\R\nu}} |T| \DD(\zeta_\eps,T)$, defined in \eqref{defDdiscr}. 

Again, we distinguish the two cases. If $\lambda=\infty$ and $g_\infty^*(R^-,R^+)=1$, then
$\tbeta$ is constant (and in $\On$) at distance larger than $\theta/\hat\lambda_\eps$ from the origin, and $|\zeta_\eps|\le\sqrt d$. Therefore $\DD(\zeta_\eps,T)=0$ unless $T$ has a vertex at distance at most $\theta\eps/\hat\lambda_\eps$ from the interface, and
\begin{equation}\label{eq-penaliz-infty-case}
\frac{1}{\deleps}  \sum_{T\in \calT_\eps^{F+\R\nu}}
	|T| \DD(\zeta_\eps,T) \le C\frac{1}{\delta_\eps}
\left( \frac{\theta\eps}
 {\hat\lambda_\eps}+c_1\tau_\eps\right) \calH^{N-1}(F)
 =C\Big(\theta+\frac{\tau_\eps}{\delta_\eps}\Big)\calH^{N-1}(F).
\end{equation}
While if $\lambda=\infty$ and $g^*_\infty(R^-,R^+)<1$, since $\beta_\eps\in\On$ we have
\begin{equation}\label{eqestimatevepsDdelta0}
	\frac{1}{\deleps} \sum_{T\in \calT_\eps^{F+\R\nu}}
	|T| \DD(\zeta_\eps, T)
	=0.
\end{equation}
In the  case $\lambda<\infty$ we estimate
\begin{equation*}
 |T| \DD(\zeta_\eps, T)\le (1+\rho) \int_T \dist^2(\beta_\eps, \On) \dx
 + \frac{C}{\rho} \frac{\tau_\eps^2}{\varepsilon^2}  |T|\|\tbeta'\|_{L^\infty}^2,
\end{equation*}
so that, summing over $T\in \calT_\eps^{F+\R\nu}$, and using that $\dist^2(\tbeta,\On)\le4d$ we have
\begin{equation}\label{eqestimatevepsDdelta}
	\begin{split}
	 \frac{1}{\deleps} & \sum_{T\in \calT_\eps^{F+\R\nu}}
	|T| \DD(\zeta_\eps, T) 
	\le (1+\rho) 
	\frac{1}{\deleps} 
	\int_{F+\R\nu} 
	\dist^2(\beta_\eps, \On) \dx \\ &
	+ C\calH^{N-1}(F)  L\eps\frac{1}{\rho} \frac{1}{\deleps} 
	\frac{\tau_\eps^2}{\eps^2} \|\tbeta'\|^2_{L^\infty}
  \le  (1+\rho) 
	\frac{\lambda}{\eps} 
	\int_{F+\R\nu} 
	\dist^2(\beta_\eps, \On) \dx \\ &
	+ \calH^{N-1}(F)  2L\eps\left(4d(1+\rho)\left|\frac1\deleps-\frac\lambda\eps\right|+C \frac{1}{\rho} \frac{1}{\deleps} 
	\frac{\tau_\eps^2}{\eps^2} \|\tbeta'\|^2_{L^\infty}\right).
	\end{split}
\end{equation}
We now collect the estimates, changing variables $t=(x-x_0)\cdot\nu/\eps$. For $\eps$ small we have $\sqrt\eps f\le M_\eps$ on $[0,1-\eta]$, so that $f_\eps(v_\eps)=\sqrt\eps f(v_\eps)$ wherever $\beta_\eps$ is not locally constant. Then using \eqref{eqestimatebetaepsTpart12}, \eqref{eqestimatebetaepsTpart12b}, \eqref{eqestimatevepsTpart12a}, \eqref{eqestimatevepsTpart12} and the estimates for the
penalization term,
\eqref{eq-penaliz-infty-case}, \eqref{eqestimatevepsDdelta}, and \eqref{eqestimatevepsDdelta0}, and \eqref{eq-UB-estimate1} we obtain
\begin{equation}\label{eqlimsuponeinterffine}
	\Fd_\e (\zeta_\e,w_\e;F+\R\nu)
	\le (1+\rho)\,\calH^{N-1}(F)\big(g_\lambda(R^-,R^+)+C\theta+\omega_\eps\big)
	+ \frac{C_\theta}{\rho}\,\calH^{N-1}(F)\Big(\frac{\tau_\eps^2}{\eps^2}+\frac{\tau_\eps}{\delta_\eps}\Big),
\end{equation}
where $\omega_\eps:=8dL\,|\eps/\delta_\eps-\lambda|$ if $\lambda<\infty$ and $\omega_\eps:=0$ otherwise, and $C_\theta$ does not depend on $\eps$.
Indeed the only case in which the pair $(\tbeta,\tv)$ in \eqref{eq-UB-estimate1} (whose $W^{2,\infty}$ and $W^{1,\infty}$ norms appear in the error terms) depends on $\eps$ is the case $\lambda=\infty$ and  $g_\infty^*(R^-,R^+)=1$.
In this case  the elastic term vanishes, the phase-field part of $F^L_{\hat\lambda_\eps}(\tbeta,\tv)$ is at most $1+\theta=g_\infty(R^-,R^+)+\theta$ by \eqref{eql2boundbetatla'}, and the penalization term in the discrete energy was estimated directly in \eqref{eq-penaliz-infty-case}. In the other cases $\tbeta$ and $\tv$ are fixed. Therefore since $\tau_\eps/\eps\to0$, $\tau_\eps/\delta_\eps\to0$, and $\eps/\delta_\eps\to\lambda$, letting first $\eps\to0$ and then $\rho\to0$ we obtain \eqref{11050921}. This concludes the proof for a single interface.

\smallskip
\noindent
\textit{Step 3: Global construction and conclusion of the proof.}
We denote by $\nu_l$ the normal to $F_l$, and by $\partial'F_l$ its relative boundary.
After possibly subdividing facets, we may assume that the interiors $F_l\setminus\partial'F_l$ are pairwise disjoint.
Let
\[
\Gamma := \bigcup_l \partial'F_l.
\]
Since each $\partial'F_l$ is a finite union of $(N-2)$-dimensional polyhedra, the Minkowski estimate
\begin{equation}\label{eq:minkowski}
|(\Gamma)_r| \le C r^2
\qquad \text{for } r\in(0,1)
\end{equation}
holds. We fix $\theta>0$ and let $\lambda\in [0,\infty]$
be as in the statement of Theorem~\ref{thm:mainnew}.
For the pairs $(R^-_l, R^+_l)$ we denote by $L_l$ the critical length  given by Lemma \ref{le:smoothv}. Then we take $L$ to be the maximum among these $L_l$'s.
Moreover there exists $c_*\ge1$ such that, for $\e$ small,
\[
E_\e^l
:=
\{\, y+t\nu_l :
y\in F_l,\ \dist(y,\partial'F_l)>c_*L\e,\ t\in(-L\e,L\e)\,\}
\]
are pairwise disjoint.
We set $\Ltube:=\sqrt{1+c_*^2}L$. With this choice, the lateral boundary of $E_\e^l$ is contained in $(\partial'F_l)_{\Ltube\e}$.

We denote by $\zeta_\eps^l$ and $w_\eps^l$ the discrete functions constructed in Step 2 for the interface $F_l$, which interpolate between $R_l^+$ and $R_l^-$.

We shall use these optimal profiles in the regions $E_\e^l$, and a suitable interpolation in the set $(\Gamma)_r$, for $r$ of the order of $\Ltube\eps$.

Define
\begin{equation}
v_\e^0(x)
:=
1\wedge
\frac{1}{\Ltube\e}\dist(x,(\Gamma)_{3\Ltube\e})
\end{equation}
and
then
\begin{equation}
w_\e(x)
:=
\begin{cases}
v_\e^0(x)\wedge w_\e^l(x), & x\in \calV_\eps\cap E_\e^l,\\
v_\e^0(x), & \text{otherwise in }\calV_\eps.
\end{cases}
\end{equation}
Similarly, 
\begin{equation}\label{eqdefzetaeps}
\zeta_\e(x):=
\begin{cases}
 \zeta_\e^l(x), & x\in \calV_\eps\cap E_\e^l\setminus (\Gamma)_{\Ltube\eps},\\
 \Id, & x\in \calV_\eps \cap (\Gamma)_{\Ltube\eps},\\
 \beta(x), & \text{otherwise in }\calV_\eps.
\end{cases}
\end{equation}

The sequence $(\zeta_\eps,w_\eps)$ converges to $(\beta,1)$ in the sense \eqref{compnew}. Indeed
let $(\ol{\beta}_\eps,\ol{v}_\eps)\in\calA(\zeta_\eps,w_\eps)$, and let $S_\eps$ be the union of the simplices of $\calT_\eps$ which intersect $\bigcup_lE^l_\eps\cup(\Gamma)_{4L_*\eps}$ or one of the $F_l$. Then $\calL^N(S_\eps)\le C(L\eps+L_*^2\eps^2+\tau_\eps)\to0$. If $T\not\subset S_\eps$, then $\zeta_\eps=\beta$ and $w_\eps=1$ at all vertices of $T$, and $\beta$ is constant on $T$; hence $|\nabla_T\zeta_\eps|=0$, $\ol{\beta}_\eps$ is constant on $T$ with $[\ol{\beta}_\eps]=[\beta]$, and $\ol{v}_\eps=1$ on $T$. Since $|\zeta_\eps|\le C$, $\ol{v}_\eps\in[0,1]$, and $\calL^N(\Omega\setminus\Omega_\eps)\to0$, we conclude that $\ol{\beta}_\eps\to\beta$ in $L^1_\G(\Omega;\Mno)$ and $\ol{v}_\eps\to1$ in $L^1(\Omega)$, i.e., \eqref{compnew} holds.

We next estimate the discrete energy. We separate the simplices 
contained in $(\Gamma)_{4L_*\eps}$ from the others. 
In $E^l_\eps\setminus (\Gamma)_{4L_*\eps}$ we have $v^0_\eps=1$, so that $w_\eps=w_\eps^l$, and similarly $\zeta_\eps=\zeta_\eps^l$. Therefore
\begin{equation}\label{eqlimsupubdecompos}
	\Fd_\e (\zeta_\eps, w_\eps)
	\le \sum_l \Fd_\e (\zeta_\eps^l, w_\eps^l  ;  E^l_\eps)
	+ \widehat{E}'_\varepsilon ,
\end{equation}
(we write $\Fd_\e (\zeta_\eps, w_\eps)$ for $\Fd_\e (\zeta_\eps, w_\eps ; \Omega)$), with
\begin{equation}
\widehat{E}'_\varepsilon :=\sum_{T \in \Tau_\e^{(\Gamma)_{5\Ltube\eps}}} |T|
 \AT_\e^D(w_\e, T) 
+
\sum_{T \in \Tau_{\eps, \Ltube, \partial}}
\frac{1}{\deleps}  |T|  \DD(\zeta_\e,T),
\end{equation}
where
$\Tau_{\eps, \Ltube, \partial}:=
\Tau_\e^{(\Gamma)_{\Ltube\eps+C\tau_\eps}}
\setminus
\Tau_\e^{(\Gamma)_{\Ltube\eps-C\tau_\eps}}
$.
To justify \eqref{eqlimsupubdecompos}, we need to show that the term
\begin{equation}
 \sum_{T \in \Tau_\e^{(\Gamma)_{5\Ltube\eps}} } |T| H_\e(w_\e,T) |\nablaT \zeta_\e |^2 
\end{equation}
is correctly accounted for. Indeed, 
if $T\in \Tau_\e^{(\Gamma)_{2\Ltube\eps}}$ then $w_\eps=0$ on $T$, therefore 
$H_\e(w_\e,T)=0$. If instead
$T\in \Tau_\e^{(\Gamma)_{5\Ltube\eps}}\setminus  \Tau_\e^{(\Gamma)_{2\Ltube\eps}}$, we separate two cases.
If $T\cap \cup_l E^l_\eps=\emptyset$, then $|\nabla_T \zeta_\eps|=0$, and the term can be dropped. 
By the choice of $\Ltube$, there is at most one index $l$ such that $T\cap E_\eps^l\ne\emptyset$.
In this case, $\zeta_\eps=\zeta_\eps^l$ in $T$, and $w_\eps\le w_\eps^l$ in $T$. By monotonicity of $f$, we have
\begin{equation}
  H_\e(w_\e,T) |\nablaT \zeta_\e |^2 
 \le H_\e(w_\e^l,T) |\nablaT \zeta_\e^l |^2 ,
\end{equation}
and this is included in $\Fd_\e (\zeta_\eps^l, w_\eps^l; E^l_\eps)$.
We remark that no special treatment is needed for the case that $T$ intersects $\partial E^l_\eps$. Indeed, since we know that $T$ is not included in $(\Gamma)_{2\Ltube\eps}$, it cannot intersect the lateral boundaries of $E^l_\eps$. Then the intersection is with the ``horizontal'' boundaries, contained in $F_l\pm L\eps \nu_l$, and around these boundaries $\beta_\eps^l$ is constant, so that $|\nablaT \zeta_\eps|=0$.

We next estimate $ \widehat{E}'_\varepsilon$.
From the definition in \eqref{eqdefzetaeps}  and Lemma \ref{le:smoothv}  we obtain
$|\zeta_\e|\le \sqrt{d}$ pointwise,
recalling \eqref{defDdiscr} we obtain $\DD(\zeta_\e,T) \le 4d^2$,  so that
\begin{equation}
\sum_{T \in \Tau_{\eps, \Ltube, \partial}} \frac{1}{\deleps}  |T|  \DD(\zeta_\e,T)
\le \frac{C\calH^{N-2}(\Gamma) \Ltube\eps \tau_\eps}{\deleps}.
\end{equation}
We next estimate the phase-field term. Recalling 
\eqref{eqlimsupdefwidetildevt}--\eqref{eqlimsupdefweps},
in $(\Gamma)_{4\Ltube\eps}\cap E_\eps^l$ we have
\begin{equation}
 w_\eps(x)=v^0_\eps (x) \wedge \tilde v^\theta_l\left(\frac{(x-x^l_0)\cdot \nu_l}\eps\right),
\end{equation}
where $x_0^l\in F_l$ and $\tilde v_l$ and $\tilde v^\theta_l$ are the profiles fixed using Step 2 with the  interface $F_l$, 
and since $|\nabla v^0_\eps|\le 1/\Ltube\eps$ we conclude that
$| \nabla_T w_\eps |\le C(1+\|\nabla \tilde v_l\|_\infty)/\eps $. 
Since $|1-w_\eps|\le 1$, 
\begin{equation}\begin{split}
\sum_{T \in \Tau_\e^{(\Gamma)_{5\Ltube\eps}}} |T|
 \AT_\e^D(w_\e, T) 
\le&
\sum_{T \in \Tau_\e^{(\Gamma)_{5\Ltube\eps}}} |T|
\frac C\eps (1+\max_l \|\nabla \tilde v_l\|_\infty^2) \\
\le& C \Ltube^2 \eps \calH^{N-2}(\Gamma) (1+\max_l \|\nabla \tilde v_l\|_\infty^2) .
\end{split}\end{equation}
Therefore
\begin{equation}
\widehat{E}'_\varepsilon \le C \Ltube^2 \eps \calH^{N-2}(\Gamma) (1+\max_l \|\nabla \tilde v_l\|_\infty^2)
+ \frac{C\calH^{N-2}(\Gamma) \Ltube\eps \tau_\eps}{\deleps}.
\end{equation}
Recalling that $\tau_\eps/\deleps\to0$ we obtain
\begin{equation}
 \limsup_{\eps\to0}  \widehat{E}'_\varepsilon =0
\end{equation}
and therefore, by \eqref{eqlimsupubdecompos}, since $E^l_\eps\subset F_l+\R\nu_l$, and by \eqref{11050921} applied to each interface,
\begin{equation*}
	\begin{split}
		\limsup_{\eps\to0}
		\Fd_\e (\zeta_\eps, w_\eps)
		\le& \sum_l  \limsup_{\eps\to0}
		\Fd_\e (\zeta_\eps^l, w_\eps^l  ;  E^l_\eps)
		\le\sum_l\calH^{N-1}(F_l)\big(g_\lambda(R_l^-,R_l^+)+C\theta\big)\\
		&=\F^\lambda(\beta,1;\Omega')+C\theta\sum_l\calH^{N-1}(F_l).
	\end{split}
\end{equation*}

Finally, the construction depends on $\theta$. Since $\theta>0$ is arbitrary, a diagonal argument gives a sequence satisfying \eqref{compnew} and $\limsup_{\eps\to0}\Fd_\e(\zeta_\eps,w_\eps)\le\F^\lambda(\beta,1;\Omega')$. Together with Step~1 and, again, a diagonal argument, this concludes the proof.

\end{proof}

\appendix
\section{Fr\'echet--Kolmogorov compactness for metric-space-valued functions}
A small variant of the standard proof of the Fr\'echet-Kolmogorov compactness theorem applies also to functions valued in proper metric spaces. Since we could not find it in the literature, we provide for completeness some details here.
\begin{theorem}\label{theoFKmetric}
 Let $(X,d_X)$ be a proper metric space, $\Omega\subset\R^N$ be open and bounded, $f_k\in L^1(\Omega;X)$. Assume that
 \begin{enumerate}
  \item\label{theoFKmetricequic} The $f_k$ are equicontinuous, in the sense that
  \begin{equation}\label{eqFKequicont}
  \lim_{h\to0} \sup_k \int_{\Omega\cap (\Omega-h)} 
  d_X(f_k(x),f_k(x+h)) dx =0.
  \end{equation}
  \item\label{theoFKmetricequii} The $f_k$ are equiintegrable, in the sense that there
  are $x_0\in X$ and a nondecreasing function $\Theta:[0,\infty)\to[0,\infty)$  such that
  \begin{equation}
   \sup_k \int_\Omega \Theta(d_X(f_k, x_0))\dx <\infty\quad\text{ and }
   \quad \lim_{t\to\infty} \frac{\Theta(t)}{t}=\infty.
  \end{equation}
 \end{enumerate}
Then there are $f\in L^1(\Omega;X)$ and a subsequence such that $f_{k_j}\to f$ in $L^1(\Omega;X)$.

Conversely, if the sequence $f_k$ is precompact then both
\ref{theoFKmetricequic} and
\ref{theoFKmetricequii} hold.
\end{theorem}

\begin{proof}
Let $C_\Theta:=\sup_k \int_\Omega \Theta(d_X(f_k, x_0))\dx $.
 
 Fix $\delta>0$. We first truncate the sequence. Let $\Mtruncation=\Mtruncation(\delta)>0$ be such that $\Theta(t)\ge C_\Theta t/\delta$ for all $t>\Mtruncation$, set $E_k:=\{d_X(f_k,x_0)>\Mtruncation\}$, and define
 $\hat f_k:\Omega\to X$ by
 $\hat f_k(x)=x_0$ in $E_k$, $\hat f_k(x)=f_k(x)$ in $\Omega\setminus E_k$. 
 Then $d_X(\hat f_k, x_0)\le \Lambda$ pointwise, and
 \begin{equation}\label{eqdisthatff}
 \int_\Omega d_X(f_k, \hat f_k) \dx
 =\int_{E_k} d_X(f_k, x_0)\dx
 \le \frac{\delta}{C_\Theta} \int_{E_k} \Theta (d_X(f_k, x_0))\dx \le\delta.
 \end{equation}

 In the next part we deal with the sequence $\hat f_k$, which is uniformly bounded.
 For $\rho>0$ and $z\in \rho\Z^N$ we write $Q_\rho(z):=z+(0,\rho)^N$, and set 
\begin{equation}
 A_\rho:=\{ z\in \rho\Z^N: Q_\rho(z) \subset
 \Omega\}.
\end{equation}
By~\eqref{eqFKequicont} and~\eqref{eqdisthatff} there is $\rho>0$ (depending on $\delta$) such that
 \begin{equation}
\sup_k  \int_{\Omega\cap(\Omega-h)} d_X(\hat f_k(x),\hat f_k(x+h))\dx <3 \delta \text{ for all } |h|\le \sqrt N \rho\,, \quad\text{ and }\quad
  |\Omega\setminus \bigcup_{z\in A_\rho} Q_\rho(z)| <\frac{\delta}{\Lambda}.
 \end{equation}
In particular, for any $h\in (-\rho,\rho)^N$ we have 
\begin{equation}
\sup_k\sum_{z\in A_\rho} \int_{Q_\rho(z)} d_X(\hat f_k(x), \hat f_k(x+h)) \chi_\Omega(x+h) \dx<3\delta
\end{equation}
so that, averaging over $h$ and interchanging the order of integration, 
 we have
 \begin{equation}
\sup_k\frac1{(2\rho)^N}  \sum_{z\in A_\rho} \int_{Q_\rho(z)} \int_{Q_\rho(z)} d_X(\hat f_k(x), \hat f_k(y)) \dx \dy \le3\delta.
 \end{equation}
For every $k$ and every $z\in A_\rho$ we choose $y_{k,z}\in Q_\rho(z)$
such that $y\mapsto \int_{Q_\rho(z)}  d_X(\hat f_k(x), \hat f_k(y_{k,z}))\dx$ is at most its average, and obtain
 \begin{equation}\label{eqdisthatfhatfyk}
\sup_k\sum_{z\in A_\rho} \int_{Q_\rho(z)} d_X(\hat f_k(x), \hat f_k(y_{k,z})) \dx \le2^N3\delta.
 \end{equation}
Since the set $A_\rho$ is finite, and $d_X(\hat f_k(y_{k,z}),x_0)\le \Mtruncation$, 
and the ball $\overline B_\Mtruncation(x_0)$ is compact in $X$,
there is a subsequence such that $\hat f_{k_j}(y_{k_j,z})\to x_z$ for all $z\in A_\rho$.
In particular, defining $g(x)$ as $x_z$ in each $Q_\rho(z)$, 
and as $x_0$ on the rest of $\Omega$, we have (using~\eqref{eqdisthatfhatfyk} and~\eqref{eqdisthatff})
\begin{equation}
 \limsup_j\int_\Omega d_X(f_{k_j}, g) \dx \le C\delta.
\end{equation}

We apply this procedure to $\delta_i:=2^{-i}$, $i\in\N$, and taking a diagonal subsequence we have for every $i$ a function $g_i\in L^1(\Omega;X)$ with
\begin{equation}
 \limsup_j\int_\Omega d_X(f_{k_j}, g_i) \dx \le C2^{-i}\text{ for all $i\in\N$}.
\end{equation}
This implies that $\|d_X(g_i, g_j)\|_{L^1}\le C (2^{-i}+2^{-j})$, so this sequence is Cauchy and convergent. Let $f$ be the limit. Then
\begin{equation}
 \limsup_j\int_\Omega d_X(f_{k_j}, f) \dx \le C2^{1-i}\text{ for all $i\in\N$}
\end{equation}
so that $f_{k_j}\to f$ in $L^1(\Omega;X)$, concluding the proof of the main assertion.

Assume now that $f_k$ is precompact.
Fix any $x_0\in X$, and let $g_k:=d_X(f_k,x_0)\in L^1(\Omega)$.
Since the distance is 1-Lipschitz, $g_k$ is precompact in $L^1(\Omega)$, which reduces to the real-valued setting. In particular, $g_k$ is equiintegrable,
and \ref{theoFKmetricequii} follows using $|\Omega|<\infty$ and the de la Vallée-Poussin criterion.

It remains to prove \ref{theoFKmetricequic}. This is done exactly as in the real-valued case. Approximating with simple functions which take finitely many values, the property is true if there is only one function, and therefore if there are finitely many.
Assume now by contradiction that \ref{theoFKmetricequic} does not hold. Then there are $k_j$ and $h_j\to0$ such that
\begin{equation*}
 \liminf_j \int_{\Omega\cap (\Omega-h_j)}
  d_X(f_{k_j}(x),f_{k_j}(x+h_j)) \dx >0.
\end{equation*}
We have shown that this cannot hold for finitely many functions, hence $k_j$ is unbounded. Passing to a further subsequence we can assume $k_j\to\infty$ and
$f_{k_j}\to f$ in $L^1(\Omega;X)$. The single function $f$ is equicontinuous, and with a triangle inequality we obtain a contradiction.
\end{proof}

\section*{Acknowledgements}

S.C. gratefully thanks Dipartimento di Matematica Guido Castelnuovo, Sapienza Università di Roma, where a large part of this work was carried out, for the warm hospitality.
This work was partially supported
by the Deutsche Forschungsgemeinschaft (DFG) through project CRC1720 - 539309657.
V.C. and A.G. are members of the Gruppo Nazionale per l'Analisi Matematica, la Probabilità e le loro Applicazioni (INdAM-GNAMPA).

\section*{AI statement}
We used Claude Opus 5.5 (Anthropic) for a final check and proofreading.
This paper does not contain AI-generated ideas, lemmas, or proofs.

\newcommand{\etalchar}[1]{$^{#1}$}

\end{document}